\documentclass[12pt]{amsart}
\usepackage{amsmath, amssymb}
\usepackage{amsfonts}
\usepackage{mathrsfs}
\usepackage[arrow,matrix,curve,cmtip,ps]{xy}
\usepackage{tikz-cd}
\usepackage{enumitem}

\usepackage{amsthm}
\usepackage{mathtools} 
\usepackage{array}
\usepackage{mathdots}
\usepackage{mathabx}
\usepackage{upgreek}

\usepackage[top= 2.25cm, bottom=2cm, left = 2cm, right= 2cm]{geometry}

\usepackage{hyperref}
\usepackage{setspace}
\usepackage{amscd}
\allowdisplaybreaks

\makeatletter
\@namedef{subjclassname@2020}{%
  \textup{2020} Mathematics Subject Classification}
\makeatother

\numberwithin{equation}{section}

\newtheorem{theorem}{Theorem}[section]
\newtheorem{lemma}[theorem]{Lemma}
\newtheorem{proposition}[theorem]{Proposition}
\newtheorem{corollary}[theorem]{Corollary}

\newtheorem*{theorem*}{Theorem}
\theoremstyle{remark}
\newtheorem{remark}[theorem]{Remark}
\newtheorem{definition}[theorem]{Definition}
\newtheorem{example}[theorem]{Example}

\numberwithin{equation}{section}

\newcommand{\q}{\psi}

\newcommand{\Pkt}[1]{\Pi_{#1}}

\renewcommand{\S}[1]{\mathcal{S}_{#1}}

\renewcommand{\L}[1]{{}^L#1}

\newcommand{\D}[1]{\widehat{#1}}

\newcommand{\Gal}{\operatorname{Gal}}

\newcommand{\Z}{Z_{G}}

\newcommand{\Ind}{\operatorname{Ind}}

\newcommand{\Cent}{\text{Cent}}

\newcommand{\Int}{\text{Int}}

\newcommand{\Hom}{\text{Hom}}

\newcommand{\Ker}{\operatorname{Ker}}

\newcommand{\Rep}{\text{Rep}}

\renewcommand{\mod}[1]{{\,(\mathrm{mod}\, #1)}}
\newcommand{\Q}{{\mathbb Q}}
\newcommand{\C}{\mathbb{C}}
\newcommand{\R}{\mathbb{R}}
\newcommand{\A}{\mathbb{A}}

\newcommand{\Ar}{{\mathrm{Ar}}}
\newcommand{\disc}{\operatorname{disc}}
\newcommand{\Irr}[1]{\mathrm{Irr}(#1)}

\newcommand{\St}{{\mathrm{St}}}
\newcommand{\sgn}{{\mathrm{sgn}}}
\renewcommand{\det}{\operatorname{det}}
\newcommand{\Sp}{{\mathrm{Sp}}}
\newcommand{\SO}{{\mathrm{SO}}}
\renewcommand{\O}{{\mathrm O}}
\newcommand{\SL}{{\mathrm{SL}}}
\newcommand{\GL}{{\mathrm{GL}}}

\newcommand{\DC}[1]{\mathcal D(#1)}
\newcommand{\SC}[1]{\mathcal D^{\mathrm{st}}(#1)}
\newcommand{\TC}[2]{\mathcal D^{#2}(#1)}
\newcommand{\Tran}{\operatorname{Tran}}

\newcommand{\Sat}{\mathcal C}
\newcommand{\spn}{{\upchi}}

\newcommand{\Witt}{c}
\renewcommand{\L}[1]{{}^L#1}
\newcommand{\la}[1]{\mathfrak{#1}}
\newcommand{\Der}[2][]{\mathrm {D}_{#1}^{#2}}

\newcommand{\bN}{{\mathbb N}}
\newcommand{\bZ}{{\mathbb Z}}
\newcommand{\X}{\mathrm X}

\newcommand{\AC}{{\mathrm{AC}}}
\newcommand{\GO}{{\mathcal O}}
\newcommand{\KO}{{\mathscr O}}
\newcommand{\GG}{{\mathcal K}}
\newcommand{\Gr}{\operatorname{Gr}}
\newcommand{\Sym}[1]{\mathrm{Sym}(#1)}
\newcommand{\cs}{G}
\newcommand{\YD}{\mathsf{YD}}
\newcommand{\SYD}{\mathsf{SYD}}
\newcommand{\Sign}{\mathrm{Sign}}
\newcommand{\MYD}{\mathsf{MYD}}
\newcommand{\LB}{{\mathcal E}}
\newcommand{\abs}{{\mathscr V}}
\newcommand{\AOD}{{\mathrm{AOD}}}
\newcommand{\invl}{\operatorname T}
\newcommand{\aug}[1]{ (#1)\circledast}
\newcommand{\trun}[1]{\Lambda_{(#1)}}

\newcommand{\SR}{\Delta}
\newcommand{\spl}{{\mathbf{spl}}}
\newcommand{\Tp}{{\mathrm t}}

\newcommand{\Cl}{\mathrm{Cl}}

\renewcommand{\det}{\operatorname{det}}

\newcommand{\sr}{{\mathrm{sr}}}

\newcommand{\Smcp}{\mathrm C^\infty_{\mathrm c}}
\renewcommand{\d}{\, \mathrm d}

\newcommand{\lb}{\langle}
\newcommand{\rb}{\rangle}

\newcommand{\Tr}{\operatorname{Tr}}
\newcommand{\Char}[2][]{\Theta^{#1}\left( #2 \right)}
\newcommand{\st}{{\mathrm{st}}}

\newcommand{\ed}{{\mathfrak e}}
\newcommand{\Wdsc}[2][]{\Delta^{#1}_{#2}}

\newcommand{\wtk}{\mathfrak w}
\newcommand{\Natnum}{\mathbb N}
\newcommand{\res}{{\mathrm{res}}}

\newcommand{\TFO}{{\Delta_{\mathrm I}}}
\newcommand{\TFT}{{\Delta_{\mathrm {II}}}}
\newcommand{\TFH}{{\Delta_{\mathrm {III}}}}
\newcommand{\TFF}{{\Delta_{\mathrm {IV}}}}

\begin{document}
\title[Unipotent Arthur packets]{Unipotent Arthur packets for real symplectic groups and real even special orthogonal groups}

\author{Taiwang DENG}
\address{Beijing Institute of Mathematical Sciences and Applications, Huairou District, Beijing 101408, China}
\email{dengtaiw@bimsa.cn}

\author{Chang HUANG}
\address{Institute for Advanced Study in Mathematics, Zhejiang University, Hangzhou 310058, China}
\email{uhanghcang@163.com}

\author{Binyong SUN}
\address{Institute for Advanced Study in Mathematics, Zhejiang University, Hangzhou 310058,
People’s Republic of China; and New Cornerstone Science Laboratory, Zhejiang University, Hangzhou 310058, People’s Republic of China}
\email{sunbinyong@zju.edu.cn}

\author{Bin XU}
\address{Yau Mathematical Sciences Center and Department of Mathematics,  Tsinghua University, Haidian District, Beijing 100084, China}
\email{binxu@tsinghua.edu.cn}

\date{}

\maketitle

\begin{abstract}
Suppose that $G$ is a real symplectic group or a real even special orthogonal group. We classify and explicitly construct  all representations in an arbitrary unipotent Arthur packet of $G$, by using parabolic induction and iterated theta lifts. In particular, we determine the sizes of all unipotent Arthur packets of $G$. 
\end{abstract}

\tableofcontents


\section{Introduction}
Let $G$ be a connected reductive algebraic group over a number field $F$. A fundamental problem in the Langlands program is the description of the discrete spectrum of the automorphic forms of $G$. Labesse and Langlands \cite{LabesseLanglands:1979} initiated the approach to this problem using the stable trace formula. Along this approach Arthur \cite{Arthur:1989} conjectured a decomposition of the discrete spectrum into the global Arthur packets $\Pi^{\Ar }_{\psi}(G)$ indexed by global A-parameters $\psi$. A global Arthur packet can be decomposed into a restricted tensor product of local Arthur packets indexed by the local A-parameters. When $G$ is a symplectic or special orthogonal group, this conjecture has been proved by Arthur \cite{Arthur:2013}. The local Arthur packets in this case are characterized by those of general linear groups through the theory of twisted endoscopy (\emph{cf}. Section~\ref{sec:osp}). Nevertheless, the structure of local Arthur packets is not fully understood from Arthur's work, for example it is a very complicated problem to determine the sizes of Arthur packets (\emph{cf}. \cite{Xu:Comb}).

M{\oe}glin and Renard \cite{MoeglinRenard:2020} gave another construction of Arthur packets for real classical groups by taking cohomological induction from the unipotent Arthur packets. The unipotent Arthur packets are closely related to the special unipotent representations defined by Adams, Barbasch and Vogan \cite{ABV:1992}. Indeed, they gave a different definition of Arthur packets for any real connected reductive algebraic group through the microlocal geometry of the Langlands parameter space. To distinguish this from Arthur's definition, we will call these packets ABV-packets. Then they have shown that the set of special unipotent representations is a union of unipotent ABV-packets. Recently, Adams, Arancibia, and Mezo \cite{AAM:2024} \cite{AM24} proved that ABV-packets are the same as Arthur packets in the case of pure real forms of symplectic and special orthogonal groups. As a consequence, the set of special unipotent representations is also a union of unipotent Arthur packets in this case. In the meanwhile, Barbasch, Ma, Sun and Zhu \cite{BMSZ:2022}, \cite{BMSZ:2023} classified the special unipotent representations for real classical groups using the theta correspondence. Their results are very explicit, in particular, they are able to count the number of special unipotent representations. One of the main purpose of this paper is to describe the unipotent Arthur packets for real symplectic and even special orthogonal groups under their classification. More precisely, we will show how to use the theta correspondence to construct unipotent Arthur packets. The idea of using theta correspondence to construct Arthur packets is not new. In \cite{Adams:1989} Adams has formulated several conjectures on the functoriality of the theta correspondence in terms of Arthur packets. M{\oe}glin \cite{Moeglin:2017} used the theta correspondence to study unipotent Arthur packets of real classical groups and proved the local multiplicity one property for them ({\emph{cf}. Section~\ref{sec: proof}). Her argument is global and has been used in a crucial way in our work. Combining with other local techniques, we are able to go further to give a very precise parametrization of elements in the packets (\emph{cf}. Section~\ref{sec: parametrization}). As an application, we are able to count the size of each unipotent Arthur packet. In \cite{ABV:1992}, they did not know how to count the size of a single unipotent ABV-packet, which is a purely complex geometry problem. Now we are able to solve this problem and the solution is a combination of representation theory and automorphic forms.

\subsection{Arthur packets}\label{subsec: Arthur packets}
Let $G^{*}$ be a quasisplit connected reductive algebraic group over $\mathbb R$. Denote by $\D{G}^{*}$ its complex dual group, and write $\L{G}^{*} = \widehat{G}^{*} \rtimes \mathrm{Gal}(\mathbb C/\mathbb R)$ for the Langlands dual group. Here  $\mathrm{Gal}(\mathbb C/\mathbb R)$ denotes the Galois group of $\mathbb C$ over $\mathbb R$. Let
\[
\psi: W_{\mathbb{R}} \times \mathrm{SL}_{2}(\mathbb{C}) \rightarrow {}^{L}G^{*}
\]
be a  continuous homomorphism
such that it commutes with the natural homomorphisms to $\mathrm{Gal}(\mathbb C/\mathbb R)$ on both sides, has bounded image on $W_{\mathbb{R}}$ and is algebraic on $\mathrm{SL}_{2}(\mathbb{C})$. Here $W_\mathbb R$ denotes the Weil group of $\mathbb R$. Such a homomorphism $\psi$ is called an A-parameter of $G^*$. 
Denote by $A_\psi$ the component group of the centralizer of  $\psi$ in $\D{G}^{*}$. This is a finite group. Up to inner automorphisms, it only depends on the  $\widehat{G}^{*}$-conjugacy class of $\psi$. Write $A_{G^*}$ for the component group of the centralizer of ${}^{L}G^{*}$ in $\D{G}^{*}$. This is a finite abelian group with a natural homomorphism $A_{G^*}\rightarrow A_\psi$ whose image is a central subgroup of $A_\psi$.

 Let $(G, \varphi, \delta)$ be a pure inner twist of $G^{*}$. That is, $G$ is a connected  reductive algebraic group over $\mathbb R$, $\varphi: G(\mathbb C) \rightarrow G^{*}(\mathbb C)$ is an isomorphism of complex algebraic groups and $\delta \in \mathrm Z^{1}(\mathbb R, G^*)$ such that ${\rm Int} (\delta(\gamma)) = \varphi \circ \gamma(\varphi)^{-1}$ for all $\gamma\in \mathrm{Gal}(\mathbb C/\mathbb R)$. Here and as usual, $\mathrm{Int}$ indicates the inner automorphism. Two such pure inner twists $(G, \varphi, \delta)$ and $(G', \varphi', \delta')$ are said to be equivalent if
 there exist $g\in G^{*}(\mathbb C)$ and an isomorphism $\imath : G\rightarrow G'$ defined over $\mathbb R$ such that
 \[
   \delta'(\gamma) =g\cdot \delta(\gamma)\cdot (\gamma(g))^{-1}\quad\textrm{for all } \gamma\in \mathrm{Gal}(\mathbb C/\mathbb R)
 \]
 and the diagram
 \[
  \begin{CD}
           G(\mathbb C) @>\varphi >>  G^{*}(\mathbb C)\\
            @V \imath VV           @VV \mathrm{Int}(g) V\\
          G'(\mathbb C) @>\varphi' >>  G^{*}(\mathbb C)\\
  \end{CD}
\]
  commutes.
  This defines an equivalence relation, and we have a well defined bijective map
  \[
  \{\textrm{equivalence classes of pure inner twists of $G^{*}$}\}\rightarrow \mathrm H^1(\R,  G^{*})
  \]
  that sends the class of $(G, \varphi, \delta)$ to the class of $\delta$. Recall ${}^L{G} = {}^L{G}^*$ and A-parameters of $G$ is defined to be that of $G^*$.

  The set $\mathrm{Irr}(G(\mathbb R))$ of all isomorphic classes of irreducible Casselman-Wallach representations of $G(\mathbb R)$ only depends on the the cohomology class  $[\delta]\in \mathrm H^1(\R,  G^{*})$ of $\delta$.
  Recall the Kottwitz map \cite{Kottwitz:1986}
  \[
    \mathrm H^1(\R,  G^{*})\rightarrow \mathrm{Hom}(A_{G^*}, \mathbb C^\times).
  \]
  Denote by $\chi_\delta:A_{G^*}\rightarrow \mathbb C^\times $ the image of the cohomology class $[\delta]$ under the Kottwitz map.
  Denote by $\mathrm{Rep}(A_\psi, \chi_\delta)$  the set of isomorphism classes of finite-dimensional complex representations of $A_\psi$ whose pull-back to $A_{G^*}$ equals the scalar multiplication by $\chi_\delta$. Write $\mathrm{Irr}(A_\psi, \chi_\delta)$ for its subset consisting of the isomorphism classes of the irreducible representations.

   For the purpose of describing the  discrete spectrum of automorphic forms, Arthur \cite{Arthur:1989} conjectured that there exists a finite subset $\Pi_\psi^{\Ar }(G):=\Pi_\psi^{\Ar }(G,\varphi,\delta)\subset \mathrm{Irr}(G(\mathbb R))$ consisting of unitarizable representations, to be called the Arthur packet, and a map
   \[
\Pi_\psi^{\Ar }(G) \rightarrow {\rm Rep}(A_{\psi}, \chi_{\delta}), \quad \pi \mapsto \epsilon_{\pi}
\]
depending on a  Whittaker datum $\mathfrak{w}$ of $G^{*}$ such that the virtual character
\[
\eta^{G}_{\psi} := \sum_{\pi \in \Pi_\psi^{\Ar }(G)} (\mathrm{tr} (\epsilon_{\pi}(s_{\psi})) )\, \pi
\]
is stable, where $s_\psi$ denotes the image of $-1\in \mathrm{SL}_2(\C)$ in $A_\psi$ under $\psi$. The Arthur packet $\Pi_\psi^{\Ar }(G)$ should only depends on the $\widehat{G}^*$-conjugacy class of $\psi$.

In  \cite{ABV:1992},  Adams, Barbasch and Vogan have defined a finite subset $\Pi_\psi^{\mathrm{ABV}}(G)\subset \mathrm{Irr}(G(\mathbb R))$, to be called the ABV-packet, by using microlocal geometry of the Langlands parameter space. They expected that $\Pi_\psi^{\mathrm{ABV}}(G)=\Pi_\psi^{\Ar }(G)$.

We identify the complex dual group $\widehat G$ of $G$ with $\widehat G^*$ (such an identification is uniquely defined up to inner automorphisms). Given a nilpotent $\D{G}$-orbit $\widehat{\mathcal O}$ in the Lie algebra $\widehat{\mathfrak g}$ of $\D{G}$, pick an $\mathfrak s\mathfrak l_2$-triple $\widehat e, \widehat h, \widehat f\in \widehat{\mathfrak g}$ associated to $\widehat{\mathcal O}$ so that 
\[
  [\widehat h, \widehat e]=2 \widehat e, \quad [\widehat h, \widehat f]=-2 \widehat f, \quad[\widehat e, \widehat f]= \widehat h, \quad\textrm{and}\quad \widehat e\in \widehat{\mathcal O}.
\]
By Harish-Chandra isomorphism, $\frac{\widehat h}{2 }$ corresponds to  a character $\chi_{\widehat{\mathcal O}}: \mathcal Z(\mathfrak g)\rightarrow \C$, where $\mathcal Z(\mathfrak g)$ denotes the center of the universal enveloping algebra $\mathcal U(\mathfrak g)$ of the complexified Lie algebra $\mathfrak g$ of $G$.  The character $\chi_{\widehat{\mathcal O}}$ is independent of the choice of the $\mathfrak s\mathfrak l_2$-triple. 
A representation $\pi\in \mathrm{Irr}(G(\R))$ is said to be special unipotent attached to $\widehat{\mathcal O}$ if it is annihilated by $I_{\widehat{\mathcal O}}$, where $I_{\widehat{\mathcal O}}$ is the maximal ideal of $\mathcal U(\mathfrak g)$ containing the kernel of $\chi_{\widehat{\mathcal O}}$ (see \cite[Section 5]{BarbaschVogan:1985} \cite[Section 2.1]{BMSZ:2023} for details). The set of all such representations is denoted by $\Pi_{\widehat{\mathcal O}}(G)$. 

 The set of all $\D{G}^*$-conjugacy classes of A-parameters of $G^*$ is denoted by $\Psi(G^*)$. When no confusion is possible, we will not distinguish an A-parameter with its class in $\Psi(G^*)$.   
The A-parameter $\psi$ is said to be unipotent if it is trivial on $\C^\times \subset W_\R$. When this is the case, we also say that $\Pi_\psi^{\Ar }(G)$ is a unipotent Arthur packet, and define $\widehat{\mathcal O}_\psi$ to be the nilpotent $\D{G}$-orbit  in $\widehat{\mathfrak g}$ such that \[
\mathrm d\psi\left( \left[
\begin{array}{cc}
  0&1\\
  0&0
  \end{array}
\right]
\right)\in \widehat{\mathcal{O}}_\psi,
\]
where $\mathrm d\psi$ denotes the differential of $\psi$.
In \cite[Corollary 27.13]{ABV:1992}, Adams-Barbach-Vogan proved that 
\[
\Pi_{\widehat{\mathcal{O}}}(G) = \bigcup_{\psi\in \Psi(G^*)\textrm{ is unipotent, and $\widehat{\mathcal O}_\psi=\widehat{\mathcal{O}}$}} \Pi_\psi^{\mathrm{ABV}}(G).
\]

\subsection{Symplectic groups and even special orthogonal groups}\label{sec:osp}
In this paper, we are concerned with unipotent Arthur packets for  real symplectic groups and real even special  orthogonal groups. In the rest of the introduction,  we assume that $G^*=\Sp _{2m}(\R)$  or $\SO (n+\epsilon, n-\epsilon)$  ($m\geq 0$, $\epsilon\in \{0,1\}$, $n\geq \epsilon$).

When $G^*=\Sp _{2m}(\R)$, we assume that 
\[
(G,\varphi, \delta)=(\Sp _{2m}(\R), \textrm{the identity homomorphism}, \textrm{the trivial cocycle}). 
\]
Every pure inner twist of $G^*$ is equivalent to the above one. 

When $G^*=\SO (n+\epsilon, n-\epsilon)$, we assume that 
\begin{equation}\label{pureinnso}
(G,\varphi, \delta)=(\SO (p,q), \varphi_g, \delta_g)),
\end{equation}
where $p,q$ are non-negative integers such that
\[
\textrm{$p+q=2n\  \ $ and $\ \ \frac{p-q}{2}\equiv \epsilon \  (\mathrm{mod} \, 2)$},
\]
$g$ is a matrix in $\mathrm{GL}_{2n}(\C)$ such that
\[
 g \left[
\begin{array}{cc}
  1_p&0\\
  0& -1_q
  \end{array}
\right] g^t=\left[
\begin{array}{cc}
  1_{n+\epsilon}&0\\
  0&-1_{n-\epsilon}
  \end{array}
\right] \quad (\textrm{$1_p$ denotes the identity matrix of size $p$, and \emph{etc}.}),
\]
$\varphi_g$ is the isomorphism
\[
G(\C)\mapsto G^*(\C), \quad x\mapsto gxg^{-1},
\]
and $\delta_g$ is the cocyle whose value at the non-trivial Galois element equals $g \bar{g}^{-1}\in G^*(\C)$. Here $\bar{\phantom a}$ indicates the complex conjugation of a matrix. Note that the equivalence class of the pure inner twist \eqref{pureinnso} is independent of the choice of $g$, and every pure inner twist of $\SO (n+\epsilon, n-\epsilon)$ is equivalent to a unique one of the form \eqref{pureinnso}.

Let $\widehat{\mathfrak h}$ denote the Cartan subalgebra in the given pinning of $\widehat G^*$. As usual, it is respectively identified with $\C^m$ or $\C^n$ in the symplectic or orthogonal case, and the positive root system defined by the pinning is identified with
\[
   \widehat \Delta:=\left\{\begin{array}{ll}
  \{e_i\mid 1\leq i\leq m\}\cup \{ e_i\pm e_j\mid 1\leq i< j\leq m\}, &\textrm{if $G^*=\Sp _{2m}(\R)$};\smallskip\\
  \{ e_i\pm e_j\mid 1\leq i< j\leq n\}, \quad &\textrm{if $G^*= \SO (n+\epsilon,n-\epsilon)$}.\\
  \end{array}
  \right. 
\]
Here $e_i, e_j$ stands for the standard coordinates.
The Galois group $\mathrm{Gal}(\C/\R)$ acts on $\widehat{\mathfrak h}$ trivially when $G^*=\Sp _{2m}(\R)$ or $\SO (n,n)$, and when $G^*=\SO (n+1,n-1)$, then non-trivial  Galois element  acts on $\widehat{\mathfrak h}=\C^n$ 
by the automorphism 
\[
\C^n\rightarrow \C^n, \quad [x_1, x_2, \dots, x_{n-1}, x_n]\mapsto [x_1, x_2, \dots, x_{n-1}, -x_n].
\]

Up to isomorphism, there is a unique algebraic finite-dimensional representation $\mathrm{St}$ of ${}^{L}G^{*}$, to be called the standard representation, which is specified by the following conditions: 
\begin{itemize}
\item  as a representation of $\widehat{\mathfrak h}$, 
\[
\textrm{the weights of $\mathrm{St}$}= 
\left\{\begin{array}{ll}
  \{\pm e_i\mid 1\leq i\leq m\}\cup\{0\}, &\textrm{if $G^*=\Sp _{2m}(\R)$};\smallskip\\
  \{\pm e_i\mid 1\leq i\leq n\}, \quad &\textrm{if $G^*= \SO (n+\epsilon,n-\epsilon)$},\\
  \end{array}
  \right. 
\]
with every weight occurs with multiplicity one;

\item the Galois group $\mathrm{Gal}(\C/\R)$ acts trivially on  $\mathrm{St}$ when $G^*=\Sp _{2m}(\R)$ or $\SO (n,n)$, and when $G^*=\SO (n+1,n-1)$, the Galois group fixes every weight vector whose  weight belongs to $\{\pm e_i\mid 1\leq i\leq n-1\}$. 
\end{itemize}

Denote by $\rho_\psi$ the pull-back of the standard representation $\mathrm{St}$ to $W_\R\times \mathrm{SL}_2(\C)$ via $\psi$. Note that for all A-parameters $\psi_1, \psi_2: W_{\mathbb{R}} \times \mathrm{SL}_{2}(\mathbb{C}) \rightarrow {}^{L}G^{*}$, $\rho_{\psi_1}\cong \rho_{\psi_2}$ if and only if 
\[
\left\{\begin{array}{ll}
  \textrm{$\psi_1$ and $\psi_2$ are $\widehat G^*$-conjugate}, \quad &\textrm{if $G^*=\Sp _{2m}(\R)$};\\
    \textrm{$\psi_1$ and $\psi_2$ are ${}^{L}G^{*}$-conjugate}, \quad &\textrm{if $G^*=\SO (n+1,n-1)$} ;\\
  \textrm{$\psi_1$ and $\psi_2$ are conjugate by automorphisms of ${}^{L}G^{*}$ fixing $\mathrm{Gal}(\C/\R)$}, \quad &\textrm{if $G^*=\SO (n,n)$}. \\
  \end{array}
  \right. 
\]
Note that in the third case, if we identify ${}^{L}G^{*}$ with $\SO _{2n}(\C)\times \{\pm 1\}$ as usual, then every automorphism of ${}^{L}G^{*}$ fixing $\mathrm{Gal}(\C/\R)$ equals a  conjugation by $\mathrm{O}_{2n}(\C)$. The representation $\rho_\psi$ has the following properties: 
\begin{equation}\label{rho}
\left\{
\begin{array}{l}
\textrm{$\dim \rho_\psi=2m+1$ or $2n$ respectively when $G^*=\Sp _{2m}(\R)$ or $\SO (n+\epsilon,n-\epsilon)$;}
\\
\textrm{it preserves a non-degenerate symmetric bilinear form;}\\
\textrm{its restriction to $\mathrm{SL}_2(\C)$ is algebraic;}
\\
\textrm{its restriction to $W_\R$ preserves a Hermitian inner product;}
\\
\textrm{the representation $\wedge^{\dim \rho_\psi} \rho_\psi$ is non-trivial when $G^*=\SO (n+1,n-1)$, and is  trivial  otherwise. }
\end{array}
\right.
\end{equation}
Conversely, for every representation $\rho$ with the above properties as $\rho_\psi$, there is exactly one or two $\psi'\in \Psi(G^*)$ such that $\rho_{\psi'}\cong \rho$.

Now, let $\rho$ be a representation that satisfies the conditions of \eqref{rho}. Using the twisted endoscopy transfer and endoscopy transfer, Arthur \cite[Section 2.2]{Arthur:2013} in the quasisplit case and Moeglin-Renard \cite{MoeglinRenard:2020} in the case of pure inner forms are able to define a finite subset 
$
  \Pi_\rho^{\Ar }(G)\subset \mathrm{Irr}(G)
$
which only depends on the isomorphic class of $\rho$. See Section \ref{sec: classical groups} for  the precise definition. In the case of real symplectic groups, $\Pi_\psi^{\Ar }(G)=\Pi_{\rho_\psi}^{\Ar }(G)$ is the Arthur packet, and in the case of real even special  orthogonal groups, it is expected that 
\[
  \Pi_\rho^{\Ar }(G)=\bigcup_{\psi'\in \Psi(G^*), \rho_{\psi'}\cong \rho} \Pi_{\psi'}^{\Ar }(G). 
\] 
In the rest of this introduction we assume that $\rho$ is unipotent in the sense that its restriction to $\mathbb{C}^{\times} \subseteq W_\R$ is trivial. We say that $\rho$ has good or bad parity if all its irreducible subrepresentations have odd or even dimension, respectively. Note that  
\begin{equation}\label{sharp}
\sharp \{\psi'\in \Psi(G^*)\mid \rho_{\psi'}\cong \rho\}=\left\{\begin{array}{ll}
  2, \quad &\textrm{if $\rho$ is nonzero and  has bad parity};\\
  1, \quad &\textrm{otherwise}.\\
  \end{array}
  \right. 
\end{equation}
In the first case, it is necessary that $G^*=\SO (n,n)$ and $n$ is even. It follows from the construction of \cite{MoeglinRenard:2020} that we can define the unipotent Arthur packet
\[
\Pi_\psi^{\Ar }(G):=\{\pi\in \Pi_{\rho_\psi}^{\Ar }(G) \mid \textrm{$\pi$ has infinitesimal character $\chi_{\widehat{\mathcal O}_\psi}$}\}. 
\]
It follows from the main results of \cite{AAM:2024} \cite{AM24} that 
    \begin{equation}\label{areqabv}
\Pi_\psi^{\Ar }(G)=\Pi_\psi^{\mathrm{ABV}}(G).
        \end{equation}
 Thus 
 \begin{equation}\label{abvar}
\Pi_{\widehat{\mathcal{O}}}(G) = \bigcup_{\psi\in \Psi(G^*)\textrm{ is unipotent, and $\widehat{\mathcal O}_\psi=\widehat{\mathcal{O}}$}} \Pi_\psi^{\Ar }(G).
\end{equation}

\subsection{Reduction to good parity}

Suppose $\psi$ is a unipotent A-parameter of $G^*$. We have a decomposition
\[
\rho_\psi\cong \rho_{\mathrm g}\oplus \rho_{\mathrm b},
\]
such that $\rho_{\mathrm g}$ has good parity in the sense that all its irreducible subrepresentations have odd dimensions, and $\rho_{\mathrm b}$ has bad parity in the sense that all its irreducible subrepresentations have even dimensions. The second condition in \eqref{rho} imples that there is a representation of $W_\R\times \mathrm{SL}_2(\C)$ (which is unique up to isomorphism), to be denoted by $\rho_{\mathrm b, \frac{1}{2}}$, such that
\[
\rho_{\mathrm b}\cong \rho_{\mathrm b, \frac{1}{2}} \oplus \rho_{\mathrm b, \frac{1}{2}}.
\]

Write 
\[
\rho_{\mathrm b, \frac{1}{2}}\cong \bigoplus_{j=1}^{r'} \, \mathrm{sgn}^{\epsilon'_j} \boxtimes S_{m'_j}, \quad \textrm{where } \, r'\geq 0,\  \epsilon'_j \in \{0,1\},\  m'_1\geq m'_2\geq \dots \geq m'_{r'}\geq 1.
\]
Here $\mathrm{sgn}:W_\R\rightarrow \C^\times$ denotes the non-trivial quadratic character, and $S_{m'_j}$ denotes the irreducible algebraic representation of $\mathrm{SL}_2(\C)$ of dimension $m'_j$. 

Write $V$ for the standard module of $G$, which is a real symplectic space of dimension $2m$ or a real non-degenerate quadratic space of dimension $2n$. 
We say that $\psi$ is weakly $G$-relevant if $V$ has a totally isotropic subspace of dimension equals that of  $\rho_{\mathrm b, \frac{1}{2}}$. This is equivalent to saying that either $G=\Sp _{2m}(\R)$, or $G=\SO (p,q)$ and $p,q\geq \dim\left(\rho_{\mathrm b, \frac{1}{2}}\right)$. When this is the case, there exists a flag
\[
\mathcal F: X_0:=\{0\}\subset X_1\subset \dots \subset X_{r'}
\]
of totally isotropic subspaces of $V$ such that 
\begin{equation}\label{flag}
  \dim X_j/X_{j-1}= m'_{j}\quad \textrm{ for all }j=1,2,\dots , r'. 
\end{equation}
Denote by $P_\mathcal F$ the parabolic subgroup of $G$ stabilizing $\mathcal F$. 

If $\rho$ is nonzero and has bad parity, then up to conjugation by $G$, there are precisely two flags as above. Exactly one of these two, to be denoted by $\mathcal F_\psi$, satisfies the following condition: the representation $\Ind_{P_{\mathcal F_\psi}}^G 1$ ($1$ stands for the trivial representation) has infinitesimal character $\chi_{\widehat{\mathcal O}_\psi}$. Here and henceforth ``$\Ind$" indicates the normalized smooth induction. In all the other cases when $\psi$ is weakly $G$-relevant, the above flag $\mathcal F$ is unique up to conjugation by $G$. We still use $\mathcal F_\psi$ to denote this flag $\mathcal F$. 

 In all  cases when $\psi$ is weakly $G$-relevant, we write 
 \[
  G_{\mathrm g}^*
  :=\left\{\begin{array}{ll}
  \Sp _{2m-\dim(\rho_{\mathrm b})}(\R), \quad &\textrm{if $G^*=\Sp _{2m}(\R)$};\smallskip\\
  \SO (n+\epsilon-\frac{1}{2}\dim(\rho_{\mathrm b}), n-\epsilon- \frac{1}{2}\dim(\rho_{\mathrm b})),\quad &\textrm{if $G^*= \SO (n+\epsilon,n-\epsilon)$}\\
  \end{array}
  \right. 
 \]
 and 
\[
  G_{\mathrm g}
  :=\left\{\begin{array}{ll}
  \Sp _{2m-\dim(\rho_{\mathrm b})}(\R), \quad &\textrm{if $G=\Sp _{2m}(\R)$};\smallskip\\
  \SO (p-\frac{1}{2}\dim(\rho_{\mathrm b}), q- \frac{1}{2}\dim(\rho_{\mathrm b})),\quad &\textrm{if $G= \SO (p,q)$}.\\
  \end{array}
  \right. 
 \]
Then the Levi quotient of $P_{\mathcal F_\psi}$ is naturally identified with 
\[
  \mathrm{GL}_{m_1'}(\R)\times \mathrm{GL}_{m_2'}(\R)\times \dots \times \mathrm{GL}_{m'_{r'}}(\R)\times G_{\mathrm g}.
\]
By \eqref{sharp}, there is a unique A-parameter $\psi_{\mathrm g}\in \Psi(G_{\mathrm g}^*)$ such that $\rho_{\psi_{\mathrm g}}\cong \rho_{\mathrm g}$.

 By \cite[Theorem 2.20]{BMSZ:2022}, $\Pi_{\widehat{\mathcal{O}}_{\psi}}(G) \neq \emptyset$ only when $\psi$ is weakly $G$-relevant, in which case there is an injection 
\[
\Pi_{\widehat{\mathcal{O}}_{\psi_{\mathrm g}}}(G_{\mathrm g}) \rightarrow
\Pi_{\widehat{\mathcal{O}}_{\psi}}(G), \quad \pi_{\mathrm g}\mapsto \mathrm{Ind}_{P_{\mathcal F_\psi}}^G  ((\boxtimes_{j=1}^{r'}\mathrm{sgn}^{\epsilon'_j}_{m'_j})\boxtimes \pi_{\mathrm g}),
\]
where $\mathrm{sgn}_{m'_j}$ denotes the sign character of $\mathrm{GL}_{m'_j}(\R)$. Then the following theorem follows from \eqref{areqabv} and the construction of $\Pi_{\psi}^{\Ar }(G)$ in \cite{MoeglinRenard:2020}.
  
\begin{theorem}\label{reduce}
   Suppose that $\psi$ is unipotent.  If $\psi$ is not weakly $G$-relevant, then $\Pi_{\psi}^{\Ar }(G)=\emptyset$. Otherwise the map
    \[
    \Pi_{\psi_{\mathrm g}}^{\Ar }(G_{\mathrm g})\rightarrow \Pi_{\psi}^{\Ar }(G), \quad \pi_{\mathrm g}\mapsto \mathrm{Ind}_{P_{\mathcal F_\psi}}^G  ((\boxtimes_{j=1}^{r'}\mathrm{sgn}^{\epsilon'_j}_{m'_j})\boxtimes \pi_{\mathrm g})
    \]
    is a well-defined bijective map. 
  Here $\mathrm{sgn}_{m'_j}$ denotes the sign character of $\mathrm{GL}_{m'_j}(\R)$. 
\end{theorem}

\subsection{Construction by theta lift}\label{subsec:construction}

Here we review theta lifts between real symplectic groups and real even orthogonal groups. Write $\R^{2m}$ for the standard module of the symplectic group $\Sp _{2m}(\R)$, and write $\R^{p,q}$ for the standard module of the even orthogonal  group $\O (p,q)$. As usual, $W_{m;p,q}:=\R^{2m}\otimes \R^{p,q}$ is a symlectic space and we form the Heisenberg group $\mathrm H(W_{m;p,q}):=W_{m;p,q}\times \R$ whose group multiplication is given by
\[
  (x,t)\cdot (x',t'):=\left(x+x', t+t'+\frac{\langle x, x'\rangle_{m;p,q}}{2}\right), \quad \textrm{for all $x, x'\in W_{m;p,q}$, $t,t'\in \R$}.  
\]
Here $\langle \,, \,\rangle_{m;p,q}$ denotes the symplectic form on $W_{m;p,q}$. Let $\omega_{m;p,q}$ be the smooth oscillator representation of $(\Sp _{2m}(\R)\times \O (p,q))\ltimes \mathrm H(W_{m;p,q})$ that is characterized  by the following properties: 
\begin{itemize}
    \item when restricted to  $\mathrm H(W_{m;p,q})$, it becomes an irreducible smooth Fr\'echet representation of moderate growth, with central character 
    \begin{equation}\label{eq:additive-character}
        \R\rightarrow \C^\times,\  x\mapsto e^{2\pi \sqrt{-1} x};
    \end{equation}
    where $e$ denotes Euler's number and $\pi$ denotes the  circumference ratio;
    \item for some (and hence all) Lagrangian subspace $X$ of $\R^{2m}$, there exists a nonzero continuous linear functional on $\omega_{m;p,q}$ that is fixed by $\O (p,q)\ltimes (X\otimes \R^{p,q})$. 
\end{itemize}
Note that the contragredient of $\omega_{m;p,q}$, which is denoted by $\check \omega_{m;p,q}$, can also be characterized by the same properties with \eqref{eq:additive-character} replaced by $x\mapsto e^{-2\pi \sqrt{-1} x}$.

For every irreducible Casselman-Wallach representation $\sigma$ of $\Sp _{2m}(\R)$, define the full theta lift 
\[
\check \Theta_{\Sp _{2m}(\R)}^{\O (p,q)}(\sigma):=(\omega_{m;p,q}\widehat{\otimes}\sigma)_{\Sp _{2m}(\R)},
\]
where a subscript group indicates the  Hausdorff co-invariant space (namely the maximal Hausdorff quotient representation on which the group acts trivially).
Similarly, for every irreducible Casselman-Wallach representation $\tau$ of $\O (p,q)$, define the {full theta lift} 
\begin{equation}\label{eq:Theta-Sp-O}
\check \Theta^{\Sp _{2m}(\R)}_{\O (p,q)}(\tau):=({\check \omega_{m;p,q}}\widehat{\otimes}\tau)_{\O (p,q)} ,
\end{equation}
which is a Casselman-Wallach representation of $\Sp _{2m}(\R)$.
Denote by $\check \theta_{\Sp_{2m}(\R)}^{\O(p,q)}(\sigma)$ and $\check \theta_{\O(p,q)}^{\Sp_{2m}(\R)}(\tau)$ the largest semisimple quotient of $\check \Theta_{\Sp_{2m}(\R)}^{\O(p,q)}(\sigma)$ and $\check \Theta_{\O(p,q)}^{\Sp_{2m}(\R)}(\tau)$ respectively, and we call them small theta lifts of $\sigma$ and $\tau$.
Howe proves that these small theta lifts are irreducible when they are non-zero \cite{Howe:1989}.
Note that our notation is slightly different from Howe's.
He uses 
\[\theta_{\Sp_{2m}(\R)}^{\O(p,q)}(\sigma): = \check \theta_{\Sp_{2m}(\R)}^{\O(p,q)}(\check \sigma) \quad
\textrm{ and } \quad
\theta^{\Sp_{2m}(\R)}_{\O(p,q)}(\tau): = \left(\check \theta^{\Sp_{2m}(\R)}_{\O(p,q)}(\tau) \right)^{\widecheck{\,}}\]
so that
$\sigma \boxtimes \theta_{\Sp_{2m}(\R)}^{\O(p,q)}(\sigma)$ and $\theta_{\O(p,q)}^{\Sp_{2m}(\R)}(\tau) \boxtimes \tau$ are quotients of $\omega_{m; p,q}$,
where $\check{\,}$ over a representation stands for its contragredient.

In view of Theorem \ref{reduce}, in the rest of this introduction we  assume that $\rho_\psi$ has good parity. We aim at constructing all representations in  $\Pi_{\psi}^{\Ar }(G)$ via theta lift. 
For this purpose,  besides special orthogonal groups, we also need to consider orthogonal groups. Set $G^{\sharp}:=\mathrm{O}(p,q)$ if $G=\SO (p,q)$.  
When this is the case, it follows from \cite[Proposition 12.1]{BMSZ:2023}, \cite{ABV:1992} and \eqref{areqabv} that every representation in $\Pi_{\psi}^{\Ar }(G)$ is invariant under the conjugation by $G^{\sharp}$. Thus by Clifford theory every representation in $\Pi_{\psi}^{\Ar }(G)$ extends to a representation of $G^{\sharp}$.  Denote by  $\Pi_{\psi}^{\Ar }(G^{\sharp})\subset \mathrm{Irr}(G^{\sharp})$ the set of all such extensions. Then we have a well-defined surjective  map
\begin{equation}\label{twotoone}
\Pi_{\psi}^{\Ar }(G^{\sharp})\rightarrow \Pi_{\psi}^{\Ar }(G), \quad \tau\mapsto \tau|_G. 
\end{equation}
If furthermore $n\neq 0$, then there are precisely two representations in each fibre of the above map. Moreover, these two representations are twists of each other by the determinant character.  In view of the surjective map \eqref{twotoone}, the problem of constructing the Arthur packet $\Pi_{\psi}^{\Ar }(G)$ is equivalent to the similar problem for $\Pi_{\psi}^{\Ar }(G^{\sharp})$.

Write 
\[\rho_\psi\cong \bigoplus_{j=1}^r \, \mathrm{sgn}^{\epsilon_j} \boxtimes S_{m_j}, \quad \textrm{where } \, r\geq 0,\, \epsilon_j \in \{0,1\},\, m_1\geq m_2\geq \dots \geq m_r\geq 1.\]
If $r=0$, then $G=\SO (0,0)$ and $\Pi_{\psi}^{\Ar }(G)$ is a singleton consisting of the trivial representation. When $r\neq 0$, we set
\[
  G^*_-:=\left\{\begin{array}{ll}
  \SO (m-\frac{m_1-1}{2}+\epsilon_1, m-\frac{m_1-1}{2}-\epsilon_1 ), \quad &\textrm{if $G^*=\Sp _{2m}(\R)$};\smallskip\\
  \Sp _{2n - m_1 - 1}(\R),\quad &\textrm{if $G^*= \SO (n+\epsilon,n-\epsilon)$},\\
  \end{array}
  \right. 
\]
and let $\psi_-\in \Psi(G^*_-)$ be  the unique A-parameter such that
\begin{equation}\label{psim}
  \rho_{\psi_-}\cong 
   \left\{\begin{array}{ll}
  \bigoplus_{j=2}^r \, \mathrm{sgn}^{\epsilon_j+\epsilon_1} \boxtimes S_{m_j}, \quad &\textrm{if $G^*=\Sp _{2m}(\R)$};\smallskip\\
  \bigoplus_{j=2}^r \, \mathrm{sgn}^{\epsilon_j+\epsilon+\epsilon_1} \boxtimes S_{m_j}, \quad &\textrm{if $G^*= \SO (n+\epsilon,n-\epsilon)$}.\\
  \end{array}
  \right. 
\end{equation}

The following is the main result of this article, which enables us to construct the Arthur packet $\Pi_{\psi}^{\Ar }(G)$ through iterated theta lift. We will use global method for the proof, which depends on \textit{the twisted weighted fundamental lemma} recently established \cite{Halleck:2026}.  

\begin{theorem}
\label{thm: main2}
 Suppose that $r\neq 0$ so that $G$ is not the trivial group $\SO (0,0)$. \begin{enumerate}[fullwidth, label=\rm{(\alph*)}]
\item If $G=\Sp _{2m}(\R)$, then the map 
\[\begin{aligned}
	\bigsqcup_{\substack{p,q\geq 0,\, p+q=2m+1-m_1,\\
		\frac{p-q}{2}\equiv \epsilon_1 \  (\mathrm{mod} \, 2)}}
	\Pi_{\psi_-}^{\Ar }(\mathrm{O}(p,q)) 	&
	\rightarrow	\Pi_{\psi}^{\Ar }(G)\sqcup\{\{0\}\},	\\
	\Pi_{\psi_-}^{\Ar }(\mathrm{O}(p,q)) \ni \tau 	&
	\mapsto \check \theta^{\Sp _{2m}(\R)}_{\O (p,q)}(\tau)
\end{aligned}\]
is  well-defined and induces a bijection between 
	\[\bigsqcup_{\substack{p,q\geq 0,\, p+q=2m+1-m_1,\\
		\frac{p-q}{2}\equiv \epsilon_1 \  (\mathrm{mod} \, 2)}}
	\left\{\tau\in  \Pi_{\psi_-}^{\Ar }(\mathrm{O}(p,q)) \Bigm |	
	\check  \theta_{\O(p, q)}^{\Sp_{2m}(\R)}(\tau)\neq\{0\}\right\} \ 
	\textrm{ and } \ \ 
	\Pi_{\psi}^{\Ar }(G).\]
\item  If $G = \SO (p,q)$, then the map
	\[\label{thetaso}
	\Pi_{\psi_{-}}^{\Ar }(\Sp _{2n-m_1-1}(\R))
	\rightarrow  
	\Pi_\psi^{\Ar }(G) \sqcup \{\{0\}\},\quad 
	\sigma	\mapsto 
	\left(\check \theta_{\Sp _{2n-m_1-1}(\R)}^{\O (p,q)}(\sigma)\otimes (1_{p,q}^{+,-})^{\epsilon_1}\right)|_G
	\]
is well-defined and induces a bijection between 
	\[\left\{\sigma\in \Pi_{\psi_{-}}^{\Ar }(\Sp _{2n-m_1-1}(\R)) 
	\mid 
	\check  \theta_{\Sp_{2n-m_1 -1}(\R)}^{\O(p, q)}(\sigma) \neq\{0\}\right\}\ 
	\textrm{ and } \ \ 
	\Pi_{\psi}^{\Ar }(G). 
\]
	Here $1_{p,q}^{+,-}$ denotes the character of $\O (p,q)$ whose restriction to the maximal compact subgroup $\O (p)\times \O (q)$ equals $1\boxtimes \det$,
	where $1$ denotes the trivial character of $\O (p)$ and $\det$ denotes the determinant character of  $\O (q)$ . 

\end{enumerate}

\end{theorem}

\begin{remark}
\label{rk: r=1}
If $r = 1$, then it is necessary that $\psi = 1 \boxtimes S_{m_1}$ and $G = \Sp(m_1 - 1)$. Hence, we are in case (a) of the above theorem, where $\O(p,q) = \O(0,0)$. Since $\Pi_\psi^\Ar(G) = \{{\rm triv }\}$ by definition (cf. Subsection \ref{subsec: A-packet-of-Sp-SO}), the theorem is trivial in this case.
\end{remark}

\begin{remark}
By using the Chevalley involutions for $\Sp_{2m}(\R)$, we know that the Arthur packet $\Pi^\Ar_\psi(\Sp_{2m}(\R))$ is stable under taking the contragredients.
Also note that every irreducible Casselman-Wallach representation of $\O(p,q)$ is self-dual.
\end{remark}

\begin{remark}
    In the setting of Theorem \ref{thm: main2}, $\check \theta_{\O(p,q)}^{\Sp_{2m}(\R)}(\tau) = \check \Theta_{\O(p,q)}^{\Sp_{2m}(\R)}(\tau)$ and
    $\check \theta_{\Sp_{2n-m_1-1}(\R)}^{\O(p,q)}(\sigma) = \check \Theta_{\Sp_{2n-m_1-1}(\R)}^{\O(p,q)}(\sigma)$, due to the main result of \cite{BMSZ:2023}.
\end{remark}

As a consequence of Theorem \ref{thm: main2}, we give a combinatorial parametrization of representations in $\Pi_{\psi}^{\Ar }(G)$ in Section~\ref{sec: parametrization}.  A combinatorial calculation of the associated cycles of these representations is given in  \cite{BMSZ:2023}. By using this calculation,  we show  that the representations in $\Pi_{\psi}^{\Ar }(G)$ are distinghuished by their associated cycles, as stated in the following theorem.

\begin{theorem}\label{ac}
The associated cycles of representations in $\Pi^{\Ar }_{\psi}(G)$ are different from each other.
\end{theorem}

	This paper is organized as follows. 
	In Section~\ref{sec: classical groups}, we review the definitions of Arthur packets for real classical groups in \cite{Arthur:2013}. 
	In Section \ref{sec: global-decomposition}, we show the representations concerned in Theorem \ref{thm: main2} are Archimedean components of automorphic representation attached to quadratic unipotent A-parameters.
	In Section~\ref{sec: proof} we prove 
Theorem~\ref{thm: main2} based on the preparations in Section \ref{sec: global-decomposition}.
	In Section~\ref{sec: parametrization}, we give a parametrization of representations in the unipotent Arthur packets and also compute their associated cycles. 
	As a consequence of the computation we prove Theorem \ref{ac}.

\subsection{Acknowledgement}

This project was started when three of the authors (Taiwang Deng, Chang Huang and Bin Xu) visited IASM at Zhejiang University in July 2023, and they have enjoyed the great working environment there. The authors also thank Jia-Jun Ma, Chen-Bo Zhu and Silin Yu for useful discussions about this work. 
Taiwang Deng  is supported by the National Natural Science Foundation
of China (Grant No.~12401013) and the Beijing Natural Science
Foundation (Grant No.~1244042). Binyong Sun was supported in part by National Key R \& D Program of China (Grant No. 2022YFA1005300) and New Cornerstone
Science Foundation. Bin Xu is supported by Ministry of Science and Technology of China (Grant No. 2021YFA1000700) and National Natural Science Foundation of China (Grant No.12571027).

\subsection{AI disclosure}
The authors used ReasLab (GLM-5.3) and Codex (GPT-6.2 Sol and GPT-6.3 Astra) to check spelling and grammar, to search for references, and to review drafts for possible logical gaps.
Moreover, the current definition in \eqref{eq:Theta-Sp-O} and proof of Lemma \ref{lem: spinor-relate-det} were suggested by GPT-6.2 Sol.
The final mathematical statements, proofs, and citations were checked by the authors, who assume full responsibility for the content.

\section{Arthur packets of classical groups}
\label{sec: classical groups}

In the cases of classical groups, namely when $G$ equals $\mathrm{GL}_n(\R)$, $\mathrm{GL}_n(\C)$, $\mathrm{U}(p,q)$, $\mathrm{SO}(p,q)$, $\mathrm{SO}_n(\C)$, $\mathrm{Sp}_{2n}(\R)$, or $\mathrm{Sp}_{2n}(\C)$ ($n,p,q\in \mathbb N$), ($G^*$ be the quasisplit form of $G$), the Arthur packet $\Pi_\psi^{\mathrm{Ar}}(G)$ with the desired property is defined in \cite[Section 2.2]{Arthur:2013} \cite{Mok:2014} \cite{K-M-S-W:2014} and \cite{MoeglinRenard:2020}. In this section, we review the definition in the case of  real general linear groups, real even special orthogonal groups, and real symplectic groups.

\subsection{General linear groups}
\label{subsec: A-packet-of-GL}

Suppose that $G^* = \mathrm{GL}_l(\mathbb{R})$ ($l\geq 0$) so that ${}^{L}G^{*}= \mathrm{GL}_l(\C)\times \mathrm{Gal}(\C/\R)$.  Then $\mathrm H^1(\R, G^*)=\{1\}$. We consider the pure inner twist $(G, \varphi, \delta) = (G^*, {\rm id}, {\rm triv})$, where $\rm id$ denotes the identity map, and ${\rm triv}$ denotes the trivial cocycle which takes constant value $1\in G^*$. 

 Let $\rho$ be a complex representation of $W_{\mathbb{R}} \times \mathrm{SL}_2( \mathbb{C})$ of dimension $l$. Assume that $\rho|_{\mathrm{SL}_2( \mathbb{C})}$
is algebraic and $\rho|_{W_\R}$ preserves a Hermitian inner product. The isomorphism classes of such representations are identified with the equivalent classes of A-parameters of $\mathrm{GL}_l(\R)$. 
When no confusion is possible, we will not distinguish a representation with its underlying vector space. 
Define the associated Langlands parameter to be 
\[
\phi_\rho: W_{\mathbb{R}}  \rightarrow \mathrm{GL}(\rho), \quad x\mapsto \rho\left(x, \begin{bmatrix}  |x|^{\frac{1}{2}} & 0\\  0 & |x|^{-\frac{1}{2}}
\end{bmatrix}
 \right),
\]
where $|\,\cdot\,|: W_\R\rightarrow \R^\times_+$ is the norm map that extends the normalized absolute value on $\C^\times$. Write $\pi_\rho$ for the irreducible Casselman-Wallach representation of $\mathrm{GL}_l(\R)$ with Langlands parameter $\phi_\rho$, and we define the Arthur packet $\Pi_\rho^{\mathrm{Ar}}(G)$ to be the singleton $\{\pi_\rho\}$.

Write 
\[
J = \begin{bmatrix} &&& 1 \\ &&-1& \\ & \iddots && \\ (-1)^{l-1} &&&
\end{bmatrix}
\in \mathrm{GL}_l(\R).
\]
Define an automorphism 
\[
\tau : \mathrm{GL}_l(\R)\rightarrow \mathrm{GL}_l(\R),\quad  g\mapsto J\, {}^{t}\!g^{-1}J^{-1}, 
\]
where the supscript $t$ indicates the transpose of the matrix. Write $G^\tau\subset G$ for the group of  $\tau$-fixed points, which is a split orthogonal group when $l$ is odd and a symplectic group when $l$ is even. Fix a $\tau$-stable Whittaker datum $\mathfrak{w}_l$ of $G=\mathrm{GL}_l(\R)$. When $l$ is odd, such a Whittaker datum is unique up to conjugation by $G^\tau$, and when $l$ is even , there are precisely two $G^\tau$-conjugacy classes of such  Whittaker data. 

Note that 
\[
\textrm{$\pi_\rho
$ is self-dual}\Longleftrightarrow \textrm{$\rho$ is self-dual} \Longleftrightarrow \pi^{\tau}_{\rho} \cong \pi_{\rho},
\]
where $\pi^{\tau}_{\rho}$ denotes the $\tau$-twist of $\pi_\rho$. When this is the case, there are precisely two extensions of the representation $\pi_{\rho}$ of $G$ to a representation of  $G \rtimes \langle \tau \rangle$. 
Let $\pi^{+}_{\rho, \mathfrak{w}_l}$ denote the one defined by Whittaker normalization associated to $\mathfrak w_l$ (\cite{Arthur:2013},Section 2.2).

\subsection{Symplectic groups and even special orthogonal groups}\label{subsec: A-packet-of-Sp-SO}
Let the notation be as in Section \ref{sec:osp} so that $G=\mathrm{Sp}_{2m}(\R)$ or $\mathrm{SO}(p,q)$. The standard representation $\mathrm{St}$ yields an $L$-group homomorphism 
\[
 {}^{L}G^{*}\rightarrow {}^{L}\mathrm{GL}_l(\R),
\]
where $l=2m+1$ or $2n$ respectively when $G=\mathrm{Sp}_{2m}$ or $\mathrm{SO}(p,q)$, and ${}^{L}\mathrm{GL}_l(\R))=\mathrm{GL}_l(\C)\times\mathrm{Gal}(\C/\R)$ is the L-group of $\mathrm{GL}_l(\R)$.

Let $\SC{G}$ be the $\C$-vector space spanned by stable characters of $G$, and $\TC{\GL_l(\R)}{\tau}$ be the $\C$-vector space spanned by restriction of characters of $\GL_l(\R) \rtimes \langle \tau \rangle$ to $\GL_l(\R) \tau$.
Each element of $\SC{G}$ or $\TC{\GL_l(\R)}{\tau}$ is represented by a locally  integrable function on $G$ or $\GL_l(\R)\tau$ respectively that is real analytic when restricted to the open subset of the regular semisimple elements.
Write 
\[
  \Tran: \SC{G^*}\rightarrow \TC{\GL_l(\R)}{\tau}
\]
for the twisted spectral endoscopy transfer defined in \cite[IV.3.3]{MW1:2016}, which depends on the choice of the Whitaker datum $\frak w_l$. 

For $\rho$ in Section~\ref{subsec: A-packet-of-GL}, let $\eta_\rho^\tau\in  \TC{\GL_l(\R)}{\tau}$ denote  the restriction of the character of $\pi^{+}_{\rho, \mathfrak{w}_l}$ to $\mathrm{GL}_l(\R)\tau$. 
When $G^*=\mathrm{SO}(n-\epsilon, n+\epsilon)$, the group $\mathrm{O}(n-\epsilon, n+\epsilon)/\mathrm{SO}(n-\epsilon, n+\epsilon)$ acts on $\SC{G^*}$ via conjugation. 

\begin{theorem}\label{thmtr}
Suppose that $\rho$ preserves a $W_\R\times \mathrm{SL}_2(\C)$-invariant non-degenerate symmetric bilinear form,  and $\det\rho$ is trivial if and only if $G^*$ is  split.  Then there is a unique element $\eta_\rho^{G^*}\in \SC{G^*}$ independent of $\mathfrak{w}_l$ such that 
\begin{itemize}
    \item $
  \Tran(\eta_\rho^{G^*})=\eta_\rho^\tau$, and
  \item 
  $\eta_\rho^{G^*}$ is fixed by $\mathrm{O}(n-\epsilon, n+\epsilon)/\mathrm{SO}(n-\epsilon, n+\epsilon)$ if $G^*=\mathrm{SO}(n-\epsilon,n+\epsilon)$. 
\end{itemize}  
\end{theorem}
\begin{proof}
If $G^* = \Sp_{2n}(\R)$ then this is exactly the conclusion of \cite[Theorem 2.2.1]{Arthur:2013}.
If $G^* = \SO(n- \epsilon, n+ \epsilon)$ then this can be deduced from \cite[Theorem 2.2.1]{Arthur:2013}; see Remark \ref{rmk: char-of-A-packet}. 
\end{proof}
Write 
\[
  \Tran_G: \SC{G^*}\rightarrow \SC{G}
\]
for the spectral endoscopy transfer defined in \cite[IV.3.3]{MW1:2016}, which can also be characterized by the equality
\[
 \Tran_G(f)(x)=e(G)\cdot f(x^*)
\] 
for all $f\in \SC{G^*}$ and all strongly regular semisimple elements $x^*\in G^*$ and $x\in G$, whose stable conjugacy classes correspond to each other through the isomorphism $G(\C) \rightarrow G^*(\C)$. Here 
\[e(G)=(-1)^{\frac{\dim G^*/K^*-\dim G/K}{2}}\]
denotes the Kottwitz sign of $G$ (\cite{K83}), $K^*$ and $K$ denote  maximal compact subgroups of $G^*$ and $G$ respectively.
Denote  
\[
\eta_\rho^G:=\Tran_G(\eta_\rho^{G^*}),
\]
where $\rho$ and $\eta_\rho^{G^*}$ is as in Theorem \ref{thmtr}. 

We now further assume that $\rho$ is unipotent. As a consequence of \cite{Moeglin:2017}, we can define the unipotent Arthur packet $\Pi_\rho^{\mathrm{Ar}}(G)\subset \mathrm{Irr}(G)$ to be the finite set of the irreducible representations that has nonzero coefficient in the linear expansion of $\eta_\rho^{G}$. 
Let $\psi$ be a unipotent A-parameter of $G^*$ as in the Introduction. Then we have the representation $\rho_\psi$ and the unipotent Arthur packet $\Pi_\psi^{\mathrm{Ar}}(G)\subset \Pi_{\rho_\psi}^{\mathrm{Ar}}(G)$ as in the Introduction.



\section{Quadratic unipotent Arthur packet}\label{sec: global-decomposition}
	We use a global argument motivated by Arthur and M{\oe}glin to prove Theorem \ref{thm: main2}.
	For this purpose, we need to study Arthur's global result on the decomposition of the discrete spectrum, which is reviewed in this section.

\subsection{Local Arthur packet in anti-tempered case}\label{subsec: anti-tempered-A-packet}
	In this subsection, let $F = \Q_p$.
	The Arthur packet theory for classical groups over $F$ can be formulated similarly to the Archimedean case as in Subsection \ref{subsec: Arthur packets}.
	We concentrate particularly on the case where the A-parameter $\psi$ is \textit{anti-tempered}.

	Let $G^*$ be either $\Sp_{2m}$ or a quasi-split special orthogonal group $\SO(V^*)$ for some even-dimensional orthogonal space $V^*$ over $F$.
	Denote its complex dual group by $\D G^*$, and its L-group $\D G^* \rtimes \Gal_F$ by $\L G^*$, where $\Gal_F  = \Gal(\bar F/ F)$ is the absolute Galois group of $F$.
	An A-parameter of ${G^*}$ is a continuous homomorphism $\psi: W_F \times \SL_2(\C) \times \SL_2(\C) \to \L {G^*}$ that is algebraic on both $\SL_2(\C)$, commutes with the natural homomorphism to $\Gal_F$, and has bounded image on $W_F$.
	Here $W_F$ is the Weil group of $F$.
	Denote the component group of $\Cent(\D {G^*}, \psi)$ by $A_\psi$, and the component group of $\Cent(\D G^*)^{\Gal_F}$ by $A_{G^*}$.
	There is a natural homomorphism $A_{G^*} \to A_\psi$.

	Let $(G, \varphi, \delta)$ be a pure inner twist of $G^*$.
	When $G^* = \Sp_{2m}$, it is the trivial twist of $G^*$ such that $G = \Sp_{2m}$.
	When $G^* = \SO(V^*)$, we have $G = \SO(V)$, where $V$ is an orthogonal space over $F$ with the same dimension and discriminant as $V^*$.
	Then $G$ has the same L-group and A-parameter as $G^*$.

	Recall the Kottwitz map $\mathrm H^1(F,  G^{*}) \to  \Hom (A_{G^*}, \mathbb C^\times)$.
	Denote by $\chi_\delta:A_{G^*}\rightarrow \mathbb C^\times $ the image of the cohomology class $[\delta]$ under the Kottwitz map.
	When $G^* = \Sp_{2m}$, $A_{G^*}$ is trivial, and $\chi_\delta$ is also trivial.
	When $G^* = \SO(V^*)$ and $A_{G^*} = \{\pm 1\}$, $\chi_\delta$ is determined by $\Witt(V): =\chi_\delta(-1)$, which is the product of Hasse invariants of $V$ and $V^*$, and is called the \textit{normalized Hasse invariant} in \cite[Subsection 2.2]{MoeglinRenard:2018}. As in the Archimedean case, we define $\Rep(A_\psi, \chi_\delta)$ to be the set of isomorphism classes of finite-dimensional complex representations of $A_\psi$ whose pull-back to $A_{G^*}$ equals the scalar multiplication by $\chi_\delta$, and $\Irr {A_\psi, \chi_\delta}$ to be its subset consisting of the isomorphism classes of irreducible representations.

	Let $\psi$ be an anti-tempered A-parameter, i.e., it is trivial on the first $\SL_2(\C)$.
    If $G= \SO(V)$ where $V$ is an orthogonal space of dimension $2n$, we require $\psi$ to be
     $\O(2n, \C)$-stable, namely its $\SO(2n, \C)$-conjugacy class is invariant under
     $\O(2n, \C)$-conjugation.
    Then one can associate a finite subset $\Pi_\psi^\Ar(G):=\Pi_\psi^\Ar(G,\varphi,\delta)\subset \Irr{G(F)}$ consisting of irreducible unitarizable representations, called the Arthur packet, together with a bijection
\begin{equation}\label{nonarchap}
	\Pi_\psi^\Ar(G) \rightarrow \Irr{A_\psi, \chi_\delta}, \quad \pi \mapsto \epsilon_{\pi}
	\end{equation}
	which depends on a Whittaker datum $\mathfrak{w}$ of $G^{*}$ (cf. \cite[Theorem 1.5.1]{Arthur:2013} \cite[Theorem 4.1]{MoeglinRenard:2018}).

    When $G = \SO(V)$ and $\psi$ is an $\O(2n, \C)$-stable anti-tempered A-parameter of $G$, the representations in $\Pi^\Ar_\psi(G)$ are all $\O(V)$-stable.
    This can be dudeced as follows.
    Let $\phi= \widehat \psi: W_F \times \SL_2(\C) \times \SL_2(\C) \to \L G$ be given by $\phi(w, g_1, g_2) = \psi(w, g_2, g_1)$.
    The results of Arthur and M{\oe}glin-Renard also yield a bijection $\Pi^\Ar_\phi(G) \to \Irr{A_\phi, \chi_\delta}$, and 
    the representations in $\Pi^\Ar_\psi(G)$ can be obtained from the tempered L-packet $\Pi^\Ar_\phi(G)$ by Aubert-Zelevinsky involution.
    Since $\psi$ is $\O(2n, \C)$-stable, $\phi$ is also $\O(2n, \C)$-stable.
    Then all representations in $\Pi^\Ar_\phi(G)$ are $\O(V)$-stable, according to \cite[Theorem 4.4(7) and Theorem A.2(4)]{ChenZou:2021}.
    It follows easily from the definition that Aubert-Zelevinsky involution commutes with $\O(V)$-conjugation, so we conclude from the above results that all representations in $\Pi^\Ar_\psi(G)$ are $\O(V)$-stable.

\subsection{Global decomposition}
	In this subsection, we proceed to the global setting.
	We review the definition of \textit{quadratic unipotent A-parameter}, and the decomposition of  discrete automorphic spectrum associated to such global A-parameters.

	Let $G^* = \Sp_{2m}$ or $\SO(V_0)$ be quasi-split over $\Q$, where $V_0$ is a $2n$-dimensional orthogonal space over $\Q$.
	By quadratic unipotent A-parameter of $G^*$ we mean a formal sum 
    \[
    \psi = (\eta_1 \boxtimes S_{m_1}) \boxplus \cdots \boxplus (\eta_r \boxtimes S_{m_r}),
    \] 
    where $\eta_1, \cdots, \eta_r: \Q^\times \backslash \A^\times \to \{\pm 1\}$ are quadratic characters and $m_1 \geqslant \cdots \geqslant m_r>0$ are odd integers.
	Moreover, when $G^* = \Sp_{2m}$, we require that $\sum_{i=1}^r m_i = 2m+1$ and $\prod_{i=1}^r \eta^{m_i}_i = \prod_{i=1}^r \eta_i$ is trivial, and when $G^* = \SO(V_0)$, we require that $\sum_{i=1}^r m_i = 2n$ and $\prod_{i=1}^r \eta^{m_i}_i = \prod_{i=1}^r \eta_i$ is the discriminant character of $V_0$.
	This terminology is from \cite[Subsection 3.3]{Moeglin:2017}, and our notation follows \cite{Arthur:2013}.
	For convenience, let $N = 2m+1$ if $G^* = \Sp_{2m}$, and let $N = 2n$ if $G^* = \SO(V_0)$.

	For each place $v$ of $\Q$, we define the local component $\psi_v$ of $\psi$ to be an A-parameter of $G^*_v: = G^*(\Q_v)$ as follows.
	Let $\eta_{i, v} : \Q_v^\times \to\{ \pm 1\}$ be the local component of $\eta_i$, and denote again by $\eta_{i, v}: W_{\Q_v} \to \{\pm 1\}$ its pullback along the reciprocity map $W_{\Q_v} \to \Q_v^\times$.
	When $v = \infty$, $\Q_\infty = \R$ and we get $\psi_\infty: W_\R \times \SL_2(\C) \to \L G^*_\infty$ from the representation
\[
\rho_{\psi_{\infty}} := \bigoplus_{i=1}^r \eta_{i, \infty} \boxtimes S_{m_i}
\]
	cf. \eqref{sharp};
    this is a unipotent A-parameter with good parity.
    When $v$ is non-Archimedean, $\L G^*_v$ also has a natural homomorphism into $\GL_N(\C)$, and we get an A-parameter $\psi_v: W_v \times \SL_2(\C) \times \SL_2(\C) \to \L G_v^*$ from the representation
\[
\rho_{\psi_v} := \bigoplus_{i=1}^r \eta_{i, v} \boxtimes S_1 \boxtimes S_{m_i}
\]
 as in the real case;
 this is an $\O(2n, \C)$-stable anti-tempered A-parameter.
	Let $(G, \varphi, \delta)$ be a pure inner twist of $G^*$.
	When $G^* = \Sp_{2m}$, it is the trivial twist of $G^*$ such that $G = \Sp_{2m} =G^*$.
	When $G^* = \SO(V^*)$ and $G = \SO(V)$, where $V$ is an orthogonal space over $\Q$ with the same dimension and discriminant as $V$, the homomorphism $\varphi: G \to G^*$ and the 1-cocycle $\delta  \in Z^1(F, G^*)$ are induced by an isomorphism $V \otimes \bar F \to V_0 \otimes \bar F$.
	For each place $v$ of $\Q$, we have an Arthur packet $\Pi_{\psi_v}^\Ar(G_v)  = \Pi_{\psi_v}^\Ar(G_v, \varphi_v, \delta_v) \subset \Irr{G_v}$, and a parametrization map 
    \[
    \Pi_{\psi_v}^\Ar(G_v) \to \Irr{ A_{\psi_v}, \chi_{\delta_v}}, \quad \pi_v \mapsto \epsilon_{\pi_v},
    \] 
    as described in Subsections \ref{subsec: Arthur packets} and \ref{subsec: anti-tempered-A-packet}.

	Let $v$ be a non-Archimedean place such that both $G_v$ and $\rho_{\psi_v}$ are unramified;
    there are only finitely many places not in this case.
    The Arthur packet $\Pi_{\psi_v}(G_v)$ contains a distinguished unramified representation, which is the unique unramified representation belongs to the unramified L-packet $\Pi_{\phi_{\psi_v}}(G_v) \subset \Pi_{\psi_v}(G_v)$ \cite[Proposition 7.4.1]{Arthur:2013}, where $\phi_{\psi_v}$ is the pull-back of $\psi_v$ along
    \[W_F \times \SL_2(\C)  \to W_F \times \SL_2(\C) \times \SL_2(\C), \quad 
    (w, g) \mapsto (w, g, \begin{pmatrix}
        |w|_F^{\frac 1 2}   &   \\
            &|w|_F^{-\frac 1 2}
    \end{pmatrix}).\]
    Under the parametrization $\Pi_{\psi_v}(G_v) \to \D A_{\psi_v}$,
    this unramified representation is sent to the trivial character \cite[Theorem 1.5.1(a)]{Arthur:2013}.

	Now we define $L^2_{\disc,  \psi}( G) \subset L^2(G(\Q) \backslash G(\A))$, the discrete spectrum associated to $ \psi$, as follows.
	Consider an irreducible subrepresentation $\pi$ of $L^2( G(\Q) \backslash  G(\A))$.
	There is a restricted tensor product decomposition $\pi = \otimes_v' \pi_v$ and a finite set $S$ of places of $\Q$, such that
\begin{itemize}
\item
	$\forall$ place $v$ of $\Q$, $\pi_v$ is an irreducible representation of $G(\Q_v)$,
\item
	$S$ contains the infinite place $\infty$, and $\forall v\not \in S$, $\pi_v$ is unramified.
\end{itemize}
	In particular, $\forall v \not \in S$, we can take the Satake parameter $c(\pi_v)$ of $\pi_v$ via the Satake isomorphism given in \cite[Theorem 3]{Satake:1963}, which is a semisimple $\D{G_v}$-conjugacy class in $\D {G_v} \rtimes {\rm Frob}_v$.
	Denote the family of semisimple conjugacy classes $\{c(\pi_v) \mid v \not \in S\}$ by $c^S(\pi)$.

	For an arbitrary finite set $S$ of places of $\Q$ that contains $\infty$ and all ramified places of $G$, define $\Sat^S( G)$ to be the set of families of semisimple conjugacy classes $c^S = \{c_v \subset \D{G_v} \rtimes \mathrm{Frob}_v \mid v\not \in S\}$.
	If $S\subset S'$, then there is a natural map $\Sat^S( G) \to \Sat^{S'}( G)$.
	Take the direct limit over all such $S$, and we obtain $\Sat( G)$.
	Any square integrable automorphic representation $\pi$ of $ G$ has a well-defined parameter $c(\pi) \in \Sat( G)$.
    
	For the quadratic unipotent A-parameter $\psi = (\eta_1 \boxtimes S_{m_1} ) \boxplus \cdots \boxplus (\eta_r \boxtimes S_{m_r})$, we define $c( \psi) \in \Sat(\GL_N)$ as follows.
	For each non-Archimedean place $v$ of $\Q$, denote the uniformizer and residue cardinality of $\Q_v$ by $\varpi_v$ and $q_v$ respectively.
	The Satake parameters of unramified representations of $\GL_N(\Q_v)$ can be identified with semisimple $\GL_N(\C)$-conjugacy classes in $\GL_N(\C)$.
	Take a finite set $S$ of places of $\Q$ such that $\forall v\not \in S$, $v$ is non-Archimedean and $\eta_{i, v}: \Q_v^\times \to \{\pm 1\}$ is unramified.
	Then let
\[c_v(\eta_i \boxtimes S_{m_i}) = \begin{pmatrix}
	q_v^{\frac{m_i -1}2} \eta_{i, v}(\varpi_v)	&	&	\\
		&\ddots 	&	\\
		&	&q_v^{-\frac{m_i -1}2} \eta_{i, v}(\varpi_v)
	\end{pmatrix},\quad
	c_v( \psi) = \begin{pmatrix}
	c_v(\eta_1 \boxtimes S_{m_1})	&	&	\\
		&\ddots 	&	\\
		&	&c_v(\eta_r \boxtimes S_{m_r})
	\end{pmatrix},\]
	and define $c( \psi)$ to be the image of $c^S( \psi) = \{c_v(  \psi) \mid v\not \in S\}$ in $\Sat(\GL_N)$.
	According to the \textit{strong multiplicity one property} proved in \cite[Theorem 4.4]{JacquetShalika:1981}, $c( \psi)$ determines $ \psi$ uniquely up to permutation of factors.

	Since $\L G_v = \L G^*_v$ has a natural homomorphism to $\GL_N(\C)$, we have the map $\Sat(G) \to \Sat(\GL_N)$.
	We say a square-integrable automorphic representation $\pi$ of $G$ has a global A-parameter $\psi$, if the image of $c(\pi)$ in $\Sat(\GL_N)$ coincides with $c(\psi)$.
	Now we can define $L^2_{\disc,  \psi}( G) \subset L^2_{\disc}(G)$ to be the (Hilbert) direct sum of irreducible subrepresentations that have the global A-parameter $\psi$.

	The structure of $L^2_{\disc,  \psi}( G)$ can be described as follows.
By the global class field theory, we can associate each $\eta_{i}$ with a character of the global Weil group $W_{F}$. Then $\psi$ becomes a representation of $W_{F} \times SL_{2}(\mathbb{C})$, which determines a $\widehat{G}$-conjugacy class of homomorphisms $\psi_{G}: W_{F} \times SL_{2}(\mathbb{C}) \rightarrow \L{G}$ as in the local case. Define $S_{\psi} = {\rm Cent}_{\D{G}}(\psi_{G})$ and $A_{\psi} = \pi_0(S_{\psi})$. Then there is a natural homomorphism
\[
A_{\psi} \rightarrow \prod_{v} A_{\psi_{v}}.
\]
	Take the set
\[\Pi^\Ar_{{\psi}}({G}) := \{\otimes_v' \pi_v \mid 
		\pi_v \in \Pi_{ \psi_v}^\Ar( G_v)
        \textrm{ and }
		\pi_v \in \Pi_{\phi_{\psi_v}} \textrm{ is unramified for all but finitely many } v\}.\]
	For any $\pi \in \Pi^\Ar_{{\psi}}({G})$, the (external) tensor product $\otimes_{v} \epsilon_{\pi_{v}}$ is well-defined since $\epsilon_{\pi_v}$ is trivial for all but finitely many $v$;
    denote its pullback along the above homomorphism by $\epsilon_{\pi} \in \Irr{A_{ \psi}}$. We say $\psi$ is elliptic if $S_{\psi}$ is finite, i.e., the irreducible subrepresentations $\eta_i \boxtimes S_{m_i}$ are not isomorphic to each other. 

\begin{theorem}\label{thm: global-A-packet}
If $\psi$ is an elliptic quadratic unipotent A-parameter, then
	there is a decomposition
\[L^{2}_{\disc, {\psi}}(G) = \bigoplus_{\substack{\pi \in \Pi^\Ar_{{\psi}}({G}), \\ \epsilon_{\pi }= 1}} \pi.\]
\end{theorem}
\begin{proof}
	When $G = \Sp_{2m}$ or $\SO(V_0)$, this follows from \cite[Theorem 1.5.2 and Corollary 3.4.3]{Arthur:2013}.
	When $G = \SO(V)$, i.e., the pure inner form of $\SO(V_0)$, we will give a direct proof in Appendix \ref{sec: unipotent-Arthur-packet-of-SO(even)} by using the trace formula together with the local character relation established in \cite{MoeglinRenard:2018}.
\end{proof}

\subsection{Globalization}
	Let $G = \Sp_{2m}(\R)$ or $\SO(p, q)$, and $\psi$ be a unipotent A-parameter with good parity.
	In this subsection we give an application of the global decomposition.
\begin{lemma}\label{lem: globalization-Sp}
	For any $\pi \in \Pi^\Ar_\psi(G)$, there exists a symplectic or even speical orthogonal   group $\dot G$ over $\Q$, an elliptic quadratic unipotent A-parameter $\dot \psi$ of $\dot G$, and $\dot \pi = \otimes'_v \dot \pi_v \subset L^2_{\disc, \dot \psi}(\dot G)$ such that $\dot G_\infty = G$, $\dot \psi_\infty = \psi$, and $\dot \pi_\infty \cong \pi$.
\end{lemma}

\begin{proof}

	We first globalize $\psi$ to $\dot \psi:= (\eta_1 \boxtimes S_{m_1}) \boxplus \cdots \boxplus (\eta_r \boxtimes S_{m_r})$.
	Fix a non-Archimedean place $u$ of $\Q$, and write $\sgn_u: \Q_u^\times \to \{\pm 1\}$ for the unique non-trivial unramified quadratic character.
	It is easy to find distinct quadratic characters $\eta_1, \cdots, \eta_r: \Q^\times \backslash \A^\times \to \{\pm 1\}$ such that $\forall i =1, \cdots, r$, $\eta_{i, \infty} = \sgn^{\epsilon_i}$, and $\eta_{i, u} = \sgn_u^{\epsilon_i}$.
	If $G = \Sp_{2m}(\R)$, then we also require that $\prod_{i=1}^r \eta_i$ is trivial.

	Then we globalize $G$ to an algebraic group $\dot G$ over $\Q$ as follows.
	If $G = \Sp_{2m}(\R)$, then $\dot G = \Sp_{2m}$.
	If $G= \SO(p, q)$, then $\dot G = \SO(V)$, where $V$ is an orthogonal space over $\Q$ such that
\begin{itemize}
\item
	its dimension $\dim V = p+q$, its discriminant character $\disc V = \prod_{i=1}^r \eta_i$,
\item
	the signature of $V \otimes \R$ is $(p, q)$,
\item the normalized Hasse invariant $\Witt(V \otimes \Q_v) = 1$ if $v\not = u$ is non-Archimedean and $\Witt(V \otimes \Q_u) = \Witt(V \otimes \Q_\infty)$,
\end{itemize}
	To see why such a $V$ exists, we refer to \cite[Proposition 7 in Subsection 4.3]{Serre:1973}.

	It is easy to see that $\dot \psi$ is an elliptic quadratic unipotent parameter of $\dot G = G$, and its Archimedean component $\dot \psi_\infty$ is exactly $\psi$.
	Moreover, we can identify $A_{\dot{\psi}_{u}} \cong A_{\dot{\psi}_{\infty}}$, so that the diagram 
\[
\xymatrix{{\rm Irr}(A_{\dot{\psi}_{u}}) \ar[rr]^{\cong} \ar@{^{(}->}[rd] && {\rm Irr}(A_{\dot{\psi}_{\infty}}) \ar@{_{(}->}[ld] \\
& {\rm Irr}(A_{\dot{\psi}}) &
}
\]
commutes.
Under the identification $\Cent(\D{G_u})^{\Gal_{\mathbb{Q}_{u}}} = \Cent(\D{G_\infty})^{\Gal_{\mathbb{R}}}$, we have $\chi_{\delta_u} = \chi_{\delta_\infty}$.
	For $\pi \in \Pi^\Ar_{\psi}(G)$, we take $\dot{\pi} = \otimes'_{v} \dot \pi_v  \in \Pi_{\dot \psi}^\Ar (\dot G)$ as follows:
\begin{enumerate}[label=(\alph*)]
\item
	$\dot{\pi}_\infty = \pi$;

\item
	at the place $u$, choose $\dot{\pi}_{u} \in \Pi^\Ar_{\dot{\psi}_{u}}(\dot{G}_{u})$ such that $\epsilon_{\dot{\pi}_{u}} = \epsilon_{\dot \pi_\infty}$ under the identification $\Irr{A_{\dot \psi_u}, \chi_{\delta_u}} = \Irr{A_{\dot \psi_\infty}, \chi_{\delta_\infty}}$;

\item
	$\forall v \notin \{u, \infty\}$, choose $\dot{\pi}_{v} \in \Pi^\Ar_{\phi_{\dot{\psi}_{v}}}(\dot{G}_{v})$ such that $\epsilon_{\dot{\pi}_{v}}$ is the trivial character \cite[Proposition 7.4.1]{Arthur:2013}.
\end{enumerate}
	Due to our choice, $\epsilon_{\dot \pi} =1$, so $\dot \pi$ must be a constituent of $L^2_{\disc, \dot \psi}(\dot G)$ according to Theorem \ref{thm: global-A-packet}.
	The Archimedean component of $\dot \pi$ is exactly $\pi$ as required.
\end{proof}

	Suppose $G = \SO(p, q)$ and then globalize $\psi$, $G$ to $\dot \psi$, $\dot G = \SO(V)$ as in the above proof. Let $\dot{G}^{\sharp} = O(V)$. There is a $\dot{G}^{\sharp}(\A)$-equivariant isomorphism 
    \[
    L^{2}_{\disc}(\dot{G}^{\sharp}) \cong \Ind^{\dot{G}^{\sharp}(\A)}_{\dot{G}^{\sharp}(\mathbb{Q})\dot{G}(\A)} L^{2}_{\disc}(\dot{G}).
    \]
    We define
    \[
    L^{2}_{\disc, \dot{\psi}}(\dot{G}^{\sharp}) := \Ind^{\dot{G}^{\sharp}(\A)}_{\dot{G}^{\sharp}(\Q)\dot{G}(\A)} L^{2}_{\disc, \dot{\psi}}(\dot{G}).
    \]

\begin{corollary}\label{lem: globalization-O}
	Let $V$, $\dot \psi$ be as in Lemma \ref{lem: globalization-Sp}.
	For any $\pi \in \Pi^\Ar_\psi(\O(p, q))$, there exists $\dot \pi = \otimes_v' \dot \pi_v \subset L^2_{\disc, \dot \psi}(\O(V))$ such that $\dot \pi_\infty \cong \pi$.
\end{corollary}
\begin{proof}
	By the previous lemma, we can globalize $\sigma: = \pi|_{\SO(p, q)}$ to $\dot \sigma \subset L^2_{\disc, \dot \psi}(\dot G)$.
	Let $\dot \pi$ be an irreducible subrepresentation of $\Ind_{\dot G(\A) \dot{G}^{\sharp}(\Q) }^{\dot{G}^{\sharp} (\A)} \dot \sigma$, then it lies in $L^2_{\disc, \dot \psi}(\dot{G}^{\sharp})$, and its Archimedean component $\dot \pi_\infty$ coincides with $\pi$ when restricted to $\SO(p, q) \subset \O(p, q)$.
	After twisting by characters of $\dot G(\A)\dot{G}^{\sharp}(\mathbb{Q}) \backslash \dot{G}^{\sharp}(\A)$, we will obtain $\dot \pi_\infty = \pi$.
\end{proof}

\subsection{Spinor norm and modified theta lift}\label{subsec: spinor-norm}
	In this subsection, we introduce the notion of modified theta lift following \cite{Moeglin:2017}. Let $F$ be a local field and let $V$ be an orthogonal space over $F$ of dimension $2n$.
	Following \cite[Definition 3.4, Chapter 9]{Scharlau:1985}, we have the spinor norm $\spn: \O(V) \to F^\times/ (F^\times)^2$.
	One checks from this definition that ${\rm sgn} \circ \spn$ coincides with $1_{p, q}^{+, -}$ when $\O(V) = \O(p, q)$.
	The following property reveals the importance of spinor norm for local Arthur packets of orthogonal groups, whose proof will be sketched in Appendix \ref{app: spinor-norm}.
\begin{lemma}\label{lem: twist-by-sgn}
	Fix a quadratic character $\eta: F^\times/(F^\times)^2 \to \{\pm 1\}$, and regard it also as a character of $W_F$ via the reciprocity map $W_F \to F^\times$.
	Suppose $F=\R$ and $\psi$ is unipotent with good parity, or $F= \Q_p$ and $\psi$ is anti-tempered and $\O(2n, \C)$-stable. Then $\Pi_\psi(\SO(V)) \otimes ( \eta \circ \spn ) = \Pi_{\psi \otimes \eta}(\SO(V))$, where $\psi \otimes \eta$ is defined by $\rho_{\psi \otimes \eta} = \rho_\psi \otimes \eta$.
\end{lemma}

	In the rest of this subsection we fix $\eta$ to be the discriminant character of $V$.
	Let $W = F^{2m}$ be the standard symplectic space over $F$.
	Choose an additive character of $F$, then there is a unique Weil representation $\omega_{W; V}$ defined on the metaplectic covering of $\Sp(W \otimes V)$.
	The reductive dual pair $(\Sp(W), \O(V))$ splits in this metaplectic covering; then the Weil representation can be restricted to $\Sp(W) \times \O(V)$.
	For an irreducible representation $\sigma$ of $\Sp(W)$ and an irreducible representation $\tau$ of $\O(V)$, we write $\tau = \check \theta_{\Sp(W)}^{\O(V)}(\sigma)$ and $\sigma = \check \theta_{\O(V)}^{\Sp(W)}(\tau)$ if $\check \sigma \boxtimes \tau$ is an irreducible quotient of $\omega_{W; V}$ as a $\Sp(W) \times \O(V)$-representation.
    For each $\sigma$ there is at most one representation $\tau$ satisfying this condition, and the same is true for each $\tau$.
    In this case we call $\tau$ and $\sigma$ are theta lift of each other.
    Otherwise, we define $\check \theta_{\Sp(W)}^{\O(V)}(\sigma) = 0$ and $\check \theta_{\O(V)}^{\Sp(W)}(\tau) = 0$.
    When $F = \R$ the above definition coincides with that in Subsection \ref{subsec:construction}.
	Moreover, we introduce the notion of modified theta lift by 
	\[\tilde \theta_{\Sp(W)}^{\O(V)}(\sigma):=
    \check \theta_{\Sp(W)}^{\O(V)}(\sigma) \otimes (\eta\circ \spn), \quad
	\tilde \theta^{\Sp(W)}_{\O(V)}(\tau):= \check \theta^{\Sp(W)}_{\O(V)}(\tau \otimes (\eta\circ \spn)).\]
	The following global result shows the advantage of modified theta lift.

\begin{proposition}\label{prop: Arthur-under-theta}
	Let $W$ be a symplectic space over $\Q$ with dimension $2m$.
	Let $V$ be an orthogonal space over $\Q$ with dimension $2n$ and discriminant character $\eta: \Q^\times \backslash \A^\times \to \{\pm 1\}$.
	Fix an additive character $\Q\backslash \A \to \C^\times$.
	Suppose $\sigma= \otimes_v' \sigma_v$ and $\tau = \otimes_v' \tau_v$ are square-integrable automorphic representations of $\Sp(W)$ and $\O(V)$ attached to elliptic quadratic unipotent A-parameters $\psi_W$ and $\psi_V$ respectively, and their local components are related by modified theta correspondence: for any place $v$ of $\Q$, $\tilde \theta^{\O(V\otimes \Q_v)}_{\Sp(W \otimes \Q_v)}(\sigma_v) = \tau_v$.

\begin{enumerate}[label=\rm{(\alph*)}]
\item
	If $n > m$, then $\psi_V = \psi_W \boxplus (\eta \boxtimes S_{2 (n- m) -1})$.
\item
	If $m \geqslant n$, then $\psi_W = \psi_V \boxplus (\eta \boxtimes S_{2 (m -n) +1})$.
\end{enumerate}
\end{proposition}
\begin{proof}
	The result follows from unramified theta correspondence (see for example \cite[Proposition 7.1.1]{KR94}), Lemma \ref{lem: twist-by-sgn}, and the strong multiplicity one property \cite[Theorem 4.4]{JacquetShalika:1981}.
\end{proof}

\section{Proof of Theorem~\ref{thm: main2}}\label{sec: proof}

	We continue with the notation of the Introduction.
	In particular, $\psi$ is a unipotent A-parameter of $G^*$ such that $\rho_\psi$ has good parity.
	Recall that $m_1\geq m_2\geq \cdots m_r>0$ ($r\geq 0$) are the row lengths of the Young diagram attached to $\widehat{\mathcal O}_\psi$.

\subsection{Injectiveness}
The injectiveness in Theorem \ref{thm: main2} is implied by the following two direct consequence of conservation relations.

\begin{lemma}\label{thm: inj200}
	Suppose $m \geqslant n \geqslant 0$ are integers.
    Then the map
\begin{equation}\label{thetasp}
\begin{aligned}
	\bigsqcup_{\substack{p,q\geq 0,\, p+q=2n,\\
		\frac{p-q}{2}\equiv \epsilon_1 \  (\mathrm{mod} \, 2)}}
	\left\{\tau\in  \Irr{\mathrm{O}(p,q)} \Bigm |	
	\check  \theta_{\O(p, q)}^{\Sp_{2m}(\R)}(\tau) \not  = 0 \right\}
        &\rightarrow \Irr{\Sp_{2m}(\R)},\\
	\Irr{\O(p,q)} \ni \tau\
	&\mapsto \check  \theta^{\Sp_{2m}(\R)}_{\O(p,q)}(\tau)
\end{aligned}
\end{equation}
	is injective.
\end{lemma}
\begin{proof}
	It follows from the conservation relation for real symplectic groups (\cite[Theorem 7.6]{SunZhu:2015}).
\end{proof}

\begin{lemma}\label{thm: inj201}
	Suppose $p$, $q$, $m \geqslant 0$ are integers, $p+q$ is even, and $p+q >2m$.
    Then the map
\begin{equation}\label{thetaso}
\begin{array}{rcl}
\left\{\sigma \in \Irr{\Sp_{2m}(\R)} \Bigm | \check \theta_{\Sp_{2m}(\R)}^{\O(p,q)} \not = 0 \right\}&\rightarrow & \Irr{\SO(p,q)},\\
	\sigma&\mapsto& \left(\check \theta_{\Sp_{2m}(\R)}^{\O(p,q)}(\sigma)\otimes (1_{p,q}^{+,-})^{\epsilon_1}\right)|_{\SO(p,q)}
\end{array}
    \end{equation}
	is well-defined and injective.
\end{lemma}
\begin{proof}
Let $\sigma_1, \sigma_2 \in \Irr{\Sp_{2m}(\R)}$ satisfy

\[
	(\check \theta_{\Sp_{2m}(\R)}^{\O(p,q)}(\sigma_1))|_{\mathrm {SO}(p,q)}\cong (\check \theta_{\Sp_{2m}(\R)}^{\O(p,q)}(\sigma_2))|_{\mathrm {SO}(p,q)}\neq 0.
	\]
	Then there exists $\epsilon \in \{0, 1\}$ such that
    \[
	\check \theta_{\Sp_{2m}(\R)}^{\O(p,q)}(\sigma_1)\cong \check \theta_{\Sp_{2m}(\R)}^{\O(p,q)}(\sigma_2) \otimes \det^\epsilon.\]
	Due to the conservation relation for orthogonal groups (\cite[Theorem 7.1]{SunZhu:2015}), $\epsilon = 1$ is impossible, so we must have $\epsilon = 0$.
    Thus, we obtain $\sigma_1\cong \sigma_2$ by the Howe duality conjecture (\cite[Theorem 2.1]{Howe:1989}).

    It remains to show that $\check \theta_{\Sp_{2m}(\R)}^{\O(p,q)}(\sigma)$ has irreducible restriction to $\SO(p,q)$ whenever it does not vanish.
    Denote this representation by $\tau$ when it is non-zero, and it suffices to show $\tau \not \cong \tau \otimes \det$ according to Clifford theory.
    Suppose $\tau \cong \tau \otimes \det$, then both $\tau$ and $\tau \otimes \det$ has non-zero image under $\theta_{\O(p,q)}^{\Sp_{2m}(\R)}$ with $2m< p+q$,
    which contradicts to the conservation relation for even orthogonal groups.
    Now the conclusion follows.
\end{proof}

\subsection{The exhaustion  for part (a)}\label{subsec: exhaustion}
	In the following two subsections we will prove that the map in Theorem \ref{thm: main2}(a) is well-defined and surjective.
	Recall the notation in Subsection \ref{subsec:construction}, where $\psi: W_\R \times \SL_2(\C) \to \L G$ is the A-parameter of $G=\Sp_{2m}(\R)$ determined by
\[\rho_\psi = \bigoplus_{i=1}^r \sgn^{\epsilon_i} \boxtimes S_{m_i},\]
	and $\psi_-$ is the A-parameter of $G_-^* = \SO(m - \frac{m_1 -1} 2 + \epsilon_1, m - \frac{m_1 -1}2 - \epsilon_1)$ determined by
\[\rho_{\psi_-} = \bigoplus_{i=2}^r \sgn^{\epsilon_1 + \epsilon_i} \boxtimes S_{m_i}.\]
	By Remark~\ref{rk: r=1}, we can assume $r > 1$. This subsection is devoted to a proof of the following proposition.

\begin{proposition}\label{go-down}
	Let $ \sigma \in \Pi^\Ar_\psi(G)$.
	Then there exist a pure inner form $\SO(p,q)$ of $G^*_-$ and a representation $\tau\in \Pi_{\psi_-}^\Ar(\O(p,q))$ such that $\sigma = \check  \theta_{\O(p, q)}^{\Sp_{2m}(\R)} (\tau)$.
\end{proposition}

	According to Lemma \ref{lem: globalization-Sp}, there exists an elliptic quadratic unipotent A-parameter 
    \[
    \dot \psi = (\eta_1 \boxtimes S_{m_1}) \boxplus \cdots \boxplus (\eta_r \boxtimes S_{m_r})
    \]
    and an automorphic representation $\dot \sigma \subset L^2_{\disc, \dot \psi}(\Sp_{2m})$ such that $\dot \psi_\infty = \psi$, $\dot \sigma_\infty = \sigma$.
	Let $T$ be a positive integer and $\dot G_T$ be the algebraic group $ \Sp_{2(m+T)}$ over $\Q$.
	For such a $\dot \sigma$, we have the map
\begin{equation}\label{eis}
\mathrm{Eis}_s: \mathrm{Ind}^{\dot G_T(\A)}_{\dot P_T(\A)} \left( \eta_1(\det(\cdot)) |\det(\cdot)|^{s} \boxtimes \dot{\sigma} \right) \rightarrow \mathcal A^\infty(\dot G_T(\Q)\backslash \dot G_T(\A))
\end{equation}
	given by Eisenstein series, where $\dot P_T(\A)$ is a maximal parabolic subgroup of $\dot G_T$ whose Levi component is identified with $\mathrm{GL}_T\times \dot G$, $s$ is a complex variable, and $\mathcal A^\infty$ denotes the space of smooth automorphic forms.
	By using the compact picture of parabolic induction, the domain of \eqref{eis} is independent of $s$.
\begin{lemma}\label{lem: Moeglin17}
\begin{enumerate}[fullwidth, label=$(\arabic*)$]
\item
	The Eisenstein series map \eqref{eis} has a simple pole at $s_T=\frac{m_1 + T}{2}$, and the image of the map
\[\lim_{s\rightarrow s_T}(s-s_T)\mathrm{Eis}_s: \mathrm{Ind}^{\dot G_T(\A)}_{\dot P_T(\A)} \left( \eta_1(\det(\cdot)) |\det(\cdot)|^{s} \boxtimes \dot{\sigma} \right) \rightarrow \mathcal A^\infty(\dot G_T(\Q)\backslash \dot G_T(\A)),\]
	to be denoted by $\dot \sigma_T=\otimes_v'\dot \sigma_{T,v}$, is an irreducible $\dot G_T(\A)$-subrepresentation.
	Moreover, $\dot \sigma_T$ is contained in $ L^2_{\disc, \dot \psi_T}(\dot{G}_{T})$, where $\dot \psi_T = (\eta_1 \boxtimes S_{m_1 + 2 T}) \boxplus (\eta_2 \boxtimes S_{m_2}) \boxplus \cdots \boxplus (\eta_r \boxtimes S_{m_r})$.
\item
	There exists a quadratic space $V$ over $\Q$ of dimension $\sum_{i=2}^r m_i$ and discriminant $\prod_{i=2}^r \eta_i = \eta_1$ such that for sufficiently large $T$, the global modified theta lift $\dot \tau = \otimes_v' \tilde \theta_{\dot G_{T}(\Q_ v)}^{\O(V \otimes \Q_v)}(\dot \sigma_{T, v})$ is an irreducible automorphic representation in $L^2_{\disc, \dot \psi_-}(\O(V))$, where $\dot \psi_- = (\eta_2 \boxtimes S_{m_2}) \boxplus \cdots \boxplus (\eta_r \boxtimes S_{m_r})$.
	Moreover, $\dot \tau$ is independent of $T$.
\end{enumerate}
\end{lemma}
\begin{proof}
	Part (1) is \cite[Lemma 3.1.1]{Moeglin:2017}, and Part (2) is \cite[Theorem 3.5.1]{Moeglin:2017}.
	The global A-parameter of $\dot \tau$ was calculated in Proposition \ref{prop: Arthur-under-theta}.
\end{proof}

	Let $\dot \sigma_T$, $V$, $\dot \tau$, and $\dot \psi_-$ be as in Lemma \ref{lem: Moeglin17}.
	Then the archimedean component $\sigma_{T}: = \dot{\sigma}_{T,\infty}$ of $\dot \sigma_T$ equals an irreducible quotient of the parabolically induced module $\sgn^{\epsilon_1}|{\rm det}_{\GL_T(\R)}|^{\frac{m_1 + T}{2}} \rtimes \sigma$, and is isomorphic to $\tilde \theta^{\Sp_{2(m+T)}(\R)}_{\O(p, q)}( \dot \tau_\infty) = 
	\check \theta^{\Sp_{2(m+T)}(\R)}_{\O(p, q)}( \dot \tau_\infty \otimes (1_{p, q}^{+, -})^{\frac{p-q} 2} )$ where $(p, q)$ is the signature of $V \otimes \R$, and $\dot \tau_\infty$ is the infinite component of $\dot \tau$.
	Define $\tau: = \dot \tau_\infty \otimes (1_{p, q}^{+, -})^{\frac{p-q} 2}$.
	According to Lemma \ref{lem: twist-by-sgn} and the description of $L^2_{\disc, \dot \psi_-}(\SO(V))$ in Theorem \ref{thm: global-A-packet}, $\tau|_{\SO(p, q)}$ lies in $\Pi_{\psi_-}^\Ar(\SO(p, q))$, so $\tau$ lies in $\Pi^\Ar_{\psi_-}(\O(p, q))$.
	The discriminant character of $V\otimes \R$ is $\eta_{1, \infty} = \sgn^{\epsilon_1}$, so $\frac{p-q}{2} \equiv \epsilon_1 \mod 2$.
	It remains to show that $\sigma = \check \theta^{\Sp_{2m}(\R)}_{\O(p, q)}(\tau)$, where, by the construction, $\tau$ is determined by  $\sigma_T = \check \theta^{\Sp_{2(m+T)}(\R)}_{\O(p, q)}(\tau)$.
	We can summarize the above discussion in the following diagram.
\[\xymatrix{\sigma \ar[rr]^{\Ind}  & & {\sigma}_{T}  \ar@/^/[ld]^{\check \theta} \\ 
	& {\tau} \ar@/^/[ur]^{\check \theta} \ar@{.>}[ul]^{\check \theta} &}\]

\begin{proof}[Proof of Proposition \ref{go-down}]
Recall from the notations in Subsection \ref{subsec:construction} that we have a non-zero map $\omega_{m+T; p, q} \to \tau \widehat \boxtimes \theta_{\O(p, q)}^{\Sp_{2(m+T)}(\R)}(\tau)$, where $\theta_{\O(p, q)}^{\Sp_{2(m+T)}(\R)}(\tau) = \check \sigma_T$ is the irreducible subrepresentation of $\Ind_{P_T}^{G_T}(\sgn^{\epsilon_1} | \det_{\GL_T(\R)}|^{-\frac{m_1+T}2} \boxtimes \check \sigma)$.
Recall that $-\frac{m_1+T}2 = \frac{p+q - (T+1)}2 - m$, so we have a non-zero map
\[\omega_{m+T; p, q} \to \tau \widehat \boxtimes \Ind_{P_T}^{G_T}(
		\sgn^{\epsilon_1} | \det_{\GL_T(\R)}|^{ \frac{p+q}2 - (\frac{T+1}2 + m)} \boxtimes \check \sigma).\]
	We require $T> p+q$, and the downward induction principle \cite{Ying26} implies that the above map descends to the following nonzero map:
\[\omega_{m; p, q} \to \tau \widehat \otimes \check \sigma.\]
	Consequently, $\sigma = \check \theta_{\O(p, q)}^{\Sp_{2m}(\R)}(\tau)$.
\end{proof}

\subsection{The well-definedness for part (a)}\label{subsec: well-define}
	Let $G=\Sp_{2m}(\R)$, $\psi$ and $\psi_-$ be as in the previous subsection.
	This subsection is devoted to a proof of the following proposition.
\begin{proposition}\label{go-up}
	Let $\tau \in \Pi^\Ar_{\psi_{-}}(\O(p,q))$ with $\frac{p-q}2 \equiv \epsilon_1 \  (\mathrm{mod} \, 2)$.
	If $\sigma := \check \theta^{G}_{\O(p,q)}(\tau) \neq 0$, then $\sigma \in \Pi^\Ar_{\psi}(G)$.
\end{proposition}

	Let $\sigma$ be as in Proposition \ref{go-up}, and consider $\sigma_T: = \check \theta_{\O(p, q)}^{G_T}(\tau)$ for each positive integer $T$.

\begin{lemma}\label{lem: lift-to-large-Sp}
	For sufficiently large $T$, $\sigma_T$ belongs to $\Pi_{\psi_T}^\Ar(G_T)$, where $\psi_T$ is the A-parameter of $G_T = \Sp_{2(m+T)}(\R)$ determined by $\rho_{\psi_T}= \sgn^{\epsilon_1} \boxtimes S_{m_1+ 2T} \oplus \sgn^{\epsilon_1} \otimes \rho_{\psi_-}$.
\end{lemma}
\begin{proof}
	According to Corollary \ref{lem: globalization-O}, there exist a quadratic unipotent A-parameter $\dot \psi_- = (\eta_2\boxtimes S_{m_2}) \boxplus \cdots \boxplus (\eta_r \boxtimes S_{m_r})$ and an automorphic representation $\dot \tau \subset L^2_{\disc, \dot \psi_-}(\O(V))$ such that $V \otimes \R$ has signature $(p, q)$, $\dot \psi_{-, \infty} = \psi_-$, and $\dot \tau_\infty = \tau$.
	Due to the main result of \cite{Li:1997}, if $T$ is sufficiently large, then the representation $\dot \sigma_T: = \otimes_v' \check \theta_{\O(V \otimes \Q_v)}^{\dot G_{T, v}}(\dot \tau_v)$ is a square-integrable automorphism representation of $\dot G_T(\A)$.
	Its global A-parameter can be calculated from Lemma \ref{lem: twist-by-sgn} and Proposition \ref{prop: Arthur-under-theta}, which turns out to be $\dot \psi_T = \eta_1 \boxtimes S_{m_1 + 2T} \boxplus \eta_1 \otimes \dot \psi_-$, where $\eta_1$ is the discriminant character of $V$.
	Hence, from Theorem \ref{thm: global-A-packet} we know that $\sigma_{T} = \check \theta_{\O(p,q)}^{G_T}(\tau)$ lies in the Arthur packet of $\dot \psi_{T,\infty} = \psi_T$.
\end{proof}

Our strategy for proving Proposition~\ref{go-up} is to relate $\Pi_{\psi_T}^\Ar(G_T)$ with $\Pi_{\psi}^\Ar(G)$ by taking $\mathfrak{n}$-homology, which is demonstrated in the diagram below.

\[\xymatrix{\sigma \in \Pi^\Ar_{\psi}(G) & & \sigma_{T} = \dot{\sigma}_{T, \infty} \in \Pi^\Ar_{\psi_{T}}(G_{T})\ar@{.>}[ll]_{{\la n} \textrm{-homology}}\\& \tau = \dot{\tau}_{\infty} \ar[ur]_{\check \theta} \ar[ul]^{\check \theta} &}\]

\begin{proof}[Proof of Proposition \ref{go-up}]

    According to the explicit induction principle \cite{Fan:2017}, $\forall T \geqslant 1$, $\sigma_T$ is the irreducible subrepresentation of $\Ind_{P_T}^{G_T}( \sgn^{\epsilon_1}|\cdot|^{-\frac{m_1 - 1}{2} - T} \boxtimes \sigma_{T-1})$, where $P_T$ is the standard parabolic subgroup of $G_T$ with Levi subgroup $\GL_1(\R) \times G_{T-1}$.
	Then $\sigma_{T-1}$ must be a constituent of $\Der[0]{ -\frac{m_1 -1} 2 -T}(\sigma_T)$ due to Frobenius reciprocity, where $\Der[0]x$ is defined by the $\mathfrak{n}$-homology in degree $0$ for $x\in \R$ in Appendix \ref{sec: n-homology-of-unipotent-A-packet}.
	By Lemma \ref{lem: lift-to-large-Sp}, we may assume $\sigma_{T} \in \Pi_{\psi_T}^\Ar (G_T)$ for some  sufficiently large $T$. Then it follows from Lemma \ref{lem: n-homology-of-A-packet} that $\sigma_{T-1} \in \Pi_{\psi_{T-1}}^\Ar(G_{T-1})$. By applying this lemma repeatedly, we will end up with $\sigma \in \Pi_\psi^\Ar(G)$.
\end{proof}

\subsection{Proof for part (b)}
	In this subsection we suppose that $G=\SO(p,q)$, with $p+q=2n>0$.
	Due to Lemma \ref{thm: inj201}, it suffices to prove the following equation for part (b) of Theorem \ref{thm: main2}:
\begin{align}\label{eq: orthogonal}
    \Pi_{\psi}^\Ar(\O(p,q))\otimes (1_{p,q}^{+, -})^{\epsilon_1} = \left(\check \theta_{G_-}^{\O(p, q)}(\Pi^\Ar_{\psi_{-}}(G_{-})) \setminus \{0\} \right) \bigsqcup\left( \check \theta_{G_-}^{\O(p, q)}(\Pi^\Ar_{\psi_{-}}(G_{-})) \otimes  {\rm det}\setminus \{0\} \right) ,
	\end{align}
	where $G_- = \Sp_{2n- m_1 -1}(\R)$.

	Recall from \eqref{psim} that the A-parameter $\psi_-\in \Psi(G_-)$ satisfies $\rho_\psi = \sgn^{\epsilon_1} \boxtimes S_{m_1} \oplus \sgn^{\epsilon + \epsilon_1} \otimes \rho_{\psi_-}$, where $\epsilon \equiv \frac{p - q}{2} \text{ mod } 2$.
	Take $G_+ =\Sp_{2n+m_1-1}(\R)$, and define the A-parameter $\psi_+\in \Psi(G_+)$ whose associated representation is
\[\rho_{\psi_+}\cong \mathrm{sgn}^{\epsilon} \boxtimes S_{m_1} \oplus \mathrm{sgn}^{\epsilon} \boxtimes S_{m_1} \oplus \rho_{\psi_{-}}\cong
	\sgn^\epsilon \boxtimes S_{m_1} \oplus \sgn^{\epsilon+ \epsilon_1} \otimes \rho_\psi.\]

\begin{theorem}[Arthur]
	Let $P_{m_1}$ be the standard parabolic subgroup of $G_+$ with Levi subgroup $\GL_{m_1}(\R) \times G_-$.
	The (normalized) parabolic induction $\sigma \mapsto \Ind_{P_{m_1}}^{G_+}(\sgn_{\GL_{m_1}(\R)}^\epsilon \boxtimes \sigma)$ induces a homomorphism: $\DC{G_-} \to \DC{G_+}$, $\eta \mapsto \sgn_{\GL_{m_1}(\R)}^{\epsilon} \rtimes \eta$.
	Recall the definitions of $\eta_{\psi_-}^{G_-}$ and $\eta_{\psi_+}^{G_+}$ in Theorem \ref{thmtr}, and we have
\begin{align}\label{eq: induction}
	\eta^{G_{+}}_{\psi_{+}} = \mathrm{sgn}^{\epsilon}_{\GL_{m_1}(\R)} \rtimes \eta^{G_{-}}_{\psi_{-}}.
	\end{align}
\end{theorem}
\begin{proof}
	The distribution $\eta_{\psi_-}^{G_-} \in \SC {G_-}$ is characterized by $\Tran_{G_-}^\tau (\eta_{\psi_-}^{G_-}) = \eta_{\psi_-}^\tau$, where $\eta_{\psi_-}^\tau$ is the twisted character of $\pi_{\psi_-, \mathfrak w_{2n-m_1}}^+$, and $\pi_{\psi_-, \mathfrak w_{2n-m_1}}^+$ is the extension of $\pi_{\psi_-}$ with respect to the Whittaker normalization.
	Recall that the representation $\pi_{\psi_-}$ of $\GL_{2n-m_1}(\R)$ is determined by $\phi_{\psi_-}$ via local Langlands correspondence.
	Due to the irreducibility criterion in \cite[Lemma I.7]{MW:1989}, the parabolic induction $\Ind_{R_{m_1}}^{\GL_{2n+m_1}(\R)}(\sgn^\epsilon_{\GL_{m_1}(\R)} \boxtimes \pi_{\psi_-} \boxtimes \sgn^\epsilon_{\GL_{m_1}(\R)})$ is irreducible and is exactly the representation $\pi_{\psi_+}$ of $\GL_{2n+m_1}(\R)$ determined by $\phi_{\psi_+}$.
	Here $R_{m_1}$ is the standard parabolic subgroup of $\GL_{2n+m_1}(\R)$ with Levi subgroup $\GL_{m_1}(\R) \times \GL_{2n-m_1}(\R) \times \GL_{m_1}(\R)$.
	It is well-known that twisted endoscopic transfer is compatible with parabolic induction, and in our case this compatibility result implies that
\[\Tran_{G_+}^\tau ( \sgn^\epsilon_{\GL_{m_1}(\R)} \rtimes \eta_{\psi_-}^{G_-}) = \eta_{\psi_+}^\tau.\]
	Then \eqref{eq: induction} follows.
\end{proof}

	By part (a) of our main theorem \ref{thm: main2} and Lemma \ref{lem: twist-by-sgn}, the left-hand side of \eqref{eq: induction} is equal to
\[\sum_{\substack{(p',q'): p' + q' = 2n \\ 
		\frac{p' - q'}{2} \equiv \epsilon \text{ mod } 2}} 
	\check  \theta^{G_{+}}_{\O(p', q')}(\eta^{\O(p', q')}_{\psi \otimes \sgn^{\epsilon_1}})=
	\sum_{\substack{(p',q'): p' + q' = 2n \\ 
		\frac{p' - q'}{2} \equiv \epsilon \text{ mod } 2}} 
	\check  \theta^{G_{+}}_{\O(p', q')}(\eta^{\O(p', q')}_{\psi} \otimes (1_{p', q'}^{+, -})^{\epsilon_1}).\]
	Following the proof of \cite[Theorem 7.12(a)]{BMSZ:2023}, \cite[Theorem in page 31]{Lee-Zhu:1997} and \cite[Theorems 3.16 and 10.9]{BMSZ:2023} impliy that the right-hand side of \eqref{eq: induction} is equal to
\[\sum_{\substack{(p', q'): p' + q' = 2n \\ \frac{p' - q'}{2} \equiv \epsilon \text{ mod } 2}} \check \theta^{G_{+}}_{\O(p', q')} (\check \theta^{\O(p', q')}_{G_{-}}(\eta^{G_{-}}_{\psi_{-}})).\]
	In conclusion, we have
\begin{equation}\label{eq: double-theta}
	\sum_{\substack{(p',q'): p' + q' = 2n \\ 
		\frac{p' - q'}{2} \equiv \epsilon \text{ mod } 2}} 
	\check  \theta^{G_{+}}_{\O(p', q')}(\eta^{\O(p', q')}_{\psi}\otimes (1_{p',q'}^{+,-})^{\epsilon_1})
	=\sum_{\substack{(p', q'): p' + q' = 2n \\ 
		\frac{p' - q'}{2} \equiv \epsilon \text{ mod } 2}} 
	\check \theta^{G_{+}}_{\O(p', q')} (\check \theta^{\O(p', q')}_{G_{-}}(\eta^{G_{-}}_{\psi_{-}})).
	\end{equation}
	The equality \eqref{eq: orthogonal} follows from the following two lemmas.

\begin{lemma}
	The right-hand side set of \eqref{eq: orthogonal} is contained in the left-hand side set.
\end{lemma}
\begin{proof}
	Suppose that $\sigma\in \Pi^\Ar_{\psi_{-}}(G_{-})$ and $\tau:=\check \theta^{\O(p, q)}_{G_{-}}(\sigma)\neq \{0\}$.
	Recall from Lemma \ref{thm: inj201} that $\tau$ is irreducible, and note that all irreducible Casselman-Wallach representations of $\O(p, q)$ are self-dual.
	Thus Kudla's persistence principle implies that $\check \theta^{G_{+}}_{\O(p, q)}(\tau) \neq 0$, and it occurs as a constituent of the right-hand side of \eqref{eq: double-theta}.
	By the injectivity in Lemma \ref{thm: inj200}, we have $\tau\in \Pi^\Ar_{\psi}(\O(p,q))\otimes (1_{p,q}^{+,-})^{\epsilon_1}$.
	This implies the lemma.
\end{proof}

\begin{lemma}
	The left-hand side set of \eqref{eq: orthogonal} is contained in the right-hand side set.
\end{lemma}
\begin{proof}
	Let $\tau\in \Pi_{\psi}^\Ar(\O(p,q))\otimes (1_{p,q}^{+,-})^{\epsilon_1}$.
	The conservation relation (\cite[Theorem 7.1]{SunZhu:2015}) implies that
\begin{equation}\label{nonv}
	\check  \theta^{G_{+}}_{\O(p, q)}(\tau)\neq \{0\}\quad\textrm{or}\quad  \check  \theta^{G_{+}}_{\O(p, q)}(\tau\otimes \det)\neq \{0\}. 
	\end{equation}
	Both of them occur as constituents of the left-hand side of \eqref{eq: double-theta}.
	If $\check  \theta^{G_{+}}_{\O(p, q)}(\tau)\neq \{0\}$, then Lemma \ref{thm: inj200} implies that $\tau\in \check \theta^{\O(p, q)}_{G_{-}}(\Pi^\Ar_{\psi_-}(G_-))$.
	Otherwise, if $\check  \theta^{G_{+}}_{\O(p, q)}(\tau \otimes \det)\neq \{0\}$, then the above argument shows that $\tau \in \check \theta_{G_-}^{\O(p, q)} (\Pi^\Ar_{\psi_-}(G_-))\otimes \det $.
	This proves the lemma.
\end{proof}


\section{Associated cycles and parametrization of unipotent Arthur packets}\label{sec: parametrization}

	In this section we give an explicit parametrization of the representations in $\Pi^\Ar_\psi(G)$, where $G= \Sp_{2m}(\R)$ or $\O(p, q)$, and $\psi$ is a unipotent A-parameter of $G$ with good parity.
	We also calculate the associated cycles of these representations in terms of \textit{Marked Young diagram}.

	Throughout this section, let $\bZ$, $\bN$, $\bN_+$ denote the set of integers, non-negative integers, positive integers respectively.

\subsection{Combinatorial parametrization}
	In this subsection, we present our parametrization 
    \[
    \X (\psi) \to \Pi^\Ar_\psi(G) \sqcup \{0\}
    \]
    and characterize the parameters in $\X(\psi)$ that yield non-zero representations.

	Suppose first that $G = \Sp_{2m}(\R)$, and the associated representation of $\psi$ decomposes into
\begin{equation}\label{eq: decomposition-of-unipotent-parameter-Sp}
	\rho_\psi = \bigoplus_{i=1}^{r} \sgn^{\epsilon_i} \boxtimes S_{m_i},
	\end{equation}
	where $r>0$ and $m_1 \geqslant \cdots \geqslant m_r>0$ are odd integers, $\epsilon_i \in \{0, 1\}$, and $\sum_{i} \epsilon_i \equiv 0 \pmod 2$. 
	In this setting, let $\X(\psi) \subset \bN^{\frac{r-1}{2}} \times \{0,1\}^{\frac{r-1}{2}}$ consist of $(\underline{p}, \underline{b}) = (p_1, \cdots, p_{\frac{r-1} 2}, b_1, \cdots, b_{\frac{r-1}2})$ such that
\begin{equation}\label{eq: combinatoric-parameter-Sp}
	q_i := \sum_{j = 2i}^r m_j - p_i \geqslant 0, \quad
	\frac{p_i - q_i}{2} \equiv \sum_{j = 2i}^r \epsilon_{j} \pmod 2 .
	\end{equation}
	For $(\underline p, \underline b) \in \X(\psi)$, we define a representation $\pi^\Sp(\underline p, \underline b)$ of $G$ as follows.
	For $i =1, \cdots, \frac{r+1} 2$, let $G_i = \Sp_{2n_i}(\R)$, where $n_i \in \bN$ satisfies $2n_i+1 = \sum_{j=2i-1}^r m_j $.
	Then recursively set
\begin{equation}\label{eq: iterative-def-of-pi-Sp}
	\pi_i = \pi_i (\underline p, \underline b) := \check \Theta^{G_i}_{\O(p_i, q_i)} (\check \Theta^{\O(p_i, q_i)}_{G_{i+1}} (\pi_{i+1}) \otimes \det^{b_i} (1^{+, -}_{p_i, q_i})^{\epsilon_{2i-1} + \epsilon_{2i}})
	\end{equation}
	for $i=\frac{r-1}{2},\cdots,1$, where we start with the trivial representation $\pi_{\frac{r+1}2}$ of $G_{\frac{r+1}2}$.
	The resulting representation of $G_1 = G$ is our $\pi^\Sp(\underline p, \underline b) : = \pi_1$.
	It follows from Theorem~\ref{thm: main2} that this association gives rise to a bijection between the $\{(\underline{p}, \underline{b}) \in \X(\psi) \, | \, \pi^\Sp(\underline p, \underline b) \neq 0\}$ and $\Pi^\Ar_\psi(G)$.

	Suppose now that $G^{*} = \O(n-\epsilon, n+\epsilon)$, $\epsilon \in \{0,1\}$, and the associated representation of $\psi$ decomposes into
\begin{equation}\label{eq: decomposition-of-unipotent-parameter-O}
	\rho_\psi = \bigoplus_{i=0}^{r} \, \sgn^{\epsilon_i} \boxtimes S_{m_i}
	\end{equation}
	where $r>0$ and $m_0 \geqslant m_1 \geqslant \cdots \geqslant m_r>0$ are odd integers, $\epsilon_i \in \{0,1\}$, and  $\sum_{i} \epsilon_i \equiv \epsilon \pmod 2$. 
	In this setting, let $\X(\psi) \subset \bN^{\frac{r+1}{2}} \times \{0,1\}^{\frac{r+1}{2}}$ consist of $(\underline{p}, \underline{b}) = (p_0, \cdots, p_{\frac{r-1} 2}, b_0, \cdots, b_{\frac{r-1}2})$ such that
\begin{equation}\label{eq: combinatoric-parameter-O}
	q_i := \sum_{j = 2i}^r m_j - p_i \geqslant 0,\quad 
	\frac{p_i - q_i}{2} \equiv \sum_{j = 2i}^r \epsilon_{j} \pmod 2.
	\end{equation}
	For $(\underline p, \underline b) \in \X(\psi)$, we define a representation $\pi^\O(\underline p, \underline b)$ as follows.
	Note that 
    \[(\underline p^1, \underline b^1): = (p_1, \cdots, p_{\frac{r-1}2}, b_1, \cdots, b_{\frac{r-1}2} )\]
    belongs to $\X(\psi_1)$, where $\psi_1$ is the unipotent A-parameter of $G_{1}:= \Sp_{2n - m_0 -1}(\R)$ such that $\rho_\psi = \sgn^{\epsilon_0} \boxtimes S_{m_0} \oplus \sgn^{\epsilon_0 + \epsilon}\otimes \rho_{\psi_1}$.
	Then we have $\pi^\Sp(\underline p^1, \underline b^1) \in \Pi^\Ar_{\psi_1}(G_1) \sqcup \{0\}$ as in the previous paragraph, and define
\begin{equation}\label{eq: def-of-pi-O}
	\pi^\O(\underline p, \underline b) : = 
	\check \Theta_{G_{1}}^{\O(p_0, q_0)} \left( \pi^\Sp(\underline p^1, \underline b^1 ) \right) \otimes 
	\det^{b_0}\left( 1_{p_0, q_0}^{+, -} \right)^{\epsilon_0}.
	\end{equation}
	It follows from Theorem~\ref{thm: main2} that this association gives rise to a bijection between $\{(\underline{p}, \underline{b}) \in \X(\psi) \, | \, \pi^\O(\underline p, \underline b) \neq 0\}$
and 
	\[
\bigsqcup_{\substack{(p_0,q_0): p_0 + q_0 = 2n \\
	 	 \frac{p_0 - q_0}{2} \equiv \epsilon \pmod 2}} 
	\Pi^{\Ar}_{\psi}(\O(p_0,q_0)).
    \]

	 Let $\psi$ be as in  \eqref{eq: decomposition-of-unipotent-parameter-Sp} or \eqref{eq: decomposition-of-unipotent-parameter-O} in the symplectic or even orthogonal cases respectively. Now we state our characterization of the non-vanishing subset of $\X(\psi)$. 
   Let $S_{\underline\epsilon} := \{1\leqslant i \leqslant \frac{r-1} 2 \mid m_{2i-1} = m_{2i}, \epsilon_{2i-1} = \epsilon_{2i}\}$.
   For $(\underline{p}, \underline{b}) \in \X(\psi)$, set
\begin{equation}\label{eq: def-of-alpha-beta}
	\alpha_i : = \begin{cases}
		1- b_i,	&\textrm{if } m_{2i-1} = m_{2i}, \epsilon_{2i-1} \not = \epsilon_{2i},	\\
		0,	&\textrm{otherwise},
		\end{cases}
		 \quad
	\beta_{i}  :=  \begin{cases}
		b_i,	&\textrm{if }  m_{2i-1} = m_{2i}, \epsilon_{2i-1} \not = \epsilon_{2i},\\
		0,	&\textrm{otherwise},
		\end{cases}
	\end{equation}
	for $1 \leqslant i \leqslant \frac{r-1}{2}$, and $\alpha_0 = \beta_0 = \alpha_{\frac{r+1}{2}} = \beta_{\frac{r+1}{2}} := 0$.
	By an interval $[k, l] \subset \bN$ we mean the set $\{i \in \bN \mid k \leqslant i \leqslant l\}$; in particular, $[k, l] = \varnothing$ if $l<k$.

\begin{subequations}\label{eq: non-vanishing-Sp}
\begin{theorem}\label{thm: non-vanishing-Sp}
	In the symplectic case, we have the following necessary and sufficient conditions for $\pi^\Sp(\underline p, \underline b) \not =0$ :
\begin{enumerate}[label=\rm{(\arabic*)}]

\item
	$\forall i \in S_{\underline\epsilon}$, $b_i = 0$;

\item
	$\forall i= 1, \cdots, \frac{r-1}{2}$,
\[\begin{aligned}
	p_i - p_{i+1}	&\geqslant (m_{2i+1} - 1) + \alpha_i + \beta_{i+1}, \\
	q_i - q_{i+1}	&\geqslant (m_{2i+1} - 1) + \beta_i + \alpha_{i+1},
	\end{aligned}\]
  where we set $p_{\frac{r+1}2}= q_{\frac{r+1}2} = 0$;
\item
	$\forall$ interval $[k , l] \subseteq S_{\underline\epsilon}$ such that $k>1$,
\begin{align}
	\label{eq: non-vanishing-3-p}
	\sum_{i = k-1}^l ( p_i - p_{i+1} - (m_{2i+1} - 1) - \alpha_i - \beta_{i+1} ) \geqslant l - k + 1, \\
	\label{eq: non-vanishing-3-q}
	\sum_{i = k-1}^l ( q_i - q_{i+1} - (m_{2i+1} - 1) - \beta_i - \alpha_{i+1} ) \geqslant l - k + 1.
	\end{align}
\end{enumerate}
\end{theorem}
\end{subequations}

\begin{theorem}\label{thm: non-vanishing-O}
	In the even orthogonal case, we have the following necessary and sufficient conditions for $\pi^\O(\underline p, \underline b) \not =0$:
\begin{enumerate}[label=\rm{(\arabic*)}]

\item
	$\forall i \in S_{\underline\epsilon}$, $b_i = 0$;

\item
	$\forall i= 0, \cdots, \frac{r-1}{2}$,
\begin{align*}
	p_i - p_{i+1} &\geqslant (m_{2i+1} - 1) + \alpha_i + \beta_{i+1}, \\ q_i - q_{i+1} &\geqslant (m_{2i+1} - 1) + \beta_i + \alpha_{i+1}
\end{align*}
where we set $p_{\frac{r+1}2}= q_{\frac{r+1}2} = 0$;

\item
	$\forall$ interval $[k , l] \subseteq S_{\underline\epsilon}$ such that $k> 0$,
\begin{align*}
	\sum_{i = k-1}^l ( p_i - p_{i+1} - (m_{2i+1} - 1) - \alpha_i - \beta_{i+1} ) \geqslant l - k + 1, \\ \sum_{i = k-1}^l ( q_i - q_{i+1} - (m_{2i+1} - 1) - \beta_i - \alpha_{i+1} ) \geqslant l - k + 1.
\end{align*}
\end{enumerate}
\end{theorem}

	The above two criteria will be verified by calculating the {associated cycles} of $\pi(\underline p, \underline b)$ in Subsection \ref{subsec: calculation}.

\subsection{Associated cycles}
	The theory of associated cycles was developed by Vogan.
	We briefly review it in this subsection following \cite[Section 8.1]{BMSZ:2023}.

	Let $G = \Sp_{2m}(\R)$, $\SO(p,q)$ or $\O(p, q)$, $K$ be its maximal compact subgroup, $\la g$, $\la k$ be the complex Lie algebras of $G$, $K$ respectively, and $\la g = \la k \oplus \la p$ be the Cartan decomposition.
	We identify $\la g$, $\la k$, $\la p$ with their linear duals $\la g^*$, $\la k^*$, $\la p^*$ respectively via the trace form.
	The associated cycles of representations of $G$ are defined to be certain vector bundles over some nilpotent $K(\C)$-orbits in $\la p^*$.

	To be more precise, let $\KO$ be a nilpotent $K(\C)$-orbit in $\la p^*$, and denote the Grothendieck group of the category of $K(\C)$-equivariant algebraic vector bundles over $\KO$ by $\GG(\KO)$.
	For a nilpotent $G(\C)$-orbit $\GO$ in $\la g^*$, it is well-known that $\GO \cap \la p^*$ is a finite union of nilpotent $K(\C)$-orbits (see \cite{KottwitzRallis:1971}).
	Then we define
\[\GG (\GO) = \bigoplus_{\KO \subset \GO \cap \la p^* \textrm{ is a } K \textrm{-orbit}} \GG (\KO).\]

	For a unipotent A-parameter $\psi$ of $G$, we attach a nilpotent $\D G$-orbit $\D \GO_\psi$ in $\D{\la g}$ as in Subsection \ref{subsec: Arthur packets}.
	Denote the Barbasch-Vogan dual (see \cite[Definition 4.5]{BMSZ:2023} for a combinatorial definition) of $\D \GO_\psi \subset \D {\la g}$ by $\GO_\psi \subset \la g$, or by $\GO$ if $\psi$ is clear.
	Due to \eqref{abvar}, any $\pi \in \Pi^\Ar_\psi(G) \subseteq \Pi_{\D \GO}(G)$ is $\GO$-bounded in the sense of \cite[Section 5]{BMSZ:2023}.
	Let $V$ be the underlying $(\la g, K)$-module of $\pi$, and pick a filtration
\[\mathcal F: \cdots \subseteq V_{-1} \subseteq V_0 \subseteq V_1 \subseteq \cdots\]
	of $V$ that is good in the following sense:
\begin{itemize}
\item
	$V_i \subset V$ is a finite-dimensional $K(\C)$-subrepresentation for each $i \in \Z$;
\item
	$\la g V_i \subseteq V_{i+1}$ for each $i\in \Z$ and $V_i+ \la g V_i = V_{i+1}$ for sufficiently large $i \in \Z$;
\item
	$\bigcup_i V_i = V$ and $V_i = 0$ for some $i \in \bZ$.
\end{itemize}
	Then
\[\Gr V = \Gr(V, \mathcal F) : = \bigoplus_{i \in \bZ} V_i/ V_{i-1}\]
	is a finitely generated $(\C[\la p], K)$-module, where we identify $\C[\la p] \cong \Sym{\la p}$ via the isomorphism $\la p \cong \la p^*$.
	Due to a result of Vogan (see \cite[Lemma 8.2]{BMSZ:2023}), $\Gr V$ is $\GO$-bounded in the sense that $I_{\overline \GO \cap \la p}^ i \cdot \Gr V = 0$ for some $i \in \bN$, where $I_{\overline \GO \cap \la p} \subset \C[\la p]$ is the radical ideal of $\overline \GO \cap \la p \subset \la p$.
	For each $i \in \bN$, the $(\C[\la p], K)$-module $U_i: = \left( I_{\overline \GO \cap \la p}^ i \cdot \Gr V\right) /\left( I_{\overline \GO \cap \la p}^ {i+1} \cdot \Gr V \right)$ descends to a $(\C[\overline \GO \cap \la p], K)$-module, and gives rise to a vector bundle $\AC_\KO(U_i)$ over each $K(\C)$-orbit $\KO \subset \overline \GO \cap \la p$.
	Thus, we have
\[\AC_\GO(\Gr V) := \sum_{i \in \bN} \sum_{\KO \subseteq \GO \cap \la p}
	\AC_\KO (U_i) \in \GG(\GO).\]
	This element turns out to be independent of the choice of good filtration $\mathcal F$, so we can denote it by $\AC_\GO(V)$, $\AC(V)$, or $\AC(\pi)$, and call it the associated cycle of $\pi \in \Pi_{\D \GO}(G)$.
	According to \cite[Lemma 10.8]{BMSZ:2023}, $\AC(\pi) \not = 0$ for any $\pi \in \Pi_{\D \GO}(G)$.

\subsection{Marked Young diagrams}
	In this subsection, we review the combinatorial object, \textit{Marked Young diagram} introduced in \cite[Section 9]{BMSZ:2023}, which describes the associated cycle $\AC(\pi)$ of a representation $\pi \in \Pi^\Ar_{\D \GO}(G)$.

	It is well-known that the nilpotent $G(\C)$-orbits in $\la g$ can be described by certain Young diagrams.
	We view a Young diagram $\iota$ as a map $\bN_+ \to \bN$ with finite support, where $\iota(i)$ equals the number of rows of length $i$ in $\iota$.
	Define its size $|\iota| \in \bN$ by
\[\sum_{i \in \bN_+} i \cdot \iota(i).\]
	Denote the following set of Young diagrams by $\YD_\cs$:
\begin{equation}\label{eq: YD-Sp}
	\left\{ \iota: \bN_+ \to \bN \textrm{ has finite support} \mid
	|\iota|= 2m, 
	\textrm{ and } \forall i \in \bN_+, \iota(2i-1) \in 2\bN \right\}
	\end{equation}
	if $G = \Sp_{2m}(\R)$, and
\begin{equation}\label{eq: YD-O}
	\left\{ \iota: \bN_+ \to \bN \textrm{ has finite support} \mid
	|\iota| = p+q,
	\textrm{ and } \forall i \in \bN_+, \iota(2i) \in 2\bN \right\}
	\end{equation}
	if $G= \O(p, q)$.
	Note that in the latter case, $\YD_\cs$ depends only on $p+q$.
	The nilpotent $G(\C)$-orbits in $\la g$ are in bijection with $\YD_\cs$.
	In the rest of this section, we denote a Young diagram in $\YD_\cs$ by $\GO$.

	The nilpotent $K(\C)$-orbits in $\la p$ are described by \textit{signed Young diagram} defined as follows.
	A signed Young diagram $\KO$ is a map $\bN_+ \to \bN \times \bN$, $i \mapsto (p_i, q_i)$ with finite support.
	Define its signature $\Sign(\KO) = (p_\KO, q_\KO) \in \bN \times \bN$ by
\[\sum_{i \in \bN_+} ( i \cdot p_{2i} + i \cdot q_{2i}, i \cdot p_{2i} + i \cdot q_{2i} )	+
	\sum_{i \in \bN_+} ( i \cdot p_{2i-1} + (i-1) \cdot q_{2i-1}, (i-1) \cdot p_{2i-1} + i \cdot q_{2i-1} ).\]
	Denote the following set of signed Young diagrams by $\SYD_\cs$:
\[\left\{\KO: i \mapsto (p_i, q_i) \textrm{ has finite support} \mid
	\Sign(\KO) = (m, m), \textrm{ and }
	\forall i \in \bN_+, p_{2i-1} = q_{2i-1} \right\}\]
	if $G= \Sp_{2m}(\R)$, and
\[\left\{\KO: i \mapsto (p_i, q_i) \textrm{ has finite support} \mid
	\Sign(\KO) = (p, q), \textrm{ and }
	\forall i \in \bN_+, p_{2i} = q_{2i} \right\}\]
	if $G= \O(p, q)$.
	Then the nilpotent $K(\C)$-orbits in $\la p$ are in bijection with $\SYD_\cs$, as presented in \cite[Subsection 9.2]{BMSZ:2023}.
	Moreover, a $K(\C)$-orbit $\KO$ is contained in a $G(\C)$-orbit $\GO$ if and only if, when viewed as (signed) Young diagrams, each $\GO(i)$ equals $p_i+ q_i$, where $(p_i, q_i) = \KO(i)$.

	A marked Young diagram $\LB$ is a map $\bN_+ \to \bZ \times \bZ$, $i \mapsto (p_i, q_i)$ with finite support.
	Let $\abs: \bZ \times \bZ \to \bN \times \bN$ be the natural map defined by taking absolute values.
	Then for each marked Young diagram $\LB$, $\abs(\LB)$ is a signed Young diagram.
	For $\KO \in \SYD_\cs$, define $\MYD_\cs(\KO)$ as the following set of marked Young diagrams:
\[\left\{ \LB: i \mapsto (p_i, q_i) \textrm{ has finite support} \mid \abs(\LB) = \KO, \textrm{and } \forall i \in \bN_+, p_{2i-1} = q_{2i-1} \in \bN \right\}\]
	if $G = \Sp_{2m}(\R)$ and
\[\left\{ \LB: i \mapsto (p_i, q_i) \textrm{ has finite support} \mid \abs(\LB) = \KO, \textrm{and } \forall i \in \bN_+, p_{2i} = q_{2i} \in \bN \right\}\]
	if $G = \O(p, q)$.
	Then $\MYD_\cs(\KO)$ is in bijection with a particular set $\AOD(\KO)$ of isomorphism classes of $K(\C)$-equivariant line bundles over $\KO$ called \textit{admissible orbit data}, when the latter set is non-empty.
	For the definition we refer to \cite[Definition 4.2]{BMSZ:2023}, and the bijection $\AOD(\KO) \cong \MYD_\cs(\KO)$ is given in \cite[Subsection 9.3]{BMSZ:2023}.
	For a nilpotent $G(\C)$-orbit $\GO \in \YD_\cs$, we define
\[\MYD_\cs (\GO) = \bigsqcup_{\KO\in \SYD_\cs, \KO \subseteq \GO} \MYD_\cs (\KO),	\quad
	\AOD (\GO) = \bigsqcup_{\KO\in \SYD_\cs, \KO \subseteq \GO} \AOD (\KO).\]
	From \cite[Proposition 9.4, Theorem 10.2]{BMSZ:2023} we know that $\forall \pi \in \Pi_{\D \GO}(G)$,  the associated cycle $\AC(\pi) \in \GG(\GO)$ lies in the subgroup generated by $\AOD(\GO)$, so we can represent $\AC(\pi)$ by an element in
\[\bZ[\MYD_\cs(\GO)] = \bigoplus_{\KO \in \SYD_\cs, \KO \subseteq \GO} \bZ [\MYD_\cs(\KO)].\]

\subsection{Recursive formula}
	In this subsection, we present a recursive formula for $\AC(\pi)$, $\pi \in \Pi^\Ar_\psi(G)$, 
  where $\psi$ is a unipotent A-parameter of $\Sp_{2m}(\R)$ or $\O(n-\epsilon, n+ \epsilon)$ with good parity.
  
	We decompose $\psi$ as in \eqref{eq: decomposition-of-unipotent-parameter-Sp} or  \eqref{eq: decomposition-of-unipotent-parameter-O}.
  Let  $\X(\psi)$ be the set defined by \eqref{eq: combinatoric-parameter-Sp} or \eqref{eq: combinatoric-parameter-O}.
  For $(\underline p, \underline b) \in \X(\psi)$, we abbreviate $\pi^\Sp(\underline  p, \underline b)$ or $\pi^\O(\underline p, \underline b)$ to $\pi(\underline p, \underline b)$.
Denote $S = \{1\leqslant i \leqslant \frac{r-1}2 \mid m_{2i-1} = m_{2i}\}$ and $S[i]:=  \{j \in S \mid j \geqslant i\}$.
For $\underline \kappa = (\kappa_j \mid j \in S[i]) \in \{0, 1\}^{S[i]}$, we define $\underline \kappa^{i+1} := (\kappa_j \mid j \in S[i+1]) \in \{0, 1\}^{S[i+1]}$ and
\begin{equation}\label{eq: def-of-alpha-beta-kappa}
	\alpha_j(\underline \kappa) : = \begin{cases}
		0,	&\textrm{if } j \not \in S,	\\
		\kappa_j,	&\textrm{if } j \in S,
		\end{cases}
		 \quad
	\beta_j(\underline \kappa)  :=  \begin{cases}
		0,	&\textrm{if } j \not \in S,	\\
		1- \kappa_j,	&\textrm{if } j \in S,
		\end{cases}
	\end{equation}
	for $j = i, \cdots, \frac{r+1}2$.
  
\begin{theorem}\label{thm: associated cycle-Sp}
	Suppose $G = \Sp_{2m}(\R)$.
	Fix $(\underline p, \underline b) \in \X(\psi)$, and we have defined a representation $\pi_i$ of $G_i = \Sp_{2n_i}(\R)$ for each $i = 1 ,\cdots, \frac{r-1} 2$ by \eqref{eq: iterative-def-of-pi-Sp}.
	Then
\[\AC(\pi_i) = \sum_{\underline \kappa \in \{0, 1\}^{S[i]}} \LB_{\underline \kappa, i},\]
and we can give a non-vanishing criterion and a recursive formula for $\LB_{\underline{\kappa},{i}}$ as follows.
	Set $m_{r+1} : = 0$, and 
  \[\LB_{\underline \kappa^{\frac{r+1} 2},\frac{r+1}2}(k) := \begin{cases}
    (\frac{m_r-1}2, \frac{m_r -1}2),  &k = 1,  \\
    (0, 0),  &k \geqslant 2.
    \end{cases}\]
\begin{enumerate}[label=\rm{(\arabic*)}]
\item
	The following is a necessary and sufficient condition for $\LB_{\underline \kappa, i} \neq 0$: $b_i = 0$ if $i \in S$ and $\epsilon_{2i-1} = \epsilon_{2i}$; 
  $\kappa_i = 1-b_i$ if $i \in S$ and $\epsilon_{2i-1} \not = \epsilon_{2i}$; $\LB_{\underline \kappa^{i+1}, i+1} \neq 0$ and
\begin{equation}\label{eq: non-vanishing-kappa}
	\begin{aligned}
	p_{i} - p_{i+1} - (m_{2i+1} - 1) \geqslant \alpha_i(\underline \kappa) + \beta_{i+1}(\underline \kappa) , \\
	q_{i} - q_{i+1} - (m_{2i+1} - 1) \geqslant \beta_i(\underline \kappa)  + \alpha_{i+1}(\underline \kappa).
	\end{aligned}
	\end{equation}

\item
	For $e = (e_1, e_2) \in \bZ\times \bZ$, write $- e := (- e_1, - e_2)$ and $(a_1, a_2) \cdot e := (a_1 e_1, a_2 e_2)$. If $\LB_{\underline \kappa, i} \neq 0$,
	then
\begin{subequations}\label{eq: recursive}
\begin{equation}\label{eq: recursive-1}
	\LB_{\underline \kappa, i}(1) = \begin{cases}
	(\frac{m_{2i - 1} - m_{2i} - 2}{2}, \frac{m_{2i - 1} - m_{2i} - 2}{2}),	&
		\textrm{if } m_{2i-1} \not = m_{2i},	\\
	(0, 0),	& \textrm{if } m_{2i-1} = m_{2i},
	\end{cases}
	\end{equation}
	and for $k \geqslant 2$,
\begin{equation}\label{eq: recursive-2}
	\LB_{\underline \kappa, i}(k) = \begin{cases}
	(-1)^{b_{i} + \sum_{j \geqslant 2i} \epsilon_{j}} \Big(
		p_{i} - p_{i+1} - (m_{2i+1} - 1) - \alpha_i(\underline \kappa) - \beta_{i+1}(\underline \kappa),	&	\\
	\quad	(-1)^{\epsilon_{2i-1}+\epsilon_{2i}} (q_{i} - q_{i+1} - (m_{2i+1} - 1) - \beta_i(\underline \kappa) - \alpha_{i+1}(\underline \kappa))
	\Big),	&k = 2,	\\
	\LB_{\underline \kappa^{i+1}, i+1}(k-2),	& k \in 3 + 2\bN,	\\
	(-1)^{b_{i} + \sum_{j \geqslant 2i} \epsilon_{j}}((-1)^{\epsilon_{2i-1}+ \epsilon_{2i}}, 1) \cdot \LB_{\underline \kappa^{i+1}, i+1}(k-2),
		& k \in 4 + 4\bN,	\\
	(-1)^{b_{i} + \sum_{j \geqslant 2i} \epsilon_{j}}(1, (-1)^{\epsilon_{2i-1}+ \epsilon_{2i}}) \cdot \LB_{\underline \kappa^{i+1}, i+1}(k-2),
		& k \in 6 + 4\bN.
	\end{cases}
	\end{equation}
\end{subequations}
\end{enumerate}
\end{theorem}

\begin{theorem}
\label{thm: associated cycle-O}
	Let $G^* = \O(n-\epsilon, n+\epsilon)$.
	Fix $(\underline p, \underline b) \in \X(\psi)$, and we have defined the representation $\pi^\O(\underline p, \underline b)$ of $G = \O(p_0, q_0)$ by \eqref{eq: def-of-pi-O}.
	Recall that
\[\AC(\pi^\Sp( \underline p^1, \underline b^1) ) = \sum_{\underline \kappa \in \{0, 1\}^S} \LB_{\underline \kappa, 1},\]
	where $\underline p^1,\underline b^1$ are the last $\frac{r-1}{2}$ components of $\underline p$, $\underline b$.
	Then
\[\AC(\pi^\O(\underline p, \underline b)) = \sum_{\underline \kappa \in \{0, 1\}^S} \LB_{\underline \kappa},\]
	and we give a non-vanishing criterion and formula for $\LB_{\underline \kappa}$ as follows.

\begin{enumerate}[label=\rm{(\arabic*)}]
\item
	We have defined $\alpha_1(\underline \kappa)$ and $\beta_1(\underline \kappa)$ by \eqref{eq: def-of-alpha-beta-kappa}.
	Then $\LB_{\underline \kappa} \not = 0$ if and only if $\LB_{\underline \kappa, 1} \not =0$ and
\begin{align*}
	p_{0} - p_{1} - (m_{1} - 1) &\geqslant \beta_1(\underline \kappa), \\ 
    q_{0} - q_{1} - (m_{1} - 1) &\geqslant \alpha_1(\underline \kappa).
\end{align*}

\item
	If $\LB_{\underline \kappa} \not  = 0$, then for $k \geqslant 1$,
\[\LB_{\underline \kappa}(k) = 
	\begin{cases}
	(-1)^{b_{0}}  \Big(
		p_{0} - p_{1} - (m_{1} - 1) - \beta_1(\underline \kappa),	&	\\
		\quad (-1)^{\epsilon_0} (q_{0} - q_{1} - (m_{1} - 1) - \alpha_1(\underline \kappa) )
	\Big),		& k = 1,	\\
	\LB_{\underline \kappa, 1}(k-1),	&k \in 2 + 2 \bN,	\\
	{(-1)^{b_0} \left( (-1)^{\epsilon+ \epsilon_0}, (-1)^{\epsilon} \right)} \cdot \LB_{\underline \kappa, 1}(k-1),	&k \in 3+ 4\bN,	\\
	(-1)^{b_0} \left( 1, (-1)^{\epsilon_0} \right) \cdot \LB_{\underline \kappa, 1}(k-1),	&k \in 5+ 4\bN,
	\end{cases}
	\]
\end{enumerate}
\end{theorem}

	Our calculation of associated cycles implies the following results.

\begin{corollary}\label{cor: multiplicity free}
	For each $(\underline p, \underline b)$, $\AC(\pi(\underline{p}, \underline{b}))$ is multiplicity-free.
	Moreover, the associated $K(\C)$-orbits are all distinct.
\end{corollary}

\begin{proof}[Proof of Corollary \ref{cor: multiplicity free}, Case $\Sp$]
	According to our result in Theorem \ref{thm: associated cycle-Sp}, if $\pi(\underline p, \underline b) \not =0$, then
\[\AC(\pi(\underline p, \underline b)) = \sum_{\underline \kappa \in \{0, 1\}^S} \LB_{\underline \kappa},\]
	where $\LB_{\underline \kappa}$ is a line bundle over a $K(\C)$-orbit in $\la p$, and we denote this $K(\C)$-orbit by $\abs(\LB_{\underline \kappa})$.
	It suffices to show that $\abs(\LB_{\underline \kappa}) \not = \abs(\LB_{\underline \kappa'})$ whenever they are non-zero and $\underline \kappa \not = \underline \kappa'$.
	We prove this by induction on $r$.
	If $r = 1$, this is trivial.
	Suppose $r>1$ and $0 \not = \abs(\LB_{\underline \kappa}) = \abs(\LB_{\underline \kappa'})$ for some $\underline \kappa, \underline \kappa' \in \{0, 1\}^S$.
	Then the recursive formula in Theorem \ref{thm: associated cycle-Sp} (2) and our induction hypothesis imply that $\underline \kappa^2 = \underline \kappa^{\prime, 2}$.
	If $1 \not \in S$, then $\underline \kappa = \underline \kappa^2$ and $\underline \kappa' = \underline \kappa^{\prime, 2}$. Hence  $\underline \kappa = \underline \kappa'$.
	If $1 \in S$, then $\underline \kappa = (\kappa_1, \underline \kappa^2)$ and $\underline \kappa' = (\kappa'_1, \underline \kappa^{\prime, 2})$. We can  deduce $\kappa_1 = \kappa'_1$ from $\abs(\LB_{\underline \kappa})(2) = \abs(\LB_{\underline \kappa'}) (2)$, and again conclude that $\underline \kappa = \underline \kappa'$.
\end{proof}

\begin{proof}[Proof of Corollary \ref{cor: multiplicity free}, Case $\O$]
	This follows from the formula in Theorem~\ref{thm: associated cycle-O} and Corollary~\ref{cor: multiplicity free} in case $\Sp$.
\end{proof}

\begin{corollary}\label{cor: distinction}
	Suppose both $(\underline{p}, \underline{b})$ and $(\underline{p}', \underline{b}') \in \X(\psi)$ parametrize non-zero representations.
	The following statements are equivalent.
\begin{enumerate}[label=\rm{(\arabic*)}]
\item
	$(\underline{p}, \underline{b}) = (\underline{p}', \underline{b}')$.
\item
	$\pi(\underline{p}, \underline{b}) = \pi(\underline{p}', \underline{b}')$.
\item
	$\AC(\pi(\underline{p}, \underline{b})) = \AC(\pi(\underline{p}', \underline{b}'))$.
\item
	$\AC(\pi(\underline{p}, \underline{b}))$ and $\AC(\pi(\underline{p}', \underline{b}'))$ have a common summand.
\end{enumerate}
\end{corollary}

\begin{proof}[Proof of Corollary \ref{cor: distinction}, Case $\Sp$]
	It is obvious that $(1) \Rightarrow (2) \Rightarrow (3) \Rightarrow (4)$.
	Then it suffices to show that $(4) \Rightarrow (1)$.
	We prove this by induction on $r$.
	If $r =1$, this is trivial.
	Suppose $r>1$.
	Denote the summands of associated cycles of $\pi(\underline p, \underline b)$, $\pi(\underline p', \underline b')$ by $\LB_{\underline \kappa}$, $\LB'_{\underline \kappa'}$ respectively.
	Suppose $\LB_{\underline \kappa}= \LB'_{\underline \kappa'}$.
By summing over the terms of $\abs(\LB_{\underline \kappa})= \abs(\LB'_{\underline \kappa'})$ we obtain $p_1 + \beta_1(\underline \kappa) = p_1' + \beta_1(\underline \kappa')$ (see also \eqref{eq: row-type-associated-cycle-Sp}).
Thus, if $m_1> m_2$ we have $p_1 = p_1'$;
in this case we also have $b_1 = b_1'$ by comparing the signs in $\LB_{\underline \kappa}(2)$ and $\LB'_{\underline \kappa'}(2)$ according to the formula in Theorem \ref{thm: associated cycle-Sp}(2).
If $m_1 = m_2$, we have $p_1 - \kappa_1 = p_1' - \kappa'_1$.
Since $\kappa_1, \kappa'_1 \in \{0,1\}$, and we have required that $p_1 \equiv p_1' \mod 2$ by \eqref{eq: combinatoric-parameter-Sp}, we deduce $p_1 = p_1'$, $\kappa_1 = \kappa_1'$, and then $b_1 = b_1'$ by Theorem \ref{thm: associated cycle-Sp}(1).
Consequently, $\LB_{\underline \kappa^2, 2} = \LB'_{\underline \kappa^{\prime 2}, 2}$, and we obtain $p_i = p'_i$ and $b_i = b'_i$ for $i \geqslant 2$ by induction hypothesis.
	This finishes the proof.
\end{proof}

\begin{proof}[Proof of Corollary \ref{cor: distinction}, Case $\O$]
	It is obvious that $(1) \Rightarrow (2) \Rightarrow (3) \Rightarrow (4)$.
	Then it suffices to show that $(4) \Rightarrow (1)$.
	Denote the summands of the associated cycles of $\pi^\O(\underline p, \underline b)$, $\pi^\O(\underline p', \underline b')$, $\pi^\Sp(\underline p^1, \underline b^1)$, $\pi^\Sp(\underline p^{\prime, 1}, \underline b^{\prime, 1})$ by $\LB_{\underline \kappa}$, $\LB'_{\underline \kappa'}$, $\LB_{\underline \kappa, 1}$, $\LB'_{\underline \kappa', 1}$ respectively.
	Suppose $\LB_{\underline \kappa} = \LB'_{\underline \kappa'}$.
	By comparing $\LB_{\underline \kappa}(1)$, $\LB'_{\underline \kappa'}(1)$ according to the formula in Theorem \ref{thm: associated cycle-O} (2), it is necessary that $b_0 = b'_0$.
	Hence, $\LB_{\underline \kappa, 1}= \LB'_{\underline \kappa', 1}$.
	Then from Corollary~\ref{cor: distinction} in Case $\Sp$, we obtain $p_i = p'_i$ and $b_i = b'_i$ for $1 \leqslant i \leqslant \frac{r-1}{2}$.
\end{proof}

\begin{proof}[Proof of Theorem \ref{ac}] 
When $G = \Sp_{2m}(\R)$ the conclusion follows from Corollary \ref{cor: distinction}.
When $G = \SO(p,q)$ we deduce it from Corollary \ref{cor: distinction} as follows.
Let $G^{\sharp} = \O(p,q)$, $K^{\sharp} = \O(p) \times \O(q)$, and $K = K^{\sharp} \cap G$.
We first prove that for each $\tau^{\sharp} \in \Pi^\Ar_\psi(G^{\sharp})$, the associated $K^{\sharp}(\C)$-orbits are all single $K(\C)$-orbits.
Suppose $\LB^{\sharp}$ is a component of $\AC(\tau^{\sharp})$ and its support $\KO^{\sharp}$ is the union of two $K(\C)$-orbits.
Then for any point $x \in \KO^{\sharp}$, its stabilizer $K^{\sharp}(\C)_x$ is contained in $K(\C)$.
Then $\LB^{\sharp}$ and $\LB^{\sharp}\otimes \det$ give rise to the same representation of $K^{\sharp}(\C)_x$, and they must be isomorphic to each other.
However, it follows from $\AC(\tau^{\sharp} \otimes \det) = \AC(\tau^{\sharp}) \otimes \det$ that this associated cycle has a common summand $\LB^{\sharp} \otimes \det \cong \LB^{\sharp}$ with $\AC(\tau^{\sharp})$.
This contradicts \eqref{twotoone} and Corollary \ref{cor: distinction}.
Consequently, suppose $\tau^{\sharp} \in \Pi^\Ar_\psi(G^{\sharp})$ has associated cycle
$\AC(\tau^{\sharp}) = \sum_{\underline \kappa} \LB^{\sharp}_{\underline \kappa}$,
then it follows from definition that $\tau = \tau^{\sharp}|_{G} \in \Pi^\Ar_\psi(G)$ has associated cycle
$\AC(\tau) = \sum_{\underline \kappa} \LB^{\sharp}_{\underline \kappa} |_{K}$,
where $\LB^{\sharp}_{\underline \kappa}|_K$ is the irreducible $K(\C)$-line bundle obtained from the restriction of $\LB^{\sharp}_{\underline \kappa}$.

Let $\tau_1$ and $\tau_2\in \Pi^\Ar_\psi(G)$ have a common summand in their associated cycles.
We can take $\tau^{\sharp}_1$ and $\tau^{\sharp}_2 \in \Pi^\Ar_\psi(G')$ such that $\tau^{\sharp}_1|_G = \tau_1$, $\tau^{\sharp}_2|_G= \tau_2$ and their associated cycles have a common summand up to a twist of $\det$.
It follows from Corollary \ref{cor: distinction} that $\tau^{\sharp}_1$ coincides with $\tau^{\sharp}_2$ up to a twist of $\det$.
Thus, we must have $\tau_1 \cong \tau_2$.
Now the conclusion follows.
\end{proof}

\subsection{Combinatorial operations}
	To obtain Theorem \ref{thm: associated cycle-Sp} and \ref{thm: associated cycle-O}, one has to interpret the representation theoretic operations, $\check \Theta(-)$ and $(-)\otimes \det^b (1_{p,q}^{+,-})^\epsilon$, as combinatorial operations.
	We will follow \cite[Subsection 9.4]{BMSZ:2023}.

\subsubsection{Interpretation of $\check \Theta$}

\begin{definition}\label{def: three-operation}
	We define three types of operations: involution, augmentation, truncation.

\begin{enumerate}[fullwidth, label=$(\arabic*)$]
\item
	Suppose $\cs =\Sp_{2m}(\R)$.
	The involution $\invl: \MYD_\cs(\GO) \to \MYD_\cs(\GO)$ sends $\LB$ to
\[(\invl \LB)(i) = \begin{cases}
		-\LB(i),	&i \in 2 + 4 \bN;	\\
		\LB(i),	&i \not \in 2 + 4\bN.
	\end{cases}\]
	It extends to a $\bZ$-linear automorphism $\invl$ over $\bZ[\MYD_\cs(\GO)]$.

\item
	Suppose that $\cs = \O(p, q)$ with $p+q$ even and $\GO \in \YD_\cs$.
	Let $\KO \in \SYD_\cs$ be a $K(\C)$-orbit contained in $\GO$ and $(p_0, q_0) = \KO(1)$.
	Define $\GO'$ and $\KO'$ by $\GO'(i) = \GO(i+1)$ and $\KO'(i) = \KO(i+1)$. 
	One checks from \eqref{eq: YD-Sp} and \eqref{eq: YD-O} that $\GO' \in \YD_{\cs'}$ for some $\cs' = \Sp_{2m}(\R)$ and $\KO'$ is a $K'(\C)$-orbit contained in $\GO'$.
  We define $\LB: =\aug{p_0, q_0} \LB'$ for $\LB' \in \MYD_{\cs'}(\KO')$ by
\[\LB(i)= \begin{cases}
		(p_0, q_0),	&i = 1,	\\
		\LB'(i-1),	&i>1.
	\end{cases}\]
	It extends to a $\bZ$-linear homomorphism $\aug{p_0, q_0}: \bZ[\MYD_{\cs'}(\KO')] \to \bZ[\MYD_{\cs}(\KO)]$.
	When $p_0<0$ or $q_0<0$, we define $\aug{p_0, q_0}$ to be the zero homomorphism.

\item
	Suppose $\cs = \Sp_{2m}(\R)$, and $\GO \in \YD_\cs$.
	Take $n_0 = \frac 1 2\GO(1) \in \bN$, and define $\GO'$ by $\GO'(i) = \GO(i+1)$.
	One checks from \eqref{eq: YD-Sp} and \eqref{eq: YD-O} that $\GO' \in \YD_{\cs'}$ for some $\cs' =\O( p, q)$; it is possible that $p+q$ is odd.
	The augmentation $\MYD_{\cs'}(\GO') \to \MYD_{\cs}(\GO)$ sends $\LB'$ to $\LB: =\aug{n_0, n_0} \LB'$, such that
\[\LB(i)= \begin{cases}
		(n_0, n_0),	&i = 1,	\\
		\LB'(i-1),	&i>1.
	\end{cases}\]
	It extends to a $\bZ$-linear homomorphism $\aug{n_0, n_0}: \bZ[\MYD_{\cs'}(\GO')] \to \bZ[\MYD_{\cs}(\GO)]$.

\item
	Suppose $\cs =\O(p, q)$.
	Take $p_0, q_0 \in \bN$ such that $p_0 + q_0 \leqslant \GO(1)$, and define $\GO'$ by $\GO'(1) = \GO(1) - p_0- q_0$ and $\GO'(i) = \GO(i)$ for $i>1$.
	Then $\GO' \in \YD_{\cs'}$ for some $\cs'= \O (p', q')$.
	The truncation $\trun{p_0, q_0}: \MYD_\cs(\GO) \to \MYD_{\cs'}(\GO') \sqcup\{0\}$ sends $\LB$ to $\LB'$ as follows: write $\LB(1) = (p_1, q_1) \in \bZ \times \bZ$; 
  then $\LB'=0$ unless $(p_1 - p_0)p_0 \geqslant 0$ and $(q_1 - q_0)q_0 \geqslant 0$.
This is the signed condition $\LB\supseteq (p_0,q_0)$ in \cite[(9.21)--(9.22)]{BMSZ:2023}.
When it holds,
\[\LB'(i) = \begin{cases}
		(p_1- p_0, q_1 -q_0),	&i =1,	\\
		\LB(i),	&i>1.
	\end{cases}\]
	It extends to a $\bZ$-linear homomorphism $\trun{p_0, q_0}: \bZ[\MYD_\cs(\GO)] \to \bZ[\MYD_{\cs'}(\GO')]$.
\end{enumerate}
\end{definition}

	We consider the following two cases of $\GO \in \YD_\cs$ and $\GO' \in \YD_{\cs'}$:
\begin{enumerate}[label=\rm{(\arabic*)}]
\item
	$(G, G') = (\Sp_{2m}(\R), \O(p, q))$ with $p+q$ even, $\GO$, $\GO'$ are the Barbasch-Vogan duals of Young diagrams given by partitions $(m_1, \cdots, m_r)$, $(m_2, \cdots, m_r)$ respectively, where $r>0$ and $m_1 \geqslant \cdots \geqslant m_r>0$ are all odd integers;

\item
	$(G, G') = (\O(p, q), \Sp_{2m}(\R))$ with $p+q$ even, $\GO$, $\GO'$ are the Barbasch-Vogan duals of Young diagrams given by partitions $(m_0, \cdots, m_r)$, $(m_1, \cdots, m_r)$ respectively, where $r>0$ and $m_0 \geqslant \cdots \geqslant m_r>0$ are all odd integers.
\end{enumerate}
	One checks from the combinatorial formula for Barbasch-Vogan duality given in \cite[Definition 4.5]{BMSZ:2023} that
	$\GO$ is good for $\nabla_{\cs'}^\cs$ in the sense of \cite[Definition 8.6, Definition 10.1]{BMSZ:2023}, and $\GO' = \nabla_{\cs'}^\cs(\GO)$ according to \cite[Lemma 4.4]{BMSZ:2023}; note that their notation is $\nabla_{\mathsf s'}^{\mathsf s}$, where $\mathsf s$, $\mathsf s'$ are classical signatures of $G$, $G'$ respectively.
	Let $\pi'$ be a $\GO'$-bounded special unipotent representation of $G'$, and we know from \cite[Theorem 10.2]{BMSZ:2023} that the $G$-representation $\pi: = \check \Theta_{G'}^{G}(\pi')$ is $\GO$-bounded.

\begin{proposition}\label{prop: AC-Theta}
	In the case we consider, the associated cycle $ \AC(\pi)\in \bZ[\MYD_\cs(\GO)]$ can be calculated from $ \AC(\pi') \in \bZ[ \MYD_{\cs'}(\GO')]$ using the following formula:

\begin{enumerate}[label=\rm{(\arabic*)}]
\item
	if $\cs = \Sp_{2m}(\R)$ and $m_1 > m_2$, then
\begin{equation}\label{eq: AC-Theta-O-Sp-quasi-dist}
	\AC(\pi) = \invl^{\frac{p-q} 2} \left(\aug{n_0, n_0} \AC(\pi') \right),
	\end{equation}
	where $n_ 0 = \frac{m_1 - m_2 -2} 2$;

\item
	if $\cs = \Sp_{2m}(\R)$ and $m_1 = m_2$, then
\begin{equation}\label{eq: AC-Theta-O-Sp-non-dist}
	\AC(\pi) = \sum_{\kappa \in \{0, 1\}} \invl^{\frac{p-q} 2} \left(\aug{0, 0} \trun{\kappa, 1- \kappa} \AC(\pi') \right);
	\end{equation}

\item
	if $\cs = \O(p, q)$, $\cs' = \Sp_{2m}(\R)$, and write
\[\AC(\pi') = \sum_{\LB' \in \MYD_{\cs'}(\GO')} m_{\LB'} \LB',
\]
then
\begin{equation}\label{eq: AC-Theta-Sp-O}
	\AC(\pi) = \sum_{\LB' \in \MYD_{\cs'}(\GO')} m_{\LB'} \left(\aug{p_{\LB'}, q_{\LB'}}
		\invl^{\frac{p-q}2} \LB' \right), 
	\end{equation}
	where
\[(p_{\LB'}, q_{\LB'}) = (p-m, q-m) - \sum_{i \in \bN_+} (\abs( \LB'))(i).\]
\end{enumerate}
\end{proposition}
\begin{proof}
	This follows from \cite[Definition 3.5, Proposition 8.4, Theorem 9.2]{BMSZ:2023}.
\end{proof}
\begin{remark}
Note that our definition of $\check \Theta_{\O(p,q)}^{\Sp_{2m}(\R)}(-)$ in \eqref{eq:Theta-Sp-O} is slightly different from that of \cite[Page 20, 33]{BMSZ:2023}.
Our modification is necessary for the validity of Proposition \ref{prop: AC-Theta}.
\end{remark}

\subsubsection{Interpretation of sign twist}
\begin{definition}\label{def: sign-twist}
	Suppose $\cs = \O(p, q)$.
	For each $(\epsilon^+, \epsilon^-) \in (\bZ/2\bZ)^2$, define the sign twist $\MYD_\cs(\GO) \to \MYD_\cs(\GO)$, $\LB \mapsto \LB \otimes (\epsilon^+, \epsilon^-)$ by
\[(\LB \otimes(\epsilon^+, \epsilon^-))(i) = \begin{cases}
	((-1)^{\epsilon^+}, (-1)^{\epsilon^-}) \cdot \LB(i),	&i \in 1 + 4\bN,\\
	\LB(i),	&i \in 2 + 2\bN,\\
	((-1)^{\epsilon^-}, (-1)^{\epsilon^+}) \cdot \LB(i),	&i \in 3 + 4\bN;
	\end{cases}\]
	recall the notations in Theorem \ref{thm: associated cycle-Sp} where by $(a_1, a_2) \cdot (e_1, e_2)$ we mean $(a_1 e_1, a_2 e_2)$.
	It extends to a $\bZ$-linear automorphism $\otimes (\epsilon^+, \epsilon^-)$ over $\bZ[\MYD_\cs(\GO)]$.
\end{definition}

\begin{lemma}
	Let $\cs = \O(p, q)$, $\GO \in \YD_\cs$, and $\pi$ be an $\GO$-bounded representation of $G$.
	Then $\forall b, \epsilon \in \{0, 1\}$, $\pi\otimes \det^b(1_{p,q}^{+,-})^\epsilon$ is also $\GO$-bounded.
    When $\pi$ is a special unipotent representation attached to $\GO$,
    we have the following equality in $\bZ[\MYD_\cs(\GO)]$:
\begin{equation}\label{eq: AC-sign-twist}
	\AC(\pi \otimes \det^b (1_{p,q}^{+,-})^\epsilon)	= \AC(\pi) \otimes (b, b+ \epsilon),
	\end{equation}
\end{lemma}
\begin{proof}
	This follows easily from the definition of $\det$, $1_{p,q}^{+,-}$, and the bijection $\AOD(\KO) \cong \MYD_{\cs}(\KO)$ given in \cite[(9.16)]{BMSZ:2023}.
\end{proof}

\subsection{Calculation}\label{subsec: calculation}
	In this subsection we verify Theorem \ref{thm: associated cycle-Sp} and \ref{thm: associated cycle-O} by an explicit calculation.
	Our main attention will be paid to Theorem \ref{thm: associated cycle-Sp}, and the conclusions of Theorem \ref{thm: associated cycle-O} follow along the way.

	Recall the notations in Theorem \ref{thm: associated cycle-Sp}.
	Let $\psi$ be a unipotent A-parameter of $\Sp_{2m}(\R)$ with associated representation
\[\rho_\psi = \bigoplus_{i=1}^r \sgn^{\epsilon_i} \boxtimes S_{m_i},\]
	where $r>0$ and $m_1 \geqslant \cdots \geqslant m_r>0$ are all odd integers, and  $\epsilon_i \in \{0, 1\}$ satisfies $\sum_i \epsilon_i \equiv 0 \pmod 2$.
	Fix $(\underline p, \underline b) \in \X(\psi)$ as defined in \eqref{eq: combinatoric-parameter-Sp}, and for each $i = 1, \cdots, \frac{r-1}2$,  we have defined a representation $\pi_i$ of $\Sp_{2n_i}(\R)$ by \eqref{eq: iterative-def-of-pi-Sp}.

	For convenience, let
\[\pi_i': = \check \Theta_{\Sp_{2n_{i+1}}(\R)}^{\O(p_i,q_i)} (\pi_{i+1}) \otimes \det^{b_i} (\chi_{p_i, q_i}^{+, -})^{\epsilon_{2i-1} + \epsilon_{2i}}.\]
	Then $\pi_i \in \Pi_{\D \GO_i}(\Sp_{2n_i}(\R))$, $\pi_i' \in \Pi_{\D \GO_i'}(\O(p_i, q_i))$, where $\D \GO_i$ is the Young diagram given by the partition $(m_{2i-1}, \cdots, m_r)$, and $\D \GO_i'$ is the Young diagram given by the partition $(m_{2i}, \cdots, m_r)$.
	Denote the Barbasch-Vogan dual of $\D \GO_i$, $\D \GO_i'$ by $\GO_i$, $\GO_i'$ respectively.
	One can make them explicit from the combinatorial formula given in \cite[Definition 4.5]{BMSZ:2023}, which is also clear from our calculation of marked Young diagrams.

	To obtain the formula for $\AC(\pi_i)$, we use reverse induction on $i =1, \cdots, \frac{r-1}2$.
	We also have to calculate $\AC(\pi_i')$ and verify the following result:
\begin{lemma}\label{lem: associated-cycle-Sp}
	Write
\[\AC(\pi_i) = \sum_{\underline \kappa \in \{0, 1\}^{S[i]}} \LB_{\underline \kappa, i}.\]
	Then $\forall \underline \kappa \in \{0, 1\}^{S[i]}$ such that $\LB_{\underline \kappa, i} \not = 0$,
\begin{equation}\label{eq: row-type-associated-cycle-Sp}
	\sum_{k \in \bN_+} ( \abs(\LB_{\underline \kappa, i}))(k) =
	(p_i - n_i + m_{2i-1} -1 + \beta_i(\underline \kappa), 
	q_i - n_i + m_{2i-1} -1 + \alpha_i(\underline \kappa)).
	\end{equation}
	Recall that $\alpha_i(\underline \kappa)$, $\beta_i(\underline \kappa)$ are defined in Theorem \ref{thm: associated cycle-Sp} (1).
\end{lemma}
This lemma is indeed a corollary of the explicit formula in Theorem \ref{thm: associated cycle-Sp}.
We will deduce it together with Theorem \ref{thm: associated cycle-Sp} from the induction hypothesis that \eqref{eq: row-type-associated-cycle-Sp} and Theorem \ref{thm: associated cycle-Sp} holds for $\pi_{i+1}$.

\subsubsection{Starting point at $i = \frac{r-1} 2$}
	Suppose $i = \frac{r-1} 2$.
	Since $\pi_{i+1} = \pi_{\frac{r+1} 2}$ is the trivial representation of $\Sp_{m_r -1}(\R)$, we have
\[\GO_{i+1}(k) = \begin{cases}
		m_r -1,	&k = 1,	\\
		0,	&k>1
	\end{cases},\quad
	\AC(\pi_{i+1})(k) = \begin{cases}
		(\frac{m_r -1}2, \frac{m_r-1}2),	&k = 1,	\\
		(0, 0),	&k>1
	\end{cases}.\]

	Recall from \eqref{eq: AC-Theta-Sp-O} and \eqref{eq: AC-sign-twist} that
\[\AC(\pi_{i}') = \left( \aug{p', q'} \invl^{\frac{p_{i} - q_{i}}2} \AC(\pi_{i+1}) \right) 
		\otimes (b_i, b_{i} + \epsilon_{2i-1} + \epsilon_{2i}),\]
	where
\[(p', q') = (p_{i} - \frac{m_r -1}2, q_{i} - \frac{m_r -1}2) - \sum_{k \in \bN_+}\left( \abs(\AC(\pi_{i+1}) ) \right)(k) =
	(p_{\frac{r-1} 2} - (m_r -1), q_{\frac{r-1} 2} - (m_r -1) ).\]
	It follows from Definition \ref{def: three-operation} that $\AC(\pi'_{i}) \not = 0$ iff $p', q' \geqslant 0$, which turns out to be
\begin{equation}\label{eq: non-vanishing-O-start}
	\begin{aligned}
	p_{\frac{r-1}{2}} - (m_{r} - 1) \geqslant 0, \\
	q_{\frac{r-1}{2}} - (m_{r} - 1) \geqslant 0.
	\end{aligned}
	\end{equation}
	Moreover, in this case
\[
	\AC(\pi'_{i }) (k) = \begin{cases}
	(-1)^{b_{\frac{r-1} 2 }}\left(p_{\frac{r-1}{2}} - (m_{r} - 1),  
		(-1)^{\epsilon_{r-2} + \epsilon_{r-1}}(q_{\frac{r-1}{2}} - (m_{r} - 1) )\right),	& k = 1, \\
	 (\frac{m_r - 1}{2}, \frac{m_r - 1}{2}),	& k = 2, \\
	 (0,0),	& k > 2.
	\end{cases}
	\]
	In particular, we obtain Theorem \ref{thm: associated cycle-O} in the case $r =1$, where we set $\epsilon_{-1} : = 0$;  note that $m_{r+1} = 0$ by our notation.

	Now we calculate $\AC(\pi_{i})$, where $\pi_{i} = \check \Theta_{\O}^{\Sp} ( \pi'_{i})$.

	\paragraph{Case I} Suppose $m_{r-2} > m_{r-1}$.
	Then
	we are in case (1) of Proposition \ref{prop: AC-Theta}.
	From \eqref{eq: AC-Theta-O-Sp-quasi-dist} we know
\[\AC(\pi_{i}) = \invl^{\frac{p_i - q_i} 2}\left(
		\aug{n_0, n_0}  \AC(\pi'_{i})
	\right),\]
	where $n_0 = \frac{m_{r-2} - m_{r-1} - 2}2$.
	It follows from Definition \ref{def: three-operation} that $\AC(\pi_i) \not = 0$ iff $\AC(\pi'_i) \not =0$, which is equivalent to \eqref{eq: non-vanishing-O-start}; this coincides with Theorem \ref{thm: associated cycle-Sp} (1).
	When it does not vanish,
\[\AC(\pi_{i})(k) = \begin{cases}
	(\frac{m_{r-2} - m_{r-1} - 2}{2}, \frac{m_{r-2} - m_{r-1} - 2}{2}),
		& k =1, \\
	(-1)^{b_{\frac{r-1}{2}} + \epsilon_{r}}\Big(
		(-1)^{ \epsilon_{r-1}} (p_{\frac{r-1}{2}} - (m_{r} - 1)), 
		(-1)^{\epsilon_{r-2} }(q_{\frac{r-1}{2}} - (m_{r} - 1))
	\Big), 
		& k = 2, \\
	 (\frac{m_r - 1}{2}, \frac{m_r - 1}{2}),	& k = 3, \\
	 (0,0),	& k > 3,
	\end{cases}\]
	where we have used $\frac{p_i - q_i}2 \equiv \epsilon_{r-1} + \epsilon_r \pmod{2}$.
	The above formula coincides with \eqref{eq: recursive} and \eqref{eq: row-type-associated-cycle-Sp}.

	\paragraph{Case II} Suppose $m_{r-2} = m_{r-1}$.
	Then
	we are in case (2) of Proposition \ref{prop: AC-Theta}.
	From \eqref{eq: AC-Theta-O-Sp-non-dist} we know
\[\AC(\pi_{i}) = \sum_{\kappa \in \{0, 1\}} \LB_{\kappa, i}, \quad
	\LB_{\kappa, {i}}= \invl^{\frac{p_i - q_i} 2}\left(
		\aug{0, 0} \trun{\kappa, 1- \kappa}\AC(\pi'_{i}) 
	\right).\]
	If $\epsilon_{r-2} \neq \epsilon_{r-1}$, then $\LB_{\kappa, i} \neq 0$ if and only if $\kappa = 1 - b_{\frac{r-1} 2}$ and
\begin{align*}
	p_{\frac{r-1} 2} - (m_{r} - 1) &\geqslant \kappa , \\ q_{\frac{r-1} 2} - (m_{r} - 1) &\geqslant 1 - \kappa.
\end{align*}
	If $\epsilon_{r-2} = \epsilon_{r-1}$, then $\LB_{\kappa, i} \neq 0$ if and only if $b_{\frac{r-1} 2} = 0$ and
\begin{align*}
	p_{\frac{r-1} 2} - (m_{r} - 1) &\geqslant \kappa , \\ q_{\frac{r-1} 2} - (m_{r} - 1) &\geqslant 1 - \kappa.
\end{align*}
	They both coincide with Theorem \ref{thm: associated cycle-Sp} (1).
	When it does not vanish,
\[\LB_{\kappa, i}(k) = \begin{cases}
	(0,0), \quad & k =1, \\
	(-1)^{b_{\frac{r-1}2} + \epsilon_{r}}\Big(
		(-1)^{\epsilon_{r-1}}(p_{i} - (m_{r} - 1) - \kappa),
		(-1)^{\epsilon_{r-2}}(q_{i} - (m_{r} - 1) - (1 - \kappa))\Big),	& k = 2, \\
	 (\frac{m_r - 1}{2}, \frac{m_r - 1}{2}),	& k = 3, \\
	 (0,0), & k > 3,
	\end{cases}\]
	where we have used $\frac{p_i - q_i}2 \equiv \epsilon_{r-1} + \epsilon_r \pmod{2}$.
	This coincides with \eqref{eq: recursive} and \eqref{eq: row-type-associated-cycle-Sp}.

\subsubsection{Reverse induction on $i$}
	Suppose $0 \leqslant i < \frac{r-1}2$, and we have proven Theorem \ref{thm: associated cycle-Sp} for $\pi_{i + 1}$.
	For convenience, we assume
\[0 \not = \AC(\pi_{i+1}) = \sum_{\underline \kappa \in \{0, 1\}^{S[i+1]}} 
		\LB_{\underline \kappa, i+1}; \]
	in particular, $b_j = 0$ for each $j \in S[i+1]$ with $\epsilon_{2j-1} = \epsilon_{2j}$, and $\kappa_j = 1-b_j$ for each $j \in S[i+1]$ with $\epsilon_{2j-1} \not = \epsilon_{2j}$.

	Recall from \eqref{eq: AC-Theta-Sp-O} and \eqref{eq: AC-sign-twist} that
\[\AC(\pi_{i}') = \sum_{\underline \kappa \in \{0, 1\}^{S[i+1]}} \LB'_{\underline \kappa, i}, \quad
	\LB'_{\underline \kappa, i} = \left( \aug{p'_{\underline \kappa}, q'_{\underline \kappa}} 
		\invl^{\frac{p_i - q_i} 2} \LB_{\underline \kappa, i+1} \right)
		\otimes (b_i, b_{i} + \epsilon_{2i-1} + \epsilon_{2i}),\]
	where
\[(p'_{\underline \kappa}, q'_{\underline \kappa}) = 
	(p_{i} - n_{i+1}, q_{i} - n_{i+1}) - \sum_{k \in \bN_+}\left( \abs(\LB_{\underline \kappa, i+1}) \right)(k)\]
	According to \eqref{eq: row-type-associated-cycle-Sp}, if $\LB_{\underline \kappa, i+1} \not = 0$, then
\[(p'_{\underline \kappa}, q'_{\underline \kappa}) = 
	(p_i - p_{i+1} - (m_{2i+1} -1) - \beta_{i+1}(\underline \kappa), q_i - q_{i+1} - (m_{2i+1} -1) - \alpha_{i+1}(\underline \kappa)).\]
	It follows that $\LB'_{\underline \kappa, i} \not = 0$ iff $\LB_{\underline \kappa, i+1} \not = 0$ and
\begin{equation}\label{eq: non-vanish-O}
	\begin{aligned}
	p_{i} - p_{i+1} - (m_{2i+1} - 1) \geqslant \beta_{i+1}(\underline \kappa), \\
	q_{i} - q_{i+1} - (m_{2i+1} - 1) \geqslant \alpha_{i+1}(\underline \kappa);
	\end{aligned}
	\end{equation}
	Moreover, in this case
\[\LB'_{\underline \kappa, i}(k) = \begin{cases}
	(-1)^{b_i}(p_i - p_{i+1} - (m_{2i+1} - 1) - \beta_{i+1}(\underline \kappa),	&	\\
	\quad (-1)^{\epsilon_{2i-1} + \epsilon_{2i}}(q_i - q_{i+1} - (m_{2i+1} -1) - \alpha_{i+1}(\underline \kappa))),	&k =1,	\\
	\LB_{\underline \kappa, i+1}(k-1),	&k \in 2+ 2\bN,\\
	(-1)^{b_i + \sum_{j\geqslant 2i+1} \epsilon_j} ( (-1)^{\epsilon_{2i-1}}, (-1)^{\epsilon_{2i}}) \cdot \LB_{\underline \kappa, i+1}(k-1),	&k \in 3+ 4\bN,	\\
	(-1)^{b_i} (1, (-1)^{\epsilon_{2i-1} + \epsilon_{2i}})\cdot \LB_{\underline \kappa, i+1}(k-1),	&k \in 5+ 4\bN.
	\end{cases}\]
	In particular, we obtain Theorem \ref{thm: associated cycle-O} when we reach the case $i = 0$, where we understand $\epsilon_{-1}  = 0$.

	Now we calculate $\AC(\pi_i)$ for $i = 1, \cdots, \frac{r-1}2$, where $\pi_i = \check \Theta_\O^\Sp(\pi'_i)$.

	\paragraph{Case I} Suppose $m_{2i-1} > m_{2i}$, such that $S[i] = S[i+1]$.
	Then
	we are in case (1) of Proposition \ref{prop: AC-Theta}.
	From \eqref{eq: AC-Theta-O-Sp-quasi-dist} we know
\[\AC(\pi_{i}) = \sum_{\underline \kappa \in \{0, 1\}^{S[i+1]}} \LB_{\underline \kappa, i}, \quad
	\LB_{\underline \kappa, i} =  \invl^{\frac{p_i - q_i} 2}\left(
		\aug{n_0, n_0} \LB'_{\underline \kappa, i}
	\right),\]
	where $n_0 = \frac{m_{2i-1} - m_{2i} - 2}2$.
	It follows that $\LB_{\underline \kappa, i} \not = 0$ iff $\LB'_{\underline \kappa, i} \not = 0$, which is equivalent to $\LB_{\underline \kappa, i+1} \not = 0$ and \eqref{eq: non-vanish-O}; this coincides with Theorem \ref{thm: associated cycle-Sp} (1).
	When it does not vanish,
\[\LB_{\underline \kappa, i}(k) = \begin{cases}
	(\frac{m_{2i-1} - m_{2i} - 2}2, \frac{m_{2i-1} - m_{2i} - 2}2),	&k = 1,	\\
	(-1)^{b_i+ \sum_{j \geqslant 2i+1} \epsilon_j}(
		(-1)^{\epsilon_{2i}} (p_i - p_{i+1} - (m_{2i+1} - 1) - \beta_{i+1}(\underline \kappa) ),	&	\\
		\quad (-1)^{\epsilon_{2i-1}}(q_i - q_{i+1} - (m_{2i+1} -1) - \alpha_{i+1}(\underline \kappa) )
	),	&k =2,	\\
	\LB_{\underline \kappa, i+1}(k-2),	&k \in 3+ 2\bN,\\
	(-1)^{b_i + \sum_{j\geqslant 2i+1} \epsilon_j} 
	( (-1)^{\epsilon_{2i-1}}, (-1)^{\epsilon_{2i}}) \cdot 
	\LB_{\underline \kappa, i+1}(k-2),	&k \in 4+ 4\bN,	\\
	(-1)^{b_i+ \sum_{j\geqslant 2i+1} \epsilon_j} 
	((-1)^{\epsilon_{2i}}, (-1)^{\epsilon_{2i-1}})\cdot 
	\LB_{\underline \kappa, i+1}(k-2),	&k \in 6+ 4\bN.
	\end{cases}\]
	This coincides with \eqref{eq: recursive}.
	Moreover, we can deduce Lemma \ref{lem: associated-cycle-Sp} for $\pi_i$ by assuming this result holds for $i+1$.

	\paragraph{Case II} Suppose $m_{2i-1} = m_{2i}$.
	Then
	we are in case (2) of Proposition \ref{prop: AC-Theta}.
	From \eqref{eq: AC-Theta-O-Sp-non-dist}, we know that
\[\AC(\pi_{i}) = \sum_{\underline \kappa \in \{0, 1\}^{S[i+1]}} \sum_{\kappa \in \{0, 1\}} \LB_{\kappa, \underline \kappa, i}, \quad
	\LB_{\kappa, \underline \kappa, i} =  \invl^{\frac{p_i - q_i} 2} \left(
		\aug{0, 0}  \trun{\kappa, 1 - \kappa } \LB'_{\underline \kappa, i}
	\right).\]
	If $\epsilon_{2i-1} \not = \epsilon_{2i}$, then $\LB_{\kappa, \underline \kappa, i} \not = 0$ if and only if  $\LB'_{\underline \kappa, i} \not =0$, $\kappa = 1-b_i$, and
\[\begin{aligned}
	p_i - p_{i+1} - (m_{2i+1} - 1) - \beta_{i+1}(\underline \kappa) &\geqslant \kappa,	\\
	q_i - q_{i+1} - (m_{2i+1} - 1) - \alpha_{i+1}(\underline \kappa) &\geqslant 1 - \kappa.
	\end{aligned}\]
	If $\epsilon_{2i-1} = \epsilon_{2i}$, then $\LB_{\kappa, \underline \kappa, i} \not = 0$ if and only if $\LB'_{\underline \kappa, i} \not =0$, $b_i = 0$, and the above inequalities hold.
	Note that \eqref{eq: non-vanish-O} is implied by the above inequalities, so we can replace $\LB'_{\underline \kappa, i} \not = 0$ by $\LB_{\underline \kappa, i+1} \not = 0$.
	Then we obtain the necessary and sufficient condition in Theorem \ref{thm: associated cycle-Sp} (1).

	When it does not vanish,
\[\LB_{\kappa, \underline \kappa, i} (k) = \begin{cases}
	(0, 0), 	&k = 1,	\\
	(-1)^{b_i+ \sum_{j \geqslant 2i+1} \epsilon_j}(
		(-1)^{\epsilon_{2i}} (p_i - p_{i+1} - (m_{2i+1} - 1) - \beta_{i+1}(\underline \kappa) - \kappa),	&	\\
		\quad (-1)^{\epsilon_{2i-1}}(q_i - q_{i+1} - (m_{2i+1} -1) - \alpha_{i+1}(\underline \kappa) - (1- \kappa ))
	),	&k =2,	\\
	\LB_{\underline \kappa, i+1}(k-2),	&k \in 3+ 2\bN,\\
	(-1)^{b_i + \sum_{j\geqslant 2i+1} \epsilon_j} 
	( (-1)^{\epsilon_{2i-1}}, (-1)^{\epsilon_{2i}}) \cdot 
	\LB_{\underline \kappa, i+1}(k-2),	&k \in 4+ 4\bN,	\\
	(-1)^{b_i+ \sum_{j\geqslant 2i+1} \epsilon_j} 
	((-1)^{\epsilon_{2i}}, (-1)^{\epsilon_{2i-1}})\cdot 
	\LB_{\underline \kappa, i+1}(k-2),	&k \in 6+ 4\bN.
	\end{cases}\]
	This coincides with \eqref{eq: recursive}.
	Moreover, we can deduce Lemma \ref{lem: associated-cycle-Sp} for $\pi_i$ by assuming this result for $i+1$.

	In summary, we verified Theorem \ref{thm: associated cycle-Sp}, Theorem \ref{thm: associated cycle-O}, and Lemma {\ref{lem: associated-cycle-Sp}} during the above induction.

\subsection{Nonvanishing criterion}
	This subsection is devoted to a proof of Theorem \ref{thm: non-vanishing-Sp}. The proof of Theorem \ref{thm: non-vanishing-O} is similar.

	Since $\pi^\Sp(\underline{p}, \underline{b}) \neq 0$ if and only if $\AC(\pi^\Sp(\underline{p}, \underline{b})) \neq 0$, it suffices to determine the non-vanishing condition for the associated cycles.
	By Theorem \ref{thm: associated cycle-Sp}, we can write
\[\AC(\pi^\Sp(\underline{p}, \underline{b})) = \sum_{\underline \kappa \in \{0, 1\}^S} \LB_{\underline \kappa},\]
	which does not vanish if and only if
\begin{enumerate}[label=\rm{(\alph*)}]
\item
	$b_i = 0$ for all $i \in S$ with $\epsilon_{2i-1} = \epsilon_{2i}$, and
\item
	there exists $\underline{\kappa} \in \{0, 1\}^S$ such that $\kappa_i = 1-b_i$ for all $i \in S$ with $\epsilon_{2i-1} \not = \epsilon_{2i}$, and
\begin{equation}\label{eq: non-vanishing-b}
	\begin{aligned}
	p_{i} - p_{i+1} - (m_{2i+1} - 1) \geqslant \alpha_i(\underline \kappa) + \beta_{i+1}(\underline \kappa) , \\
	q_{i} - q_{i+1} - (m_{2i+1} - 1) \geqslant \beta_i(\underline \kappa)  + \alpha_{i+1}(\underline \kappa) 
	\end{aligned}
	\end{equation}
	for all $i = 1, \cdots, \frac{r-1}2$.
\end{enumerate}
	Note that (a) is exactly Theorem \ref{thm: non-vanishing-Sp} (1).
	We will prove that (b) is equivalent to Theorem \ref{thm: non-vanishing-Sp} (2) and (3), under the assumption of Theorem \ref{thm: non-vanishing-Sp} (1).

\subsubsection{Necessity}
	Suppose first that $\exists \underline \kappa \in \{0, 1\}^S$ satisfies the above condition (b).

	By the condition $\kappa_i=1-b_i$ for $i\in S$ with $\epsilon_{2i-1}\not=\epsilon_{2i}$, $\alpha_i \leqslant \alpha_i(\underline \kappa)$, $\beta_i \leqslant \beta_i(\underline \kappa)$, so (b) implies Theorem \ref{thm: non-vanishing-Sp} (2) trivially.

	For any interval $[k , l] \subseteq S$ with $\epsilon_{2j-1} = \epsilon_{2j}$ for all $j \in [k,l]$ such that $k > 1$, we can sum the inequalities in (b) for $i = k-1, \cdots,  l$ and obtain
\begin{align*}
	\sum_{i = k-1}^{l} ( p_i - p_{i+1} - (m_{2i+1} - 1) )  &\geqslant  \alpha_{k-1}(\underline \kappa) + l - k + 1 + \beta_{l+1}(\underline \kappa) \\ \sum_{i = k-1}^{l} ( q_i - q_{i+1} - (m_{2i+1} - 1) )  &\geqslant \beta_{k-1}(\underline \kappa) +  l - k + 1 + \alpha_{l+1}(\underline \kappa),
\end{align*}
	where we have used $\alpha_i(\underline \kappa) + \beta_i(\underline \kappa) = 1$ for $i \in [k, l] \subset S$.
	Since $\alpha_i = \beta_i = 0$ for $i \in [k, l]$ with $\epsilon_{2i-1} = \epsilon_{2i}$, the above inequalities imply Theorem \ref{thm: non-vanishing-Sp} (3).

\subsubsection{Sufficiency}
\begin{proposition}\label{prop: sufficiency-for-non-zero}
	Let $(\underline p, \underline b) \in \X(\psi)$ satisfy the conditions \textup{(1)-(3)} in Theorem \ref{thm: non-vanishing-Sp}. There exists $\underline \kappa \in \{0, 1\}^S$ such that the above condition \textup{(b)} holds.
	In other words, $\pi^\Sp(\underline p, \underline b)$ does not vanish.
\end{proposition}

\begin{proof}

	It suffices to consider the inequalities \eqref{eq: non-vanishing-b} at $i$ such that $i$ or $i +1 \in S_{\underline\epsilon}$. For any maximal interval $[k, l] \subseteq S_{\underline\epsilon}$, we will choose $\kappa_{i}$ for $k \leqslant i \leqslant l$ such that the inequalities at $k - 1 \leqslant i \leqslant l$ (or $1 \leqslant i \leqslant l$ if $k =1$) are satisfied. If
\begin{align*}
p_{i} - p_{i+1} - (m_{2i+1} - 1) - \alpha_{i} - \beta_{i +1} \geqslant 1, \\
q_{i} - q_{i+1} - (m_{2i+1} - 1) - \beta_{i} - \alpha_{i +1} \geqslant 1
\end{align*}
for all $k-1 \leqslant i \leqslant l$ (or $1 \leqslant i \leqslant l$ if $k =1$), then we can choose $\kappa_{i}$ to be all $0$ or $1$ for $k \leqslant i \leqslant l$. If
\begin{align}
\label{eq: p}
p_{i} - p_{i+1} - (m_{2i+1} - 1) - \alpha_{i} - \beta_{i +1} = 0
\end{align}
for some $k-1 \leqslant i \leqslant l$ (or $1 \leqslant i \leqslant l$ if $k =1$), we set $\kappa_{i} = 0, \kappa_{i+1} = 1$, whenever they are defined and not determined by $\underline{b}$. If 
\begin{align}
\label{eq: q}
q_{i} - q_{i+1} - (m_{2i+1} - 1) - \beta_{i} - \alpha_{i +1} = 0
\end{align}
for some $k-1 \leqslant i \leqslant l$ (or $1 \leqslant i \leqslant l$ if $k =1$), we set $\kappa_{i} = 1, \kappa_{i+1} = 0$, whenever they are defined and not determined by $\underline{b}$. Let $i_1 < \cdots < i_m$ be the integers in $[k-1, l]$ (or $[1, l]$ if $k = 1$) at which \eqref{eq: p} or \eqref{eq: q} is satisfied. 
\begin{enumerate}

\item \eqref{eq: p} (or \eqref{eq: q}) at $i_1$: Set $\kappa_{i} = 0$ (or $1$) for $k \leqslant i < i_1$.

\item \eqref{eq: p} (or \eqref{eq: q}) at $i_m$: Set $\kappa_{i} = 1$ (or $0$) for $i_m < i \leqslant l$.

\item \eqref{eq: p} (or \eqref{eq: q}) at $i_j$, \eqref{eq: q} (or \eqref{eq: p}) at $i_{j+1}$: Set $\kappa_{i} = 1$ (or $0$) for $i_{j+1} \geqslant i > i_j$.

\item \eqref{eq: p} (or \eqref{eq: q}) at $i_j$,  \eqref{eq: p} (or \eqref{eq: q}) at $i_{j+1}$: By Theorem \ref{thm: non-vanishing-Sp} (3), there exists $i_j < i' < i_{j+1}$ such that 
\begin{align*}
& p_{i'} - p_{i'+1} - (m_{2i'+1} - 1) - \alpha_{i'} - \beta_{i' +1} \geqslant 2 \\
(\text{ or } & q_{i'} - q_{i'+1} - (m_{2i'+1} - 1) - \beta_{i'} - \alpha_{i' +1} \geqslant 2.)
\end{align*}
Set $\kappa_{i} = 0$ (or $1$) for $i' < i \leqslant i_{j+1}$ and $\kappa_i = 1$ (or $0$) for $i_{j} < i \leqslant i'$.

\end{enumerate}
Finally, one can check that this choice of $\underline{\kappa}$ does satisfy condition \textup{(b)}.

\end{proof}

\appendix

\section{The endoscopic transfer in local Arthur packet theory}\label{app: spinor-norm}
	The aim of this appendix is to verify Lemma \ref{lem: twist-by-sgn}.
	We take this opportunity to explain the definition of (twisted) endoscopic transfer, and fix some notations for subsequent appendices.

	Throughout this section, let $F = \Q_p$ or $\R$.
	In Subsections \ref{subsec: endoscopy} and \ref{subsec: spectral-transfer}, we introduce some basic concepts in the endoscopic theory of a general twisted group $(G, \tau)$: endoscopic group and spectral transfer.
	In Subsection \ref{subsec: characterization-of-Arthur-packet}, we review the characterization of Arthur packets for the even orthogonal group and reduce the verification of Lemma \ref{lem: twist-by-sgn} to Lemma \ref{lem: char-twist-by-sgn}.
  In Subsection \ref{subsec: admissible-homomorphism} we prove Lemma \ref{lem: char-twist-by-sgn} based on a formula of spinor norm due to Zassenhaus.

\subsection{L-group and endoscopic group}\label{subsec: endoscopy}
	Let $G$ be a connected reductive group over $F$.
	\begingroup
	If $G$ is quasi-split with $F$-Borel pair $(B_G, T_G)$ and based root datum 
	\[
	\Psi_0(G) = (X^*(T_G), \SR(G, T_G), X_*(T_G), \SR^\vee(G, T_G)),
	\]
	 its dual group $\D G$ is the complex connected reductive group with
\[\Psi_0(\D G) \cong (X_*(T_G), \SR^\vee(G, T_G), X^*(T_G), \SR(G, T_G)).\]
	Fixing a splitting $\spl_{\D G} = (\D B_G, \D T_G, \{\D X_\alpha\})$, we extend the $\Gal_F$-action on $\Psi_0(\D G)$ uniquely to an action on $\D G$ fixing $\spl_{\D G}$, and set $\L G = \D G \rtimes \Gal_F$.
	An $F$-automorphism $\tau$ of $G$ that preserves a splitting containing $(B_G, T_G)$ acts on $\Psi_0(G)$ and $\Psi_0(\D G)$, and induces a unique automorphism $\D \tau$ of $\D G$ fixing $\spl_{\D G}$, which commutes with $\Gal_F$.
	When $G$ is not quasi-split, take an arbitrary Borel pair $(B_G, T_G)$; every $\sigma \in \Gal_F$ admits $g_\sigma \in G(\bar F)$ such that $\Int(g_\sigma) \circ \sigma$ preserves $(B_G, T_G)$, and the induced automorphism of $\Psi_0(G)$ is independent of $g_\sigma$. Transporting the $\Gal_F$-action along this identification gives $\D G$ and $\L G$ as above.

\begin{example}\label{eg: cases-of-L}
	We record the L-groups for the groups considered in this article.
\begin{enumerate}[label=$(\arabic*)$]
\item
	$G = \GL_N(F)$, with $\tau(g) = J_N g^{-\Tp} J_N^{-1}$ for
\[J_N = \begin{pmatrix}
	&   &1\\
	&\iddots    &   \\
	(-1)^{N-1}  &   &
	\end{pmatrix},\]
	where $g^{-\Tp}$ is the transpose inverse of $g$.
	Then $\tau$ preserves the standard splitting of $G$, given by the upper-triangular Borel subgroup, the diagonal torus and $X_{e_i - e_{i+1}} = E_{i,i+1}$; hence $\D G = \GL_N(\C)$ with trivial $\Gal_F$-action and $\D \tau(g) = J_N g^{-\Tp} J_N^{-1}$.
\item
	$G = \Sp_{2m}(F)$: $\Psi_0(G)$ is of type C$_m$, so $\D G = \SO_{2m+1}(\C)$ with trivial $\Gal_F$-action.
\item
	$G = \SO(V)$ for an orthogonal space $V$ of dimension $2n$ and discriminant $\eta: \Gal_F \to \{\pm 1\}$: $\D G = \SO_{2n}(\C)$, and $\Gal_F$ acts through $\eta$, the nontrivial element of $\Gal_F/\Ker \eta$ acting by conjugation from the non-identity component of $\O_{2n}(\C)$.
\end{enumerate}
	In the last two cases, there is a natural homomorphism $\St: \L G \to \GL_N(\C)$ that realizes $G$ as an endoscopic group of $(\GL_N, \tau)$.
\end{example}

	An endoscopic datum $(H, s, \xi)$ of $(G, \tau)$ consists of a quasi-split connected reductive group $H$ over $F$, a $\D \tau$-semisimple element $s \in \D G$, and an L-homomorphism $\xi: \L H \to \L G$ such that $\xi(\L H) \subseteq \Cent(\L G, s\D \tau)$ and $\xi: \D H \to \Cent(\D G, s\D \tau)^\circ$ is an isomorphism.

\begin{example}\label{eg: cases-of-endo}
	Let $V_0$, $V$ be two orthogonal spaces over $F$ of dimension $2n$, with the same discriminant character, and $\SO(V_0)$ is quasi-split. We use only the following two endoscopic data.
\begin{enumerate}[label=$(\arabic*)$]
\item
	$G^* = \SO(V_0)$ is an endoscopic group of $(\GL_{2n}(F), \tau)$.
	Since $\D \tau(g) = J_{2n} g^{-\Tp} J_{2n}^{-1}$ with $J_{2n}$ skew-symmetric as in Example \ref{eg: cases-of-L}, we take
\[s= \begin{pmatrix}
	1   &   &   \\
	&\ddots &   \\
	&   &(-1)^{2n-1}
	\end{pmatrix}\]
	in the endoscopic datum $(G^*, s, \xi)$.
\item
	$G^* = \SO(V_0)$ is the quasi-split inner form of $G = \SO(V)$, and is regarded as an endoscopic group of $G$.
\end{enumerate}
\end{example}

	\endgroup
\subsection{Stable conjugacy and spectral transfer}\label{subsec: spectral-transfer}
	Let $\ed = (H, s, \xi)$ be an endoscopic datum of $(G, \tau)$.

	A $\tau$-semisimple element $\delta \in G(F)$ is $\tau$-regular if $\Cent(G, \delta \tau)^\circ$ is a torus, and strongly $\tau$-regular if $\Cent(G, \delta \tau)$ is abelian; the strongly $\tau$-regular elements form the set $G_{\tau, \sr}(F)$.
	Two elements $\delta_1, \delta_2 \in G_{\tau, \sr}(F)$ are stable $\tau$-conjugate, written $\delta_1 \sim_{\tau, \st} \delta_2$, if they are $\tau$-conjugate in $G(\bar F)$.
	We denote the rational and stable $\tau$-conjugacy classes in $G_{\tau, \sr}(F)$ by $\Cl_\sr(G, \tau, F)$ and $\Cl_\sr(G, \tau)$.
	When $\tau$ is trivial we omit it from the notation, so that $G_\sr$, $\sim_\st$, $\Cl_\sr(G, F)$ and $\Cl_\sr(G)$ recover the usual notions.

  Let $\pi$ be an admissible representation of $G(F)$. The functional $f \mapsto \Tr \int_{G(F)} f(g) \pi(g) \d g$ on $\Smcp(G)$ gives rise to a distribution on $G(F)$.
  We call it the character distribution of $\pi$.
  This terminology can be applied to $H$ and $G^+ = G \rtimes \lb\tau\rb$ as well.
	Let $\DC H$ denote the space of finite $\C$-linear combinations of irreducible characters of $H$.
  By the fundamental work of Harish-Chandra \cite{H-C:1963,H-C:1999}, elements in $\DC H$ can be represented by a locally integrable function, which is well-defined on regular elements and invariant under conjugation. 
  We denote this function by $\Char{\pi}$ and also call it the character of $\pi$.
  Let $\SC H \subseteq \DC H$ be the subspace of stable elements, i.e.\ those $\Theta$ with $\Theta(\gamma_1) = \Theta(\gamma_2)$ for all $\gamma_1 \sim_\st \gamma_2$; in particular, $\Theta \in \SC H$ can be viewed as a function on $\Cl_\sr(H)$.
	Let $\TC G \tau$ consist of the elements of $\DC {G^+}$ restricted along $G\to G^+$, $g\mapsto g\tau$; we call these restrictions twisted characters of $G(F)$. By the work of Bouaziz \cite{Bouaziz:1987} (in archimedean case) and Clozel \cite{Clozel:1987} (in $p$-adic case), elements in $\TC G \tau$ can be viewed as functions on $\Cl_\sr(G, \tau, F)$.

  \begingroup
  To describe the twisted endoscopic transfer $\Tran_H^\tau: \SC H \to \TC G \tau$, we need the notion of transfer factors.
  It is a map $\Delta: \Cl_\sr(H) \times \Cl_\sr(G, \tau, F) \to \C$ as in \cite[Section 5.1]{KottwitzShelstad:1999}, which is unique up to a scalar and is determined under particular normalization in different cases.
  For the case $(\SO(V_0), \GL_{2n}(F), \tau)$ in Example \ref{eg: cases-of-endo}(1) we use the Whittaker normalization as in \cite[(5.5.2)]{KottwitzShelstad:2012}, and
  for the case $(\SO(V_0), \SO(V))$ in Example \ref{eg: cases-of-endo}(2) we use Kaletha's normalization as in \cite[Subsection 2.2]{Kaletha:2011}.

	For $\gamma \in \Cl_\sr(H)$ and $\delta \in \Cl_\sr(G, \tau, F)$, denote the Weyl denominators by
\begin{equation}\label{eq: Weyl-denominator}
\Wdsc H(\gamma): = |\det_{\la h/ \la t_\gamma} (1 - \gamma) |^{\frac1 2}, \qquad
	\Wdsc[\tau] G(\delta): = | \det_{\la g/ \la t_\delta} (1 - \delta \tau) |^{\frac 1 2},
\end{equation}
	where $\la t_\gamma$ is the fixed point subspace of $\Int(\gamma)$ in $\la h$, and $\la t_\delta$ are the centralizer of the fixed point subspace of $\Int(\delta\tau)$ in $\la g$.
  Suppose $\Theta \in \SC H$ and $\delta \in \Cl_\sr(G, \tau, F)$, we have
\begin{equation}\label{eq: spectral-transfer-formula}
	\left( \Tran_H^\tau \Theta \right) (\delta)=
	\sum_{\gamma \in \Cl_\sr(H),\, \Delta(\gamma, \delta) \neq 0}
		\frac{\Wdsc H(\gamma)^2}{\Wdsc [\tau] G(\delta)^2}
		\Delta(\gamma, \delta)
		\Theta(\gamma), 
\end{equation}
where we note that the sum is finite according to the property of transfer factors (\cite[Section 3.2 and Section 5.1]{KottwitzShelstad:1999}).
	In the classical literature the spectral transfer is defined to be the dual of the smooth transfer; see for example \cite[Chapter I, Section I.2.1 and Section I.2.4]{MW1:2016}. 
  The pointwise formula \eqref{eq: spectral-transfer-formula} follows from this definition and the Weyl integration formula. 
  \endgroup

\subsection{Characterization of local Arthur packets}\label{subsec: characterization-of-Arthur-packet}
	From now on we consider only the cases in Example \ref{eg: cases-of-endo}, and the notation for groups will be slightly different from the general case in previous subsections: $G= \SO(V)$ where $V$ is an orthogonal space over $F$ with dimension $2n$, and $G^* = \SO(V_0)$ is the quasi-split inner form of $G$.

	Recall that $G^*$ is an endoscopic group of $(\GL_{2n}, \tau)$, and $\St: \L G^* \to \GL_{2n}(\C)$ is an L-homomorphism.
	For an A-parameter $\psi: L_F \times \SL_2(\C) \to \L G^*$ of $G^*$, $\rho_\psi: = \St(\psi)$ is an $\D \tau$-stable A-parameter of $\GL_{2n}(F)$, where
\[L_F = \begin{cases}
	W_{\Q_p} \times \SL_2(\C),	& \textrm{if } F = \Q_p;\\
	W_\R,	&\textrm{if } F= \R.
	\end{cases}\] Following Subsection \ref{subsec: A-packet-of-Sp-SO}, we sometimes drop the subscript $\psi$ and write $\rho$ for $\rho_\psi$.
	According to the local Langlands correspondence for the general linear group, $\rho_\psi$ determines a unique irreducible admissible representation $\pi_\rho$ of $\GL_{2n}(F)$.
	Moreover, $\pi_\rho$ is $\tau$-stable.
	As in the Archimedean case considered in Subsection \ref{subsec: A-packet-of-GL}, we fix a Whittaker datum $\wtk_{2n}$ of $\GL_{2n}(F)$, and let $\pi_{\rho, \wtk_{2n}}^+$ be the extension of $\pi$ to $\GL_{2n}(F) \rtimes \lb \tau \rb$ defined by Whittaker normalization.
	Let $\eta_\rho^\tau \in \TC {\GL_{2n}}\tau$ denote the restriction of the character of $\pi_{\rho, \wtk_{2n}}^+$ to $\GL_{2n}(F)\tau$.

\begin{theorem}[{\cite[Theorem 2.2.1]{Arthur:2013}}]\label{thm: char-of-A-packet}
	There is a unique $\eta_\rho^{G^*} \in \SC {G^*}$ such that $\eta_\rho^{G^*}$ is invariant under $\O(V_0)$-conjugation and $\Tran_{G^*}^\tau (\eta_\rho^{G^*}) = \eta_\rho^\tau$.
\end{theorem}
\begin{remark}
Note that Arthur excludes the case that $n =1$ and $\disc V_0$ is trivial.
This case $G^* = \SO(V_0)$ is not an \textit{elliptic} endoscopic group of $\GL_2$, but is quite easy.
Indeed, we have $G^* \cong \GL_1$ and $\Tran_{G^*}^\tau$ coincides with the composition of embedding $\GL_1 \to \GL_1 \times \GL_1$, $g \mapsto (g, g^{-1})$ and parabolic induction.
\end{remark}
\begin{remark}\label{rmk: char-of-A-packet}
  Arthur's original conclusion is a stable distribution $\eta_\psi^{G^*}$ on $\widetilde{\mathcal H}(G^*)$, where $\mathcal H(G^*)$ is the Hecke algebra of smooth, compactly supported functions on $G^*(F)$ that are left and right finite under a maximal compact subgroup, and $\widetilde{\mathcal H}(G^*) \subseteq \mathcal H(G^*)$ consists of functions that are invariant under an order-two group $\mathrm{Out}_{2n}(G^*)$.
  The involution in $\mathrm{Out}_{2n}(G^*)$ is induced by a conjugation from $\O(V_0)$ that preserves the chosen splitting on $G^*$. 
  We can pull $\eta_\psi^{G^*}$ back to an $\O(V_0)$-invariant stable distribution via the average map $\mathcal H(G^*) \to \widetilde{\mathcal H}(G^*)$ with respect to $\mathrm{Out}_{2n}(G^*)$.
  This is the desired $\eta_\rho^{G^*}$.
\end{remark}

	The A-parameter $\psi$ of $G^* = \SO(V_0)$ can also be regarded as an A-parameter of $G= \SO(V)$.
    We define $\eta_\rho^G: = \Tran_{G^*}^G(\eta_\rho^{G^*})$.

\begin{lemma}\label{lem: char-twist-by-sgn}
	Let $\eta$ be a quadratic character of $F^\times$.
	Pull it back along $L_F \to W_F \to F^\times$, and denote the resulting quadratic characters of $L_F$ also by $\eta$.
  Denote the spinor norm of $G^*(F)$, $G(F) \to F^\times/(F^\times)^2$ by $\spn^*$, $\spn$ respectively.
  Then $\eta(\spn^*): G^*(F) \to \{\pm 1\}$ is constant on strongly regular stable conjugacy classes and invariant under $\O(V_0)$-conjugation.
  Moreover, for any $\Theta \in \SC{G^*}$,
  
\begin{enumerate}[label=$(\arabic*)$]
  \item $\Tran_{G^*}^\tau(\Theta \cdot \eta(\spn^*)) = \Tran_{G^*}^\tau(\Theta) \cdot \eta(\det)$, and
  
  \item 
  $\Tran_{G^*}^G(\Theta \cdot \eta(\spn^*)) = \Tran_{G^*}^G(\Theta) \cdot \eta(\spn)$.
\end{enumerate}
\end{lemma}

Under this lemma, we can give the proof of Lemma \ref{lem: twist-by-sgn}.

\begin{proof}[Proof of Lemma \ref{lem: twist-by-sgn}]     
When $G^*$ is not the split $\SO_2$, the endoscopic identity (\cite[Theorem 2.2.1(b), (2.2.6)]{Arthur:2013} for quasi-split group and \cite{MoeglinRenard:2018} for pure inner form) determines the map $\Pi^\Ar_\psi(G) \to \Irr{A_\psi}$, $\pi \mapsto \epsilon_\pi$ and in particular,
\[\eta_\rho^G = e(G)\sum_{\pi \in \Pi^\Ar_\psi(G)} \epsilon_\pi(s_\psi) \Char \pi,\]
where $s_\psi \in A_\psi$ is represented by the image of $(1, -I_2) \in L_F \times \SL_2(\C)$ under $\psi$. 
It follows that the set $\Pi^\Ar_\psi(G)$ is exactly given by those representations with character occurring in the character expansion of $\eta_\rho^G$.
When $n = 1$ and $\disc (V)$ is trivial, the same conclusion also holds.
Recall that $\psi\otimes\eta$ is defined by $\rho_{\psi\otimes\eta}=\rho_\psi\otimes\eta$, so the desired conclusion for $\Pi_\psi(G)$ reduces to the equality $\eta^G_{\rho\otimes \eta} = \eta^G_\rho \cdot \eta(\spn)$.

	 The local Langlands correspondence for $\GL_{2n}(F)$ gives $\pi_{\rho\otimes\eta}=\pi_\rho\otimes\eta(\det)$. Extend $\eta(\det)$ to $\GL_{2n}(F)\rtimes\lb\tau\rb$ by assigning the value $1$ to $\tau$; since $\eta$ is quadratic, this extension is well-defined and compatible with the fixed Whittaker normalization, giving $\eta_{\rho\otimes\eta}^\tau=\eta_\rho^\tau\eta(\det)$.
	By Lemma \ref{lem: char-twist-by-sgn}, the product $\eta_\rho^{G^*}\eta(\spn^*)$ belongs to $\SC{G^*}$ and is $\O(V_0)$-invariant.
	Lemma \ref{lem: char-twist-by-sgn}(1) and the uniqueness in Theorem \ref{thm: char-of-A-packet} therefore give $\eta_{\rho\otimes\eta}^{G^*}=\eta_\rho^{G^*}\eta(\spn^*)$. Applying Lemma \ref{lem: char-twist-by-sgn}(2), we obtain
	$\eta_{\rho\otimes\eta}^G
	=\Tran_{G^*}^G\bigl(\eta_\rho^{G^*}\eta(\spn^*)\bigr)
	=\eta_\rho^G\eta(\spn)$.
\end{proof}

\subsection{Norm and admissible homomorphism}\label{subsec: admissible-homomorphism}
	We follow the notation of Subsection \ref{subsec: spectral-transfer} for the endoscopic datum $\ed = (H, s, \xi)$ of $(G, \tau)$.

	In this setting, there exists a canonical map $\mathcal A_{H/G}$ from semisimple conjugacy classes in $H(\bar F)$ to $\tau$-semisimple $\tau$-conjugacy classes in $G(\bar F)$ \cite[Theorem 3.3.A]{KottwitzShelstad:1999}.
	For a semisimple element $\gamma \in H(F)$, we call it strongly $G$-regular if its image under $\mathcal A_{H/G}$ consists of strongly $\tau$-regular elements in $G$;
	in this case $\gamma$ is strongly regular in $H$ \cite[Lemma 3.3.C]{KottwitzShelstad:1999}.
	We call a strongly $G$-regular element $\gamma$ a norm of $\delta \in G(F)$ if $\delta$ lies in the image of conjugacy class of $\gamma$ under $\mathcal A_{H/G}$;
	in this case we also write $\gamma \to \delta$.
Recall that the transfer factor $\Delta: \Cl_\sr(H) \times \Cl_\sr(G, \tau, F) \to \C$ has the property that $\Delta(\gamma, \delta) \neq 0$  if and only if $\gamma \to \delta$ \cite[Section 5.1]{KottwitzShelstad:1999}.

	Now come to the setting of Lemma \ref{lem: char-twist-by-sgn}.
    Let $G^* = \SO(V_0)$ be a quasi-split even orthogonal group, and $G \mathrel{=} \SO(V)$ be a pure inner form of $G^*$.
    To prove Lemma \ref{lem: char-twist-by-sgn} using \eqref{eq: spectral-transfer-formula}, we compute the factor $\eta(\spn^*)$ on the norms contributing to the sum.

\begin{lemma}\label{lem: spinor-relate-det}
  
\begin{enumerate}[label=$(\arabic*)$]
\item
	If $\delta \in \GL_{2n}(F)$ has a strongly $\GL_{2n}$-regular norm $\gamma^* \in G^*(F)$, then $\spn^*(\gamma^*)$ coincides with the image of $\det(\delta)$ in $F^\times/(F^\times)^2$.

\item
	If $\gamma \in G(F)$ has a strongly regular norm $\gamma^* \in G^*(F)$, then $\spn(\gamma) = \spn^*(\gamma^*)$.
\end{enumerate}
\end{lemma}
\begin{proof}
	(1) One checks from the definiton of $\mathcal A_{H/G}$ that $\gamma^* \in \SO(V_0)$ is a norm of a strongly $\tau$-regular element $\delta \in \GL_{2n}$ if and only if the eigenvalues of $\gamma^*$ are multiplicity free, do not contain $\{\pm 1\}$, and are the same with thoes of $\delta \tau(\delta)$.
	Thus, from Zassenhaus's formula for the spinor norm \cite[Theorem C.5.7]{Conrad:2014} we know
\[
	\spn^*(\gamma^*) = \det\left(\frac{1+\gamma^*}{2}\right) = \det(1+ \delta J_{2n} \delta^{-\Tp} J_{2n}^{-1}) \in F^\times /(F^\times)^2.
\]
Note that $1 + \delta J_{2n} \delta^{-\Tp} J_{2n}^{-1} = (-(\delta J_{2n})^{\Tp} + \delta J_{2n})(\delta^{-\Tp} J_{2n}^{-1})$,
where the determinant of the non-degenerate skew-symmetric matrix $-(\delta J_{2n})^\Tp + \delta J_{2n})$ must be a square in $F^\times$.
Then we obtain $\spn^*(\gamma^*) = \det (\delta^{-\Tp} J_{2n}^{-1}) = \det (\delta )\in F^\times/ (F^\times)^2$.

(2) One also checks from the definition that if the strongly regular element $\gamma^* \in \SO(V_0)$ is a norm of $\gamma \in \SO(V)$ then the eigenvalues of $\gamma^*$ are the same with $\gamma$.
In particular, these eigenvalues can not contain $1$ and $-1$ simultaneously.
When these eigenvalues do not contain $-1$, we know from Zassenhaus's formula that $\spn(\gamma) = \det ({1 + \gamma} ) = \det ({1+ \gamma^*}) = \spn^*(\gamma^*) \in F^\times/ (F^\times)^2$.
When these eigenvalues do no contain $1$, we know from Zassenhaus's formula that $\spn(\gamma) = \spn(-I_{2n})\det ({1 - \gamma} ) = \spn^*(-I_{2n})\det ({1- \gamma^*}) = \spn^*(\gamma^*) \in F^\times/ (F^\times)^2$, where we also use the fact that $\spn(-I_{2n}) = (-1)^n\disc(V) = (-1)^n\disc(V_0) = \spn^*(-I_{2n})$.
\end{proof}

\begin{proof}[Proof of Lemma \ref{lem: char-twist-by-sgn}]
  Let $\Theta\in\SC{G^*}$.
  Zassenhaus's formula gives the $\O(V_0)$-invariance and stable invariance of $\eta(\spn^*)$ on the strongly regular locus.
	Thus, $\Theta\eta(\spn^*)$ also lies in $\SC{G^*}$, and is invariant under $\O(V_0)$-conjugation whenever $\Theta$ is so.
  In the sum \eqref{eq: spectral-transfer-formula}, only norms of $\delta$ contribute. 
  When $\delta \in \GL_{2n}(F)$ is strongly $\tau$-regular, Lemma \ref{lem: spinor-relate-det}(1) gives
\[
	\begin{aligned}
	\bigl(\Tran_{G^*}^\tau(\Theta\eta(\spn^*))\bigr)(\delta)
	&=\sum_{\gamma^* \to \delta}
	\frac{\Wdsc{G^*}(\gamma^*)^2}{\Wdsc[\tau]{\GL_{2n}}(\delta)^2}
	\Delta(\gamma^*,\delta)\Theta(\gamma^*) \eta(\spn^*(\gamma^*))\\
	&=\eta(\det\delta)(\Tran_{G^*}^\tau\Theta)(\delta),
	\end{aligned}
\]
	and when $\gamma$ has strongly $\GL_{2n}$-norms, Lemma \ref{lem: spinor-relate-det}(2) gives
\[
	\bigl(\Tran_{G^*}^G(\Theta\eta(\spn^*))\bigr)(\gamma)
	=\eta(\spn(\gamma))(\Tran_{G^*}^G\Theta)(\gamma).
\]
	Both identities extend to the strongly regular locus by continuity and hence hold as character identities.
\end{proof}

\begin{remark}
	For general A-parameter $\psi$, Lemma \ref{lem: twist-by-sgn} also follows from a similar argument.
\end{remark}

\section{Arthur's multiplicity formula for quadratic unipotent automorphic representations of even special orthogonal groups}\label{sec: unipotent-Arthur-packet-of-SO(even)}

Let $V_0$ be a quadratic space of dimension $2n$ over a number field $F$ such that $G^{*} := \SO(V_0)$ is quasisplit. Consider any quadratic space $V$ such that ${\rm dim} V = {\rm dim} V_0$ and ${\rm disc} V = {\rm disc} V_0$. Let $G = \SO(V)$. We fix an isometry $V \otimes \bar{F} \rightarrow V_0 \otimes \bar{F}$, which induces $\delta \in Z^{1}(F, G^{*})$ and an inner twist $\varphi: G \rightarrow G^{*}$. In this way, we associate $V$ with a pure inner twist $(G, \varphi, \delta)$ of $G^{*}$. We say $\psi \in \Psi(G^{*})$ is quadratic unipotent if it can be written as 
\[
\psi = \bigboxplus_{i=1}^{r} \eta_{i} \boxtimes S_{m_i}
\]
where $\eta_{i}$ are quadratic idele class characters of $F$ and $m_i$ are odd. For $\psi \in \Psi(G^{*})$ quadratic unipotent, the local Arthur packet $\Pkt{\psi_v}(G_{v})$ is defined in \cite{Arthur:2013} if $G_v$ is quasisplit and in \cite{MoeglinRenard:2018} if $G_v$ is not quasisplit. The global pure inner twist $(G, \varphi, \delta)$ gives rise to local pure inner twist $(G_v, \varphi_v, \delta_v)$. We use Kaletha's normalization \cite[Subsection 2.2]{Kaletha:2011} for the transfer factors with respect to some fixed Whittaker datum. Then we have canonical maps 
\[
\Pkt{\q_v}^\Ar(G_v) \rightarrow {\rm Irr}(A_{\psi_v}), \quad \pi_v \mapsto \epsilon_{\pi_v}
\]
such that the pullback of $\epsilon_{\pi_{v}}$ to $A_{G^*_v}$ is equal to the image of $\delta_v$ under the Kottwitz map $H^{1}(F_{v}, G^{*}_v) \rightarrow {\rm Hom}(A_{G^*_v}, \C^{\times}) = \{\pm 1\}$.
Define
\[
\Pi_{\q}^\Ar(G) := \otimes'_{v} \Pkt{\q_v}^\Ar(G_v).
\]
By the global class field theory, we can associate each $\eta_{i}$ with a character of the global Weil group $W_{F}$. Then $\psi$ can be reinterpreted as a $\widehat{G}$-conjugacy class of homomorphisms $\psi_{G}: W_{F} \times SL_{2}(\mathbb{C}) \rightarrow \L{G}$. 
Let $\Gamma$ be the absolute Galois group of $F$ and $Z(\widehat{G})$ be the center of $\widehat{G}$. Define $S_{\psi} = {\rm Cent}_{\D{G}}(\psi_{G}), A_{\psi} = \pi_0(S_{\psi})$ and $\mathcal{S}_{\psi} = \pi_0(S_{\psi}/Z(\widehat{G})^{\Gamma})$. Then there is homomorphism
\[
A_{\psi} \rightarrow \prod_{v} A_{\psi_{v}}.
\]
For any $\pi \in \Pi_{\q}^\Ar(G)$, define $\epsilon_{\pi} = \otimes'_v \epsilon_{\pi_v}$. Since the product of $\delta_v$ under the Kottwitz maps over all the places is one, then $\epsilon_{\pi}$ factors through $\S{\q}$. 

\begin{remark}
For general global parameter $\psi$, Arthur introduced a substitute $\mathcal{L}_{\psi}$ for the global Langlands group and a substitute $\psi_{G}: \mathcal{L}_{\psi} \times SL_{2}(\mathbb{C}) \rightarrow {}^LG$ for the global $A$-parameter. Since we are dealing with quadratic unipotent parameters here, then $\mathcal{L}_{\psi} \cong W_{F}$ and $\psi_{G}$ is exactly what we have defined.
\end{remark}

\begin{theorem}
For elliptic quadratic unipotent A-parameter $\psi$ of $G^{*}$, the $\psi$-component of the discrete spectrum of $G$ decomposes as 
\[
L^{2}_{disc, \psi}(G(F) \backslash G(\mathbb{A}_{F})) = \bigoplus_{\substack{\pi \in \Pi_{\psi}^\Ar(G) \\ \epsilon_{\pi} = 1}} \pi.
\]
\end{theorem}

\begin{proof}
The $\psi$-component of the discrete part of the stable trace formula of $G$ is
\begin{align}
\label{eq: stable trace formula}
I^{G}_{{\rm disc}, \psi}(f) = \sum_{G' \in \mathcal{E}_{ell}(G)} \iota(G, G') S^{G'}_{{\rm disc}, \psi}(f^{G'}), \quad f \in \mathcal{H}(G)
\end{align}
which can be established as in \cite[Corollary 3.3.2]{Arthur:2013}. The sum is over the isomorphism classes of elliptic endoscopic data $(G', s, \xi')$ of $G$, which are abbreviated to the endoscopic groups $G'$ here. Note that we can identify $\mathcal{E}_{ell}(G) = \mathcal{E}_{ell}(G^{*})$ and the coefficients $\iota(G, G') = \iota(G^{*}, G')$. Let ${\rm Aut}_{G}(G')$ be the automorphism group of the endoscopic datum $G'$. By \cite[(4.4.4)]{Arthur:2013} (also see \cite[Lemma 3.2]{Arthur:1990}),
\[
\iota(G^*, G') = | \bar{Z}(\widehat{G'})^{\Gamma} |^{-1} | {\rm Out}_{G}(G') |^{-1},
\]
where 
\[
\bar{Z}(\widehat{G'})^{\Gamma} = Z(\widehat{G'})^{\Gamma} Z(\widehat{G})^{\Gamma} / Z(\widehat{G})^{\Gamma}, \quad \quad {\rm Out}_{G}(G') = {\rm Aut}_{G}(G') / \widehat{G'}Z(\widehat{G})^{\Gamma}.
\]

We can turn the right hand side of \eqref{eq: stable trace formula} into a sum over 
\begin{align}
\label{eq: endoscopic side}
\Big\{ (G', \psi') : G' \in \mathcal{E}_{ell}(G) \text{ and } \psi' \in \Psi(G', \psi_G) \Big\},
\end{align}
where $\Psi(G', \psi_{G})$ is the set $\widehat{G'}$-conjugacy classes of homomorphisms $\psi' : W_{F} \times SL_{2}(\mathbb{C}) \rightarrow {}^LG'$ such that $\xi' \circ \psi'$ is $\widehat{G}$-conjugate to $\psi_{G}$. As a result, we can define a map $\mathcal{T}$ from \eqref{eq: endoscopic side} to $\mathcal{S}_{\psi}$, where if $G'$ represents the endoscopic datum $(G', s, \xi')$ and $\xi' \circ \psi'$ is conjugate to $\psi_{G}$ by $g \in \widehat{G}$, then $gsg^{-1} \in {\rm Cent}_{\widehat{G}}(\psi_{G})$ and we send $(G', \psi')$ to the image of $gsg^{-1}$ in $\mathcal{S}_{\psi}$. Conversely, for any $x \in \mathcal{S}_{\psi}$, we can choose a representative $s \in S_{\psi}$ and associate it with an endoscopic datum $(G', s, \xi')$ such that $\widehat{G'} = {\rm Cent}_{\widehat{G}}(s)^{0}$, $\xi'|_{\widehat{G'}}$ is the natural inclusion and $\psi_{G} = \xi' \circ \psi'$ for some $\psi' \in \Psi(G', \psi_{G})$. Let $G'_x = G'$ and $\psi'_x = \psi'$ under this construction. We would like to describe the fibers of $\mathcal{T}$. If $(G', \psi')$ is in the fiber over $x$, then the endoscopic datum $G'$ and $G'_x$ are isomorphic. Hence, we can fix the endoscopic datum $G'$ to be $G'_x$. Then the fiber over $x$ can be obtained from $G'_x, \psi'_x$ by the action of ${\rm Aut}_{G}(G'_x)$, which gives rise to a bijection with
\[
{\rm Aut}_{G}(G'_x)/S_{\psi, x}\widehat{G'_x}Z(\widehat{G})^{\Gamma} \cong {\rm Out}_{G}(G'_x) /( S_{\psi, x} / S_{\psi, x} \cap \widehat{G'_x} Z(\widehat{G})^{\Gamma}),
\]
where $S_{\psi, x}$ is the preimage of ${\rm Cent}_{\mathcal{S}_{\psi}}(x)$ in $S_{\psi}$. Since the transfer $f^{G'_x}$ is invariant under ${\rm Out}_{G}(G'_x)$, then the contribution of $(G', \psi')$ in each fiber is the same. Hence,
\[
I^{G}_{{\rm disc}, \psi}(f) = \sum_{x \in \mathcal{S}_{\psi}} \iota(G, G'_x)  |{\rm Out}_{G}(G'_x)| |S_{\psi, x} / S_{\psi, x} \cap \widehat{G'_x} Z(\widehat{G})^{\Gamma}|^{-1}  S^{G'_x}_{disc, \psi'_x}(f^{G'_x}).
\]
By Arthur's stable multiplicity formula \cite[Theorem 4.1.2]{Arthur:2013}, we have 
\[
S^{G'_x}_{disc, \psi'_x}(f') = |\mathcal{S}_{\psi'_x}|^{-1} f'(\psi'_x), \quad f' \in \mathcal{H}(G'_x)
\]
where $f'(\psi'_x)$ is the stable distribution associated with the global Arthur packet $\Pi_{\psi'_x}^\Ar(G'_x)$. 

\begin{remark}
In fact, Arthur stated this only for $f' \in \widetilde{\mathcal{H}}(G'_x)$ the symmetric Hecke algebra. However, in our case elements in the local Arthur packets $\Pi^\Ar_{\psi'_{x,v}}(G'_{x,v})$ are all invariant under conjugation by full orthogonal groups (see Subsections~\ref{subsec:construction} and ~\ref{subsec: anti-tempered-A-packet}). 
Hence, the distributions supported on $\Pi^\Ar_{\psi'_{x,v}}(G'_{x, v})$ only depend on $\widetilde{\mathcal{H}}(G'_{x,v})$ and the local character relations still holds for $\mathcal{H}(G'_{x,v})$ in this case. Note $I^{G'_x}_{disc, \psi'_x}(f')$ is supported on $\Pi^\Ar_{\psi'_x}(G'_{x,v})$ by Arthur's multiplicity formula \cite[Theorem 1.5.2]{Arthur:2013}. Then one can deduce the stable multiplicity formula for $\mathcal{H}(G'_x)$ from the stable trace formula of $G'_x$.
\end{remark}

Note
\begin{align*}
\iota(G, G'_x)  |{\rm Out}_{G}(G'_x)| |S_{\psi, x} / S_{\psi, x} \cap \widehat{G'_x} Z(\widehat{G})^{\Gamma}|^{-1} = | \bar{Z}(\widehat{G'})^{\Gamma} |^{-1} |S_{\psi, x} / S_{\psi, x} \cap \widehat{G'_x} Z(\widehat{G})^{\Gamma}|^{-1}.
\end{align*}
When $x \neq 1$, we can get $|S_{\psi, x} / S_{\psi, x} \cap \widehat{G'_x} Z(\widehat{G})^{\Gamma}| = | \bar{Z}(\widehat{G'})^{\Gamma} | = 2$ and $|\mathcal{S}_{\psi'_x}|^{-1} |\mathcal{S}_{\psi}| = 4$. Therefore,
\[
I^{G}_{{\rm disc}, \psi}(f) = |\mathcal{S}_{\q}|^{-1} \sum_{x \in \mathcal{S}_{\psi}} f'(\q'_x).
\]
It follows from the local character relation \cite[Section 4]{MoeglinRenard:2018} that
\[
f'(\q'_x) = \sum_{\pi \in \Pi^\Ar_{\psi}(G)} \epsilon_{\pi}(x)f_{G}(\pi).
\]
Hence, 
\begin{align*}
I^{G}_{{\rm disc}, \psi}(f) & = |S_{\q}|^{-1} \sum_{x \in \mathcal{S}_{\psi}} \sum_{\pi \in \Pi^\Ar_{\psi}(G)} \epsilon_{\pi}(x)f_{G}(\pi) = |S_{\q}|^{-1}  \sum_{\pi \in \Pi^\Ar_{\psi}(G)} \sum_{x \in \mathcal{S}_{\psi}} \epsilon_{\pi}(x)f_{G}(\pi) \\
& = \sum_{\pi \in \Pi^\Ar_{\psi}(G) : \epsilon_{\pi} = 1} f_{G}(\pi).
\end{align*}

At last, we still need to show that $I^{G}_{{\rm disc}, \psi}(f)$ is equal to the trace of $f$ acting on $L^{2}_{disc, \psi}(G(F) \backslash G(\mathbb{A}_{F}))$. If not, then there exists a discrete automorphic representation $\pi_{M}$ of some proper Levi subgroup of $G$ contributing to $I^{G}_{{\rm disc}, \psi}(f)$. We can assume
\[
M = \prod_{i} GL_{n_i} \times G_{-}
\]
and $\pi_{M} = (\boxtimes_{i} \tau_i) \boxtimes \pi_{-}$. Note $G_{-}$ is also an even special orthogonal group. By the stable trace formula, we know the Satake parameters $c(\pi_{-})$ transfer to Satake parameters of automorphic representations of the quasisplit form $G^*_{-}$ of $G_{-}$. Note 
\[
M^* := \prod_{i} GL_{n_i} \times G^*_{-}
\]
is also a proper Levi subgroup of $G^*$. Then the Satake parameters of $\pi_{M}$ transfer to Satake parameters of automorphic representations of $M^*$, hence also to that of $G^*$, which must be equal to $c(\psi_1)$ for some non-elliptic $\psi_1 \in \Psi(G^*)$. By strong multiplicity one (cf. \cite[Theorem 1.3.2]{Arthur:2013}), $c(\psi_1) \neq c(\psi)$. So we get a contradiction. This finishes the proof.

\end{proof}

\section{$\mathfrak{n}$-homology of unipotent A-packet}\label{sec: n-homology-of-unipotent-A-packet}
	The main purpose of this appendix section is to prove Lemma \ref{lem: n-homology-of-A-packet}, which is stated as follows. Let $Q=LU$ be the standard parabolic subgroup of $\Sp_{2m}(\R)$ with Levi subgroup $L\cong\GL_1(\R)\times\Sp_{2(m-1)}(\R)$. Denote the split component of the center of $L$ by $Z$, its complex Lie algebra by $\la z$, and the complex Lie algebra of $U$ by $\la u$. For a Harish-Chandra module $V$ of $\Sp_{2m}(\R)$, $H_q(\la u,V)$ is a Harish-Chandra module of $L$. For $x\in\C$, define $\Der[q]{x}(V)$ to be the generalized $|\cdot|^x$-isotypic component of $H_q(\la u,V)\otimes|\det_{\la u}|^{-\frac 1 2}$ under $Z\cong\R_{>0}$, where $\det_{\la u}$ is the determinant of the adjoint action on $\la u$. Thus $\Der[q]x$ is a functor between the categories of Harish-Chandra modules of $\Sp_{2m}(\R)$ and $\Sp_{2(m-1)}(\R)$.
	It induces a functor between categories of Casselman-Wallach representations, and we also denote this functor by $\Der [q] x$.

\begin{lemma}\label{lem: n-homology-of-A-packet}
	Let $\psi$ be an A-parameter of $\Sp_{2m}(\R)$ with associated representation
\begin{equation}\label{lem: psi-in-D}
	\rho_\psi = \bigoplus_{j=1}^r \sgn^{\epsilon_j} \boxtimes S_{m_j},
	\end{equation}
	with $r \geqslant 2$, $\epsilon_j \in \{0, 1\}$, and $m_1 > m_2 \geqslant \cdots \geqslant m_r \geqslant 1$ odd.
	If $\sigma\in\Pi_\psi^\Ar(\Sp_{2m}(\R))$, then each irreducible constituent of $\Der[0]{-\frac{m_1-1}{2}}(\sigma)$ belongs to $\Pi_{\psi_-}^\Ar(\Sp_{2(m-1)}(\R))$, where $\psi_-$ has associated representation
\[\rho_{\psi_-} = \sgn^{\epsilon_1} \boxtimes S_{m_1 -2} \oplus \bigoplus_{j =2}^r \sgn^{\epsilon_j} \boxtimes S_{m_j}.\]
\end{lemma}

	We establish the commutative diagram \eqref{diagram: Tran-and-D} for twisted endoscopic transfer and normalized $\la n$-homology.
	We formulate this result after the necessary preparations in Subsections \ref{subsec: twisted-Osborne} and \ref{subsec: endoscopic-of-Levi}, and prove it in Subsection \ref{subsec: verify-compatibility}.
	Combining a corollary \eqref{diagram: exponent} of \eqref{diagram: Tran-and-D} with a vanishing result of $\Der[q] x$ given in Subsection \ref{subsec: bound-exponent}, we are able to prove Lemma \ref{lem: n-homology-of-A-packet} in Subsection \ref{subsec: prove-n-homology}.

\subsection{On twisted Osborne conjecture}\label{subsec: twisted-Osborne}
	Let $G$ be a quasi-split connected reductive group over $\R$, and let $\tau$ be a finite-order automorphism preserving an $\R$-splitting of $G$. Consider a $\tau$-stable real parabolic subgroup $P=MN$ of $G$.
	Denote the complex Lie algebra of $N$ by ${\la n}$.
	For a Harish-Chandra module $V$ of $G$, its $\la n$-homology group $H_q(\la n, V)$ is a Harish-Chandra module of $M$.
	Suppose $V$ is irreducible, $\tau$-stable, and that the action of $G$ is extended to $G^+ = G \rtimes \lb \tau \rb$.
	Then we denote the twisted character of $V$ by $\Char[\tau]{V} \in \TC G \tau$.
	The $\la n$-homology $H_q(\la n, V)$ is also $\tau$-stable, and has a twisted character $\Char[\tau]{H_q(\la n,V)}$.

\begin{remark}
    Twisted characters are linear independent:
    suppose $\pi_1, \cdots, \pi_m$ are representations of $G^+$ such that $\pi_1|_G, \cdots, \pi_m|_G$ are non-isomorphic irreducible representations of $G$,
    then for any $c_1, \cdots, c_m \in \C$ such that $\sum_i c_i \Char{\pi_i}$ vanished on $G\tau$, we must have $c_1 = \cdots = c_m = 0$.
    For $p$-adic groups, it is proved by Lemaire \cite[Appendix A.5--A.6]{Lemaire:2017}.
    For real groups, it can be deduced from \cite[Lemma 8.1.4]{Wallach:1988} and the following trick.
    Let $\zeta\in \C^\times$ be a primitive $d$-th root of unity, and $\chi: G^+ \to \C^\times$ sending $\tau$ to $\zeta$ and trivial on $G$. Then $\pi_i\otimes \chi^j$, $i = 1, \cdots, m$, $j = 0, \cdots, d-1$ are distinct representations of $G^+$.
    Since $\Char{\pi_i \otimes \chi^j}|_{G \tau^r} = \zeta^{rj} \Char{\pi_i} |_{G\tau^r}$ for any $r = 0, \cdots, d-1$,
    the sum $\frac 1 d\sum_{j=0}^{d-1} \zeta^{-j}\Char{\pi_i \otimes \chi^j}$
    equals to $\Theta{\pi_i}$ on $G\tau$ and vanishes outside $G\tau$.
    Thus, from $\sum_i c_i \Char{\pi_i}|_{G\tau} = 0$ we know $\sum_i \sum_j c_i \zeta^{-j} \Char{\pi_i \otimes \chi^j} = 0$ on $G^+$.
    Now use the ordinary linear independence of characters for disconnected real reductive groups \cite[Lemma 8.1.4]{Wallach:1988} we deduce $c_i = 0$. 
\end{remark}
    
    According to the above observation, for two distinct $\tau$-stable irreducible represenation $V_1$, $V_2$ of $G$, we have $\Char[\tau]{V_1} \not = \Char[\tau]{V_2}$.
    Then the alternating sum $\Der[\la n]{} : = \sum_q (-1)^q H_q({\la n}, -) \otimes | \det_{\la n}|^{-\frac 1 2}$ induces a well-defined homomorphism $\TC{G}{\tau} \to \TC{M}{\tau}$, where $\det_{\la n}$ is a character of $M$ defined by taking the determinant of $\Int(m)$ on ${\la n}$ for $m \in M$.

\begin{theorem}[{\cite[Theorem 1.1]{Huang:twisted-Osborne}}]
	Let $M^- \subset M$ be the set of elements $m \in M$ such that $m$ is $\tau$-regular in $G$, and all eigenvalues of $\Int(m)\circ \tau$ on ${\la n}$ have modulus $< 1$.
	Then for each $\Theta \in \TC{G}{\tau}$, the following identity holds on $M^-$:
\begin{equation}\label{eq: twisted-Osborne}
	\Wdsc[\tau]{G}\Theta =  \Wdsc[\tau]{M} \Der[\la n]{}(\Theta),
	\end{equation}
	where $\Wdsc[\tau]{G}(g)$ is the Weyl denominator for $g \tau \in G\tau$ defined as in \eqref{eq: Weyl-denominator}.
\end{theorem}
\begin{proof}
    It suffices to verify \eqref{eq: twisted-Osborne} for $\Theta = \Char[\tau]{V}$, where $V$ is any $\tau$-stable irreducible Harish-Chandra module of $G$ with an extension to $G^+$.
    In this case, $\Der[\la n]{}(\Theta)$ takes the form \[|\det_{\la n}|^{-\frac 1 2} \sum_q (-1)^q \Char[\tau]{H_q(\la n, V)}.\] 
    Using the identity $\Wdsc [\tau] G(m) = |\det_{\la n}(m)|^{-\frac 1 2} \cdot |\det_{\la n}(1 - m\tau)|\Wdsc [\tau] M(m)$
    for $m \in M$,
    it is easy to see that \eqref{eq: twisted-Osborne} for $\Theta = \Char[\tau]{V}$ is equivalent to the equation (1.1) in \cite[Theorem 1.1]{Huang:twisted-Osborne}.
\end{proof}
	We call \eqref{eq: twisted-Osborne} the twisted Osborne conjecture, since it reduces to the ordinary Osborne conjecture proved in \cite[Theorem 3.6]{Hecht-Schmid:1983} when $\tau$ is trivial.

\subsection{Spectral transfer and homology}\label{subsec: endoscopic-of-Levi}
	Let $\ed=(H,s,\xi)$ be an endoscopic datum of $(G,\tau)$, and assume that $P=MN$ is standard. Identify $\L H$ with its image under $\xi$, and choose a torus $S\subset(\D T_G^{\D\tau})^\circ$ with $\L M=\Cent(\L G,S)$. Following \cite[Appendix C]{Xu:preprint3}, put $W_{G^\tau}=W(\D G,\D T_G)^{\D\tau}$, $W_{M^\tau}=W(\D M,\D T_G)^{\D\tau}$, $W_H=W(\D H,\D T_H)$ viewed as a subgroup of $W_{G^\tau}$, and
\[
W_{G^\tau}(H,M)=
\{w\in W_{G^\tau}\mid \Cent(\L H,w(S))\longrightarrow W_\R
\text{ is surjective}\}.
\]
	Each $w\in W_H\backslash W_{G^\tau}(H,M)/W_{M^\tau}$ determines a standard $\R$-parabolic subgroup $Q_w=L_wU_w$ of $H$ and an endoscopic datum $\ed_w = (L_w, s, \xi_{L_w})$ of $(M,\tau)$.
	We can similarly define $\Der[\la u_w]{} = \sum_q (-1)^q H_q(\la u_w, - ) \otimes | \det_{\la u_w} |^{-\frac 1 2}$ with respect to $Q_w = L_w U_w$.
	According to the ordinary Osborne conjecture, it induces a map $\SC H \to \SC {L_w}$.
	Now we obtain the following diagram:
\begin{equation}\label{diagram: Tran-and-D}
	\begin{tikzcd}
	\SC{H} 
		\arrow[rr, "\Tran_H^\tau"] 
		\arrow[d, "\oplus_w {\Der[\la u_w]{}}"'] & 
	&	
	\TC{G}{\tau} 
		\arrow[d, "{\Der[\la n]{}}"] \\
	\bigoplus_w \SC{L_w} 
		\arrow[rr, "\oplus_w \Tran_{L_w}^\tau"]      & 
	&
	\TC{M}{\tau}
	\end{tikzcd},
	\end{equation}
	where the direct sum is taken over $w \in W_H \backslash W_{G^\tau}(H, M)/ W_{M^\tau}$.

  Recall that in the definition of endoscopic transfer, there is a matter of normalizing transfer factors.
	Since $G$ is quasi-split, we use the Whittaker normalization as in
	\cite[(5.5.2)]{KottwitzShelstad:2012}, with a fixed $\tau$-stable
	Whittaker datum $\wtk_G=(B_G,\lambda)$ of $G$; here $\lambda:N_G(F)\to\C^\times$
	is a generic character and $N_G$ is the unipotent radical of $B_G$.
	Restricting $\wtk_G$ to $M$ gives the Whittaker datum
	$\wtk_M=(B_M,\lambda_M)$, where $B_M=M\cap B_G$ has unipotent radical
	$N_M=M\cap N_G$ and $\lambda_M$ is the restriction of $\lambda$ to $N_M(F)$.
	We write $\Delta[\ed,\wtk_G]$ and $\Delta[\ed_w,\wtk_M]$ for the transfer
	factors normalized by $\wtk_G$ and $\wtk_M$.
  We will verify in the next subsection that Diagram \ref{diagram: Tran-and-D} commutes, which essentially uses the following property of transfer factors.
\begin{proposition} 
	If $\gamma \in \Cl_\sr(L_w)$ is a norm of
	$\delta \in M\cap G_{\tau,\sr}(\R)$, then
\begin{equation}\label{eq: transfer-factor}
	\frac{\Wdsc H(\gamma)}{\Wdsc [\tau] G(\delta)}
	\Delta[\ed, \wtk_G](\gamma, \delta)=
	\frac{\Wdsc {L_w}(\gamma)}{\Wdsc[\tau]M(\delta)}
	\Delta[\ed_w, \wtk_M](\gamma, \delta).
\end{equation}
\end{proposition}
\begin{proof}
	This is the parabolic descent formula of
	\cite[Chapter I, Section I.3.3]{MW1:2016} and
	\cite[Appendix A]{Mezo13}.
	The convention in \cite{MW1:2016} differs from ours. We use the Whittaker-normalized factor
	$\Delta=\epsilon_L\TFO^{-1}\TFT\TFH^{-1}\TFF$ of
	\cite[(5.5.2)]{KottwitzShelstad:2012}.
	The transfer factors in \cite[Chapter I, Section I.2.1]{MW1:2016} do not involve the term $\TFF$.
	Since $\TFF(\gamma,\delta)=\Wdsc[\tau]G(\delta)/\Wdsc H(\gamma)$, the two ratios in \eqref{eq: transfer-factor} remove the $\TFF$-terms on the two sides; the common factor $\epsilon_L$ is unchanged under this descent.
\end{proof}

\subsection{Verification of the compatibility}\label{subsec: verify-compatibility}
	In this subsection we prove the commutativity of diagram \eqref{diagram: Tran-and-D}: 
 \begin{proposition} \label{eq: Tran-and-D}
 For any $\Theta \in \SC H$,
\[
	\left( \Der[\la n]{} \circ \Tran_H^\tau \right) \Theta = 
	\sum_{w\in W_H \backslash W_{G^\tau}(H, M) / W_{M^\tau}}\left( 
		\Tran_{L_w}^\tau \circ \Der[\la u_w]{} \right) \Theta.\]
 \end{proposition}

	Recall the formula \eqref{eq: spectral-transfer-formula} for $\Tran_H^\tau \Theta$ at $\delta \in \Cl_\sr(M, \tau, \R)$.
	We can write it as
\begin{equation}\label{eq: twisted-transfer}
	\left( \Tran_H^\tau \Theta \right) (\delta)=
	\sum_{w\in W_H \backslash W_{G^\tau}(H, M) / W_{M^\tau}}
	\sum_{\Cl_\sr(L_w) \ni \gamma_w \to \delta} 
		\frac{\Wdsc H(\gamma_w)^2}{\Wdsc [\tau] G (\delta)^2}
		\Delta[\ed, \wtk_G](\gamma_w, \delta)
		\Theta(\gamma_w)
	\end{equation}
	due to the following result:
\begin{proposition}[{\cite[Lemma C.8]{Xu:preprint3}}]
	If $\delta \in M(\R)$ is strongly $\tau$-regular in $G$, then there is a bijection
\[\bigsqcup_{w\in W_H \backslash W_{G^\tau}(H, M) / W_{M^\tau} }
	\{ \gamma_w \in \Cl_\sr(L_w) \mid \gamma_w \to \delta\}
	\stackrel \sim \to
	\{ \gamma_H \in \Cl_\sr(H) \mid \gamma \to \delta \}.\]
\end{proposition}

	We first verify \eqref{eq: Tran-and-D} on the contracting locus.
\begin{lemma}\label{eq: compatibility-on-contract-locus}
	If $\delta \in M^-$ is strongly $\tau$-regular in $G$, and every $\gamma_w \to \delta$ belongs to $L_w^-$, then the equality in Proposition \ref{eq: Tran-and-D} holds at $\delta$.
\end{lemma}
\begin{proof}
	Since we have assumed $\delta \in M^-$ and $\gamma_w \in L_w^-$, the twisted Osborne conjecture \eqref{eq: twisted-Osborne} and spectral transfer formula \eqref{eq: spectral-transfer-formula} imply
\[\begin{aligned}
	\left( \Der[\la n]{} \circ \Tran_H^\tau \right) \Theta (\delta)	
  = & \sum_w \sum_{\gamma_w \to \delta} \frac{\Wdsc[\tau]{G}(\delta}{\Wdsc[\tau]{M}(\delta)} \cdot 
 \frac{\Wdsc H(\gamma_w)^2}{\Wdsc[\tau]G(\delta)^2}
 \Delta[\ed, \wtk_G](\gamma_w,\delta) \Theta(\gamma_w)\\
	\stackrel{\eqref{eq: transfer-factor}}=	&
	\sum_{w}
	\sum_{\gamma_w \to \delta} 
		\frac{\Wdsc {L_w} (\gamma_w)^2}{\Wdsc [\tau] M (\delta)^2}
		\Delta[\ed_w, \wtk_M](\gamma_w, \delta) \frac{\Wdsc{H}(\gamma_w)}{\Wdsc{L_w}(\gamma_w)} \Theta(\gamma_w)  \\
	\stackrel{\eqref{eq: spectral-transfer-formula}} =	&
	\sum_{w} \left(\Tran_{L_w}^\tau \circ \Der[\la u_w]{}\right)  \Theta(\delta).	
	\end{aligned}\qedhere\]
\end{proof}

	To extend the identity to every $\delta\in M(\R)\cap G_{\tau, \sr}$, we use central contraction.
	We have fixed a Borel pair $(B_G, T_G)$ of $G$, which determines a set of simple roots $\SR(G, T_G) \subset X^*(T_G)$ of $G$.
	Recall that $P \supseteq B_G$, $M \supseteq T_G$ are standard, and $B_M = M \cap B_G$ is a Borel subgroup of $M$ that determines a set of simple roots $\SR(M, T_G)$.
	Denote the center of $M$ by $Z_M$, and $\forall 0< \epsilon<1$, define an open subset (of $\R$-points of $Z_M$) by
\begin{equation}\label{eq: contract-center}
	Z_M^-(\epsilon) : = \{ z\in Z_M(\R)^\circ \mid |\alpha(z)| < \epsilon, \forall \alpha \in \SR(G, T_G) \backslash \SR(M, T_G)\}.
	\end{equation}
	It is non-empty unless $P = G$ and $G$ has compact center;
	in this case there is nothing to prove.
	Recall the endoscopic datum $\ed_w = (L_w, s, \xi_{L_w})$ of Subsection \ref{subsec: endoscopic-of-Levi}.
  Similar notations will also be used for $L_w$.

\begin{lemma}\label{lem: adhom-contract-center}
	The admissible homomorphism $T_G \twoheadrightarrow T_H$ induced by $\xi_{L_w}$ gives rise to an $\R$-homomorphism $Z_M \to Z_{L_w}$, and sends $Z_M^-(\epsilon)$ to $Z_{L_w}^-(\epsilon)$.
\end{lemma}
\begin{proof}
	By \cite[Chapter I, Section I.1.6 and Section I.1.7(1)]{MW1:2016} applied to the endoscopic datum $\ed_w$ of $(M,\tau)$, this homomorphism $T_G \twoheadrightarrow T_H$ restricts to an $\R$-homomorphism $Z_M \to Z_{L_w}$ sending identity components to identity components. 
  Moreover, recall the following construction of $\xi_{L_w}$ in \cite[Appendix C]{Xu:preprint3}.
	Choose a representative $g\in N(\D G,\D T_G)$ of $w$ (up to a left translation of $W_H \subset W_{G^\tau})$ with $g\D B_Gg^{-1}\cap\xi(\D H)=\xi(\D B_H)$; then $\xi_{L_w}$ is identified with the restriction of $\Int(g)^{-1} \circ \xi$.
  For the following root calculation, identify $\D H$ with $\Int(g)^{-1}\xi(\D H)$ and $\D L_w$ with $\xi_{L_w}(\D L_w)$; then $\D B_H=\D B_G\cap\D H$ and $\D L_w=\D H\cap\D M$.
	In particular, suppose $\alpha^\vee$, $\alpha^\vee_H$ are roots of $\D G$, $\D H$ respectively, with the property that $\alpha^\vee \circ (\xi_{L_w}|_{\D T_H}) =:(\alpha^\vee)_\res=\alpha^\vee_H$, and let $\alpha$, $\alpha_H$ be the roots of $G$, $H$ dual to them;
  then $\alpha$ is positive if $\alpha_H$ is positive, and $\alpha$ is a root of $M$ if $\alpha_H$ is a root of $L_w$.
  According to \cite[(1.3.9)]{KottwitzShelstad:1999}, the pull back of $\alpha_H$ along $T_G \twoheadrightarrow T_H$ equals to $N\alpha$ or $2N\alpha$, where $N\alpha$ denotes the sum of the roots in the $\tau$-orbit of $\alpha$. 
  Hence for each $\alpha_H\in\SR(H,T_H)\backslash\SR(L_w,T_H)$, the image of $\alpha_H$ under $X^*(T_H)\to X^*(T_G)$ is a positive integer combination of $\SR(G,T_G)$ involving at least one element outside $\SR(M, T_G)$.
  Thus, if $z_w \in Z_{L_w}(\R)^\circ$ is the image of $z\in Z_M^-(\epsilon)$, then for any $\alpha_H \in \SR(H, T_H) \backslash \SR(L_w, T_H)$ we have $|\alpha_H(z_w)| \leqslant |\alpha(z)|< \epsilon$ for a positive root $\alpha$ of $G$ that is not a root of $M$ and satisfies $(\alpha^\vee)_\res = \alpha^\vee_H$.
  Now the conclusion follows.
\end{proof}

\begin{proof}[Proof of Proposition \ref{eq: Tran-and-D}]
  Suppose $\delta \in M(\R)$ is strongly $\tau$-regular in $G$.
	According to \cite[Corollary 2.6]{Huang:twisted-Osborne}, there exists a $\epsilon_{\delta} >0$ such that $\delta Z_M^-(\epsilon_{\delta}) \subset M^-$.
	For $z\in Z_M$, denote its image in $Z_{L_w}$ by $z_w$.
	One checks from the definition of the admissible homomorphism that if $\Cl_\sr(L_w) \ni \gamma_w \to \delta$, then $z_w \gamma_w \to z \delta$.
	There are finitely many classes $\gamma_w\to\delta$. By \cite[Corollary 2.6]{Huang:twisted-Osborne} and Lemma \ref{lem: adhom-contract-center}, we can shrink $\epsilon_\delta$ so that $\gamma_w Z_{L_w}^-(\epsilon_\delta)\subset L_w^-$ for all of them.
	Then we know
\[\left( \Der[\la n]{} \circ \Tran_H^\tau \right) \Theta -
	\sum_{w\in W_H \backslash W_{G^\tau}(H, M) / W_{M^\tau}}\left( 
		\Tran_{L_w}^\tau \circ \Der[\la u_w]{} \right) \Theta \in \TC M \tau\]
	vanishes on $\delta Z_M^-(\epsilon_\delta)$ by Lemma \ref{eq: compatibility-on-contract-locus}.
	The local independence of characters on $Z_M(\R)^\circ$ then gives its vanishing at $\delta$.
	Consequently, we obtain the equation \eqref{eq: Tran-and-D} and conclude that the diagram \eqref{diagram: Tran-and-D} commutes.
\end{proof}

\subsection{The case of symplectic group}\label{subsec: compatibility-for-Sp}\label{subsec: bound-exponent}
	For the remainder of this section, let $P=MN$ be the standard parabolic subgroup of $\GL_{2m+1}(\R)$ with $M=\GL_1(\R)\times\GL_{2m-1}(\R)\times\GL_1(\R)$ and 
  $Q=LU$ be the standard parabolic subgroup of $\Sp_{2m}(\R)$ with $L = \GL_1(\R) \times \Sp_{2(m-1)}(\R)$.
	In this case, the double-coset index $W_H \backslash W_{G^\tau}(H, M) / W_{M^\tau}$ in Diagram \eqref{diagram: Tran-and-D} is a singleton; see \cite[Section 1.1]{KottwitzShelstad:1999} and \cite[Proposition A.4]{Xu:Apacket}.
  
	Let $x \in \C$.
	Taking the generalized $|\cdot|^x$-isotypic component under $Z=\R_{>0}\subset L$ gives $\SC L\to\SC{\Sp_{2(m-1)}(\R)}$. 
  Denote its composition with $\Der[\la u]{}$ by $\Der{x}:\SC{\Sp_{2m}(\R)}\to\SC{\Sp_{2(m-1)}(\R)}$.
	Taking the generalized $|\cdot|^x\boxtimes1\boxtimes|\cdot|^{-x}$-isotypic component under the split component $A=(\R_{>0})^3$ of the center of $M$ gives $\TC M\tau\to\TC{\GL_{2m-1}(\R)}\tau$.
	Denote its composition with $\Der[\la n]{}$ by $\Der{\tau; x}: \TC{\GL_{2m+1}(\R)}\tau \to \TC{\GL_{2m-1}(\R)}\tau$.
	Taking these components in the commutative diagram \eqref{diagram: Tran-and-D} and using the definition of $\Tran^\tau$ gives
\begin{equation}\label{diagram: exponent}
	{
	\begin{tikzcd}
	\SC{\Sp_{2m}(\R)} \arrow[d, "{\Der{x}}"'] \arrow[r, "\Tran_\Sp^\tau"] &
	\TC{\GL_{2m+1}(\R)}{\tau} \arrow[d, "{\Der{\tau;x}}"] \\
	\SC{\Sp_{2(m-1)}(\R)} \arrow[r, "\Tran_\Sp^\tau"]                    & 
	\TC{\GL_{2m-1}(\R)}{\tau}                            
	\end{tikzcd}.}
	\end{equation}

	Recall the functor $\Der[q]x$ between Harish-Chandra modules of $\Sp_{2m}(\R)$ and $\Sp_{2(m-1)}(\R)$.
	One checks from the definition that $\Der x$ can also be induced by the alternating sum $\sum_q (-1)^q \Der[q]{x}$.
	Similarly, let $\Der[q]{\tau;x}$ be the generalized $|\cdot|^x\boxtimes1\boxtimes|\cdot|^{-x}$-isotypic component of $H_q(\la n,-)\otimes|\det_{\la n}|^{-\frac 1 2}$; then $\Der{\tau;x}$ is induced by $\sum_q(-1)^q\Der[q]{\tau;x}$.

We also introduce the notion of exponents for a Harish-Chandra module $V$ of $\GL_{2m+1}(\R)$ or $\Sp_{2m}(\R)$.
	Write $\la a$ for the complex Lie algebra of $A$, so that $\la a\cong\C^3$.
	For a Harish-Chandra module $V$ of $\GL_{2m+1}(\R)$, $\nu\in\la a^*$ is an exponent of $V$ with respect to $P$ if the generalized $|\cdot|^{\nu}$-isotypic component of $H_q(\la n,V)\otimes |\det_{\la n}|^{-\frac 1 2}$ under $A\cong\R_{>0}^3$ is nonzero for some $q\geqslant0$.
	There is an order $<$ on $\la a^* \cong \C^3$ such that $(\nu_1, \nu_2, \nu_3) < (\mu_1, \mu_2, \mu_3)$ iff $\mu_1 - \nu_1, \nu_3 - \mu_3 \in \Natnum$, and $\nu_1 + \nu_2 + \nu_3 = \mu_1 + \mu_2 + \mu_3$; this order coincides with the one defined by \cite[(2.31)]{Hecht-Schmid:1983}.
	Exponents $x\in\C\cong\la z^*$ for Harish-Chandra modules of $\Sp_{2m}(\R)$ are defined similarly using $Q$.
	An equivalent definition for $x\in \C $ to be an exponent of $V$ is that $\Der[q]{x}(V) \neq 0$ for some $q \geqslant 0$.

    Suppose $\pi$ is a Casselman-Wallach representation.
    By an exponent of $\pi$ we mean an exponent of its Harish-Chandra module $V$, and by $H_q(\la n, \pi)$ we mean the $q$-th $\la n$-homology of $V$.

	Let $\psi$ be an A-parameter of $\Sp_{2m}(\R)$ as in Lemma \ref{lem: n-homology-of-A-packet}.
	Let $\pi_\rho$ be the $\tau$-stable irreducible representation of $\GL_{2m+1}(\R)$ determined by $\rho_\psi$ via local Langlands correspondence, as in Subsection \ref{subsec: A-packet-of-GL}, where we sometimes drop the subscript $\psi$ and write $\rho$ for $\rho_\psi$.

\begin{lemma}\label{thm: bound-exponent}\label{lem: exponent-of-pi-psi}
	The representation $\pi_\rho$ has a unique minimal exponent $\nu_0 = (-\frac{m_1 -1} 2, 0, \frac{m_1 -1} 2 ) \in \C^3 \cong \la a^*$.
	For any $\sigma\in\Pi_\psi^\Ar(\Sp_{2m}(\R))$, each exponent has real part $\geqslant-\frac{m_1-1}{2}$.
\end{lemma}
\begin{proof}
	Denote the infinitesimal character of $\pi_\rho$ by $\lambda$, represented by an arrangement of
\[\left \{ -\frac{m_1 -1} 2 , \cdots , \frac{m_1 -1} 2 \right\} \sqcup \cdots \sqcup
	\left\{ -\frac{m_r -1}2, \cdots, \frac{m_r -1}2 \right\}.\]
	By \cite[Corollary 3.32]{Hecht-Schmid:1983}, its exponents have the form $w\lambda|_{\la a}=(a,-a-b,b)$, with $a,b$ in this multiset. Hence every exponent is bounded below by $\nu_0$.

	Let $\psi_-:W_\R\times\SL_2(\C)\to\SO_{2m-1}(\C)$ be the A-parameter of $\Sp_{2(m-1)}(\R)$ as in Lemma \ref{lem: n-homology-of-A-packet}.
	By the local Langlands correspondence for $\GL_{2m+1}(\R)$, $\pi_\rho$ is the unique irreducible subrepresentation of the principal series
\[\Ind_{B_{2m+1}}^{\GL_{2m+1}(\R)} \left( \bigboxtimes_{i=1}^r \bigboxtimes_{j=-\frac{m_i -1 }2}^{\frac{m_i -1 }2} \sgn^{\epsilon_i} | \cdot |^j \right),\]
where $B_{2m+1}$ is the standard Borel subgroup of $\GL_{2m+1}(\R)$ and the product is ordered so that the exponents $j$ increase from left to right. Induction in stages realizes $\pi_\rho$ as the unique irreducible subrepresentation of
\begin{equation}\label{eq: induced-representation}
	I : = \Ind_P^{\GL_{2m+1}(\R)}(\pi_M), \quad
	\pi_M=\sgn^{\epsilon_1} | \cdot |^{-\frac{m_1 -1 }2} \boxtimes \pi_{\rho_-} \boxtimes \sgn^{\epsilon_1} | \cdot |^{\frac{m_1 -1 }2}.
	\end{equation} Here $\rho_-$ is shorthand for $\rho_{\psi_-}$.
	Frobenius reciprocity gives a nonzero map from $H_0(\la n,\pi_\rho)\otimes|\det_{\la n}|^{-\frac 1 2}$ to the inducing representation in \eqref{eq: induced-representation}. Thus $\nu_0$ occurs as an exponent.

	The infinitesimal character of each $\sigma\in\Pi_\psi(\Sp_{2m}(\R))$ is represented by
\[
\left(\frac{m_1-1}{2},\ldots,1,\ldots,
\frac{m_r-1}{2},\ldots,1,
\underbrace{0,\ldots,0}_{\frac{r-1}2}\right).
\]
	By \cite[Corollary 3.32]{Hecht-Schmid:1983}, exponents are Weyl conjugates restricted to $\la z$; signed permutations therefore give real part at least $-\frac{m_1-1}{2}$.
\end{proof}

\subsection{Proof of Lemma \ref{lem: n-homology-of-A-packet}}\label{subsec: prove-n-homology}
	The representation $\pi_\rho$ of $\GL_{2m+1}(\R)$ is stable under $\tau$ and thus extends to a representation of $\GL_{2m+1}(\R) \rtimes \lb \tau \rb$.
	The extension is not unique, and we fix the one denoted by $\pi^{+}_{\rho, \wtk_{2m+1}}$ at the end of Subsection \ref{subsec: A-packet-of-GL}.
	Its twisted character is denoted by $\eta_\rho^\tau\in\TC{\GL_{2m+1}(\R)}\tau$, and $\eta_\rho^{\Sp_{2m}}\in\SC{\Sp_{2m}(\R)}$ is determined by $\Tran_{\Sp_{2m}}^\tau(\eta_\rho^{\Sp_{2m}})=\eta_\rho^\tau$. Since $\psi$ is unipotent and has good parity, the endoscopic character identity \cite[(2.2.6)]{Arthur:2013} identifies $\eta_\rho^{\Sp_{2m}}$ with the sum of characters of $\sigma\in\Pi_\psi(\Sp_{2m}(\R))$.

\begin{proof}[Proof of Lemma \ref{lem: n-homology-of-A-packet}]
\begin{subequations}
	Lemma \ref{thm: bound-exponent} and \cite[Proposition 2.32]{Hecht-Schmid:1983} give $\Der[q]{-\frac{m_1-1}{2}}(\sigma)=0$ for $q>0$ and $\sigma\in\Pi_\psi(\Sp_{2m}(\R))$. Thus $\Der{-\frac{m_1-1}{2}}(\eta_\rho^{\Sp_{2m}})$ is a positive linear combination of characters of $\Der[0]{-\frac{m_1-1}{2}}(\sigma)$.
	Due to the commutative diagram \eqref{diagram: exponent},
$\Tran_{\Sp_{2(m-1)}}^\tau \left(\Der{-\frac{m_1   -1 }2 }(\eta_{\rho}^{\Sp_{2m}})\right)= 
	\Der{\tau; - \frac{m_1   - 1} 2}\left(  \Tran_{\Sp_{2m}}^\tau(\eta_{\rho}^{\Sp_{2m}}) \right)=
	\Der{\tau; - \frac{m_1   - 1} 2}\eta_{\rho}^\tau$.
	Thus, it suffices to show
$\Der{\tau; - \frac{m_1   - 1} 2}\eta_{\rho}^\tau = \eta_{\rho_-}^\tau$.
	Since $\Der{\tau; -\frac{m_1 -1}2}$ is induced by the alternating sum $\sum_q (-1)^q \Der[q]{\tau; -\frac{m_1 -1}2}$, the above equality can be deduced from the following equalities about representations of $\GL_{2m-1}(\R)$:
\begin{align}
	\label{eq: vanish-of-high-homology-of-pi}
	\forall q>0,\	&\Der[q]{\tau; -\frac{m_1 -1}2} (\pi_\rho) =0;	\\
	\label{eq: nu-of-0-homology-of-pi}
	&\Der[0]{\tau; -\frac{m_1 -1}2} (\pi_\rho) = \pi_{\rho_-}.
	\end{align}
	Lemma \ref{thm: bound-exponent} and \cite[Proposition 2.32]{Hecht-Schmid:1983} give \eqref{eq: vanish-of-high-homology-of-pi}. It remains to verify \eqref{eq: nu-of-0-homology-of-pi}.

	Take $I$ as in \eqref{eq: induced-representation}, with inducing representation $\pi_M$. 
    As in the proof of Lemma \ref{thm: bound-exponent}, using \cite[Corollary 3.32]{Hecht-Schmid:1983}, we know from the information of infinitesimal character that  every constituent of $I$ has exponents bounded below by $\nu_0$, so its higher $\nu_0$-components vanish. Hence
	$\Der{\tau; -\frac{m_1 -1}2}(I) =
	\Der[0]{\tau; -\frac{m_1 -1}2}(I)$
	in the Grothendieck group and
  $\Der[0]{\tau; -\frac{m_1 -1}2}(\pi_\rho)$ is a subrepresentation of it.

	The ordinary Osborne conjecture \cite[Theorem 3.6]{Hecht-Schmid:1983} gives
	$\Wdsc M\Der[\la n]{} (\Char{I}) = \Wdsc{\GL_{2m+1}(\R)} \Char{I}$.
	Taking the $\nu_0$-component and using Hirai's induced character formula \cite[Theorem 5.7]{Hecht-Schmid:1983} yields
	$\Wdsc M \Der{\tau; -\frac{m_1 -1}2}( \Char{I}) =
	\Wdsc M \Char{\pi_M}$.
	After removing the two $\GL_1$-characters, we obtain $\Der{\tau;-\frac{m_1-1}{2}}(I)=\pi_{\rho_-}$ .

	We have shown that $\Der[0]{\tau; -\frac{m_1 -1}2}(\pi_\rho)$ is a subrepresentation of $\Der[0]{\tau; -\frac{m_1 -1}2} (I) = \pi_{\rho_-}$.
	On the other hand, we know from Frobenius reciprocity that $\pi_{\rho_-}$ is a quotient of $\Der[0]{\tau; -\frac{m_1 -1}2}(\pi_\rho)$.
	Consequently, they must coincide, so $\Der[0]{\tau; -\frac{m_1   -1} 2} \pi_\rho = \pi_{\rho_-}$, which is exactly \eqref{eq: nu-of-0-homology-of-pi}.
\end{subequations}
\end{proof}


\bibliographystyle{amsalpha}

\bibliography{reps}

\end{document}